\documentclass[a4paper,11pt,reqno]{amsart}
\PassOptionsToPackage{expansion=false}{microtype}
\usepackage[T1]{fontenc}
\usepackage{lmodern,amsmath,amssymb,amsthm,booktabs,mathtools,microtype}
\usepackage[top=27mm,bottom=27mm,left=28mm,right=28mm]{geometry}

\usepackage[hidelinks]{hyperref}
\hypersetup{pdfauthor={M. Fazeel Anwar},pdftitle={Perfect matchings in quadrilateral-free graphs and graphs with cyclic structure},bookmarksnumbered=true}
\allowdisplaybreaks[2]
\newtheorem{theorem}{Theorem}[section]
\newtheorem{lemma}[theorem]{Lemma}
\newtheorem{corollary}[theorem]{Corollary}
\newtheorem{proposition}[theorem]{Proposition}

\theoremstyle{definition}

\theoremstyle{remark}

\numberwithin{equation}{section}
\DeclareMathOperator{\per}{per}
\newcommand{\Z}{\mathbb Z}
\newcommand{\pmg}{\operatorname{pm}}

\title[Perfect matchings and cyclic structure]{Perfect matchings in quadrilateral-free graphs and graphs with cyclic structure}
\author{M. Fazeel Anwar}
\address{Department of Mathematics, Sukkur IBA University, Sukkur 65200, Pakistan}
\email{fazeel.anwar@iba-suk.edu.pk}
\date{}
\begin{document}
\raggedbottom
\begin{abstract}
We prove a conjecture of Araujo, Balogh and Wang. If $A$ is an $n\times n$ binary matrix with at most $3n$ ones and no $2\times2$ submatrix of ones, then $\per A\le24^{n/7}$. Equality holds precisely for direct sums of incidence matrices of the Fano plane, up to permutations of rows and columns. We give a stability estimate, determine the maximum when the number of ones allowed lies between $n$ and $3n-14$, and classify the maximizing matrices with three ones in each row and column. For quadrilateral-free graphs on $2n$ vertices we determine the maximum number of perfect matchings and all extremal graphs when at most $n+k$ edges are allowed and $0\le k\le n$. Among connected toroidal cubic graphs of girth at least six the unique maximizer has biadjacency matrix $I+P_n+P_n^3$, where $P_n$ is the cyclic shift. We count its $2$-factors according to the number of cycles. We also determine the two largest counts for connected cubic translation graphs and the unique minimum of the permanent on the cyclic tridiagonal face of the doubly stochastic polytope.
\end{abstract}
\maketitle

\section{Introduction}
Let $A$ be a binary matrix of order $n$ and let $G$ be the bipartite graph with biadjacency matrix $A$. We write $\pmg(G)$ for the number of perfect matchings of $G$. Then $\pmg(G)=\per A$. A quadrilateral in $G$ corresponds to a $2\times2$ submatrix of ones in $A$. We call a matrix with no such submatrix \emph{square-free}.

Araujo, Balogh and Wang \cite[Conjecture~2]{ABW} conjectured that if $A$ is square-free and has at most $3n$ ones, then $\per A\le24^{n/7}$. In Theorem~\ref{t:sparse} we prove the following more general inequality. If $A$ has $m$ ones, then
\[
 \per A\le 24^{n/7}\left(\frac{24^{1/7}}{2^{1/3}}\right)^{m-3n}.
\]
Equality holds if and only if every component of $G$ is a hexagon or the Heawood graph. In particular, for $m\le3n$ only copies of the Heawood graph can give equality with $24^{n/7}$. The proof of this bound in Section~\ref{s:sparse} can be read independently. It uses expansion at vertices of small degree and a finite verification through eight vertices in each part.

A hexagon gives two perfect matchings on three vertices in each part. The Heawood graph, which is the incidence graph of the Fano plane, gives $24$ on seven vertices in each part. If $P_n$ has its ones in positions $(i,i+1)$ modulo $n$, a biadjacency matrix of the latter graph is $I+P_7+P_7^3$. Denote by $D_n$ the graph with biadjacency matrix $I+P_n+P_n^3$, $n\ge7$. It is natural to ask for which orders the same three diagonals give the maximum. The answer depends on the class of graphs under consideration.

All graphs are finite and simple. A quadrilateral means a cycle of length four, whether or not it has a chord. A line of a matrix is a row or a column. In a balanced bipartite graph $n$ denotes the number of vertices in each part. A graph is \emph{toroidal} if it embeds in the orientable torus. For a monic polynomial $f$, write $S_n(f)$ for the sum of the $n$th powers of its roots with multiplicity. Put
\[
 R_n=2+S_n(X^3-X^2-1)+S_n(X^3-X-1).
\]
\begin{theorem}\label{t:main}
Let $G$ be a connected toroidal cubic graph of girth at least six on $2n$ vertices. Then $n\ge7$ and $\pmg(G)\le R_n$. For each $n\ge7$ equality holds precisely for the graph with biadjacency matrix $I+P_n+P_n^3$, up to isomorphism.
\end{theorem}

\begin{center}
\small
\begin{tabular}{@{}c*{9}{r}@{}}
\toprule
$n$&7&8&9&10&11&12&13&14&15\\
\midrule
$R_n$&24&33&45&65&91&129&185&264&379\\
$H(D_n)$&24&6&32&44&36&50&120&88&140\\
\bottomrule
\end{tabular}
\end{center}
Here $H(D_n)$ counts Hamiltonian cycles, equivalently perfect matchings with Hamiltonian complement. If $\alpha$ and $\rho$ are the positive roots of $X^4-2X-1$ and $X^3-X^2-1$, respectively, then
\[
 H(D_n)/R_n\sim(\alpha/\rho)^n,\qquad \alpha/\rho\simeq0.952077 .
\]
In a cubic graph the complement of a perfect matching is a spanning union of cycles, called a \emph{2-factor}. All $24$ perfect matchings of $D_7$ have Hamiltonian complements. Theorem~\ref{t:polynomial} counts the $2$-factors of $D_n$ according to their number of cycles. It follows that $D_7$ is the only member of this family for which every $2$-factor is Hamiltonian.

Return to arbitrary square-free matrices. By Theorem~\ref{t:stability}, if $m\le3n$ and $\per A\ge 24^{n/7}/2$, then the number of rows outside Heawood blocks is bounded independently of $n$. Corollary~\ref{c:double} gives the corresponding result for graphs which need not be bipartite. For $2n\le M\le3n$ put $B(n,M)=24^{n/7}(24^{1/7}/2^{1/3})^{M-3n}$. Theorem~\ref{t:ratios} determines all ratios $\per A/B(n,M)\ge0.8506$ when at most $M$ ones are allowed. There are exactly $25$ such ratios as $n$ and $M$ vary, and at most two for fixed $n,M$.

The bound $24^{n/7}$ is attained only if seven divides $n$. We determine the exact maximum for all budgets up to $3n-14$ and for three ones in each line at every feasible order $n\ge7$. Let $J_0$ be the graph consisting of three internally disjoint paths of length three with the same two ends.
\begin{theorem}\label{t:exact}
Let $0\le k\le2n-14$. The largest permanent of a square-free binary matrix of order $n$ with at most $n+k$ ones is
\[
 \max\bigl\{2^u3^p24^v:\ u,p,v\in\Z_{\ge0},\ \ 3u+4p+7v\le n,\ \ 3u+5p+14v\le k\bigr\}.
\]
If $k\ge n$, then every matrix attaining it is up to permutations of rows and columns a direct sum of blocks whose graphs are $K_2$, $C_6$, $J_0$ or the Heawood graph.
\end{theorem}
\begin{theorem}\label{t:cubicexact}
Let $n=7v+i$ with $v\ge1$ and $0\le i\le6$. The largest permanent of a square-free binary matrix of order $n$ with exactly three ones in each line is given by
\[
\renewcommand{\arraystretch}{1.22}
\begin{array}{c|ccccccc}
 i&0&1&2&3&4&5&6\\\hline
 &24^v&33\cdot24^{v-1}&33^2\cdot24^{v-2}&65\cdot24^{v-1}&91\cdot24^{v-1}&132\cdot24^{v-1}&192\cdot24^{v-1}
\end{array}
\]
except that it is $45$ for $n=9$. Up to independent row and column permutations, every maximizer is a direct sum of Heawood blocks and the following additional blocks. For $i=0$ there is no additional block. For $i=2$ and $n\ge16$ there are two copies of $I_8+P_8+P_8^3$. In all other cases there is one connected block of order $7+i$. For $1\le i\le4$ this block is $I_{7+i}+P_{7+i}+P_{7+i}^3$. For $i=5$ there is one choice and for $i=6$ there are two, as listed in Section~\ref{s:exact}. Conversely all these sums attain the maximum.
\end{theorem}
For $7\le n\le11$ the maximum is the number $R_n$ of Theorem~\ref{t:main}. For $n=12$ and $n=13$ it is larger than $R_{12}=129$ and $R_{13}=185$. The finite classifications needed here are described in Section~\ref{s:exact}. By Corollary~\ref{c:gap} the number $33\cdot24^{(n-8)/7}$, which occurs for $i=1$, is an upper bound for every square-free matrix with at most $3n$ ones which is not a direct sum of Heawood matrices.

Theorem~\ref{t:top} treats all fixed positions at the upper end of the sequence of distinct positive counts. Removing single edges and hexagons in the first range, or hexagons and Heawood graphs in the second, leaves a graph whose order and size are both linear in the number of positions under consideration.

In fact the exact maximum in the first range remains the same for all quadrilateral-free graphs. For $0\le k\le n$ let $p\in\{0,1,2\}$ satisfy $2p\equiv k\pmod3$. By Theorem~\ref{t:general}, among such graphs on $2n$ vertices with at most $n+k$ edges the maximum is
\[
 \left\lfloor 3^p2^{(k-5p)/3}\right\rfloor .
\]
For example, at $k=10$ the maximum is nine. It is attained by two copies of the graph consisting of three internally disjoint paths of length three with the same ends, and $n-8$ single edges. The double cover immediately settles two of the three residue classes. The third requires estimates for connected supports. For $10\le k\le n$ every maximizer is bipartite. At $k=7$ there are also nonbipartite maximizers, described after Theorem~\ref{t:general}.

The value $R_n$ is sharp in the connected class of Theorem~\ref{t:main}. Horak and Kim \cite{HK} determined the maximum for connected cubic graphs without the surface and girth restrictions.

A \emph{translation graph} has two copies of a finite abelian group $H$ for its parts, with edges $X_iY_{i+s}$ for $i\in H$ and $s$ in a fixed set of shifts. Theorem~\ref{t:two} gives the two largest distinct counts for a connected cubic translation graph. For $n\ge7$ the first is $L_n+2$, where $L_n$ is a Lucas number. The second is $R_n$. We prove both statements by comparing one-variable products associated with short relations between shifts. The same method determines the possible limiting exponential rates and characterizes the sequences with smallest rate.

A graph is \emph{2-factor Hamiltonian} if every 2-factor is a Hamiltonian cycle. A \emph{star product} of two cubic graphs deletes one vertex from each and joins their three former neighbors by a matching. The connection between the two questions is particularly simple at a cut. To count matchings it suffices to know which cut edges are used and how many ways they can be used. To count Hamiltonian complements one must also know how the unused ends are paired. Theorem~\ref{t:samecounts} gives graphs on $12b+2$ vertices with the same total and the same count through every edge, but with proportions $1,1/2,\ldots,2^{-b}$ of Hamiltonian complements.

For a weighted bipartite graph with biadjacency matrix $B$, we write
\[
 Z(G)=\per B=\sum_{\sigma\in S_n}\prod_{i=1}^n B_{i,\sigma(i)}.
\]
Allowing weights on the progression $I+P_n+P_n^2$ leads to the question of Minc \cite{Minc} on consecutive cyclic diagonals. We determine the unique minimum on the full doubly stochastic face with this support, and the algebraic degree of both the entries and the minimum. Before turning to that optimization problem we develop the counting formulas for individual graph families. In particular we give the three-weight count for $GP(2m,3)$ and a formula for $GP(N,3)$ valid in both parities.

The cyclic formulas of Anwar \cite{Anwar} separate a permanent into terms of prescribed total shift. The block formulas in the same work apply when the rows vary or neighborhoods repeat. We use these identities to give a common derivation of the counts in Table~\ref{tab:counts}, including the families of Anwar and Ali \cite{AA}. Where the unweighted count is known we give its derivation from the permanent and, when appropriate, retain the edge weights.

\begin{table}[htbp]
\centering\footnotesize
\caption{Perfect matchings by graph family. The references give the parameter ranges, matrices and proofs.}\label{tab:counts}
\setlength{\tabcolsep}{3pt}
\begin{tabular}{@{}lll@{}}
\toprule
Family & Count or evaluation & Reference\\
\midrule
Cubic abelian translations & Four determinants & Thm.~\ref{t:additive}\\
Additive four shifts, also after deletions & Four signed determinants & \eqref{e:fourdet}, \eqref{e:char}\\
Cubic cyclic, Toeplitz and Hankel & Absolute coefficients & Cor.~\ref{c:three}\\
Cyclic progression, $g$ blocks of order $m$ & $(L_m+2)^g$ & \eqref{e:threeprogression}\\
Kn\"odel graph with shifts $0,1,3$ & $R_m$ & \eqref{e:threetriple}\\
Prism $Y_m=GP(m,1)$ & $L_m+2[2\mid m]$ & Cor.~\ref{c:ordinary}\\
M\"obius ladder $M_m$ & $L_m+2[2\nmid m]$ & Cor.~\ref{c:ordinary}\\
Cubic circulant $C_{2n}(a,n)$ & $(L_m+2[h,m\text{ odd}])^d$ & \eqref{e:ordinary}\\
Quartic $C_{4m}(1,2m-1)$ and $A[2m,2]$ & $2^{2m}+2^{m+1}$ & Cor.~\ref{c:quartic}\\
Bipartite accordion $A[2m,2r]$ & Four one-variable products & Thm.~\ref{t:accordion}\\
Open bands and cyclic bands & Matrix entry or sum of traces & Thm.~\ref{t:bands}\\
Generalized Petersen $GP(N,3)$ & Power sums in both parities & Thms.~\ref{t:gp3}, \ref{t:petersenall}\\
$GP(N,k)$ and $I(N,j,k)$ & Two-layer transfer & \eqref{e:igraph}, Thm.~\ref{t:ijump}\\
Repeated neighborhoods & Coefficient or factorial sum & \eqref{e:blockconstant}, \eqref{e:factorial}\\
Cubic convex or chordal bipartite & $6^h$ for $h$ components & Sec.~\ref{s:blocks}\\
Linked complete bipartite layers & Sum over bridge counts & Thm.~\ref{t:layers}\\
Cycle blow-ups and arbitrary quotients & Binomial or edge sum & Thm.~\ref{t:blow}, \eqref{e:blowgeneral}\\
Cubic graphs with bounded cut ranks & Recursive evaluation & Prop.~\ref{p:cutrank}\\
Star products of $K_{3,3}$ and Heawood & $3\cdot2^{a+3b}$ & Thm.~\ref{t:star}\\
\bottomrule
\end{tabular}
\end{table}
Here $[P]$ denotes the indicator of a statement $P$. In the ordinary cubic circulant row $d=\gcd(n,a)$, $m=n/d$ and $h=a/d$. In the last row $a$ and $b$ count the two kinds of factors in the order shown.

\section{Translation graphs and their perfect matchings}\label{s:translation}
Let the two parts of a bipartite graph be labeled by a finite abelian group $H$. A shift $s$ joins the black vertex $i$ to the white vertex $i+s$. Translating all white labels allows us to take one shift to be zero. The connected components are indexed by the cosets of the subgroup generated by the other shifts. We first work on one component. All edge weights may be chosen independently, and a zero weight deletes an edge.

\begin{theorem}\label{t:additive}
Let $s,t$ generate $H$, and suppose the allowed shifts are $0,s,t$, or $0,s,t,s+t$, with the indicated shifts distinct. Write
\[
 \Lambda=\{(u,v)\in\Z^2:us+vt=0\}.
\]
Choose a basis $b_1,b_2$ of $\Lambda$ and one representative $\rho_i$ of each $i\in H$. In the lattice the shifts $s,t,s+t$ are the steps $(1,0),(0,1),(1,1)$, respectively. For $\epsilon,\eta\in\{1,-1\}$ form a matrix $K_{\epsilon,\eta}$ as follows. Keep each diagonal entry. For an edge of step $d$ from $i$ to $j$, write
\[
 \rho_i+d-\rho_j=u b_1+v b_2
\]
and multiply its weight by $-\epsilon^u\eta^v$. With $D_{\epsilon,\eta}=\det K_{\epsilon,\eta}$, the weighted count is
\begin{equation}\label{e:fourdet}
 Z(G)=\tfrac12(-D_{+,+}+D_{-,+}+D_{+,-}+D_{-,-}).
\end{equation}
If the weights are constant on each shift, say $a,b,c,d$ in the given order, the same determinants have the product form
\begin{equation}\label{e:char}
 D_{\epsilon,\eta}=
 \prod_{(X,Y)}
 (a-bX-cY-dXY).
\end{equation}
The product runs over the $|H|$ complex pairs with $(X,Y)^{b_1}=\epsilon$ and $(X,Y)^{b_2}=\eta$, where $(X,Y)^{(u,v)}=X^uY^v$. Take $d=0$ for three shifts.
\end{theorem}
\begin{proof}
Regard a matching as a permutation of $H$. Its nontrivial cycles follow east, north or northeast steps in the square lattice with a northeast diagonal in each cell. The quotient by $\Lambda$ embeds these steps on a torus. The cycles are simple and disjoint. Each has nonzero displacement because the lifted steps have nonnegative coordinates and at least one positive coordinate.

A simple closed curve of nonzero homology on a torus represents a primitive lattice vector. Indeed, cutting along the curve gives an annulus, in which a return arc gives a closed curve of intersection number one after gluing. Two disjoint curves have intersection number zero, so their primitive vectors are equal up to sign. Our step directions force the same sign. Thus, if there are $k$ nontrivial cycles, the total displacement in the chosen basis is $(p,q)=k(h_1,h_2)$ with $\gcd(h_1,h_2)=1$. For the identity permutation set $k=p=q=0$.

Suppose the cycles move $l$ vertices. The permutation has sign $(-1)^{l-k}$ and the signed entries contribute another $(-1)^l\epsilon^p\eta^q$. The factor given by averaging the four characters with the signs in \eqref{e:fourdet} is $1$ when $p,q$ are both even and $-1$ otherwise. This equals $(-1)^k$. Every matching therefore receives its original weight in \eqref{e:fourdet}. This argument works with zero or indeterminate entries.

For constant weights the twisted shifts are diagonal on the functions $(X,Y)^{\rho_i}$. The specified characters on $\Lambda$ extend in $|H|$ ways to $\Z^2$ over $\mathbb C$, as follows by putting a basis matrix of the lattice in Smith normal form. The eigenvalues give \eqref{e:char}.
\end{proof}

For cyclic groups this is the additive-shift permanent formula of Anwar \cite{Anwar}. The lattice argument gives the version over arbitrary finite abelian groups. Codenotti and Resta \cite{CR} obtained four determinants for sparse circulants. The sign calculation above also applies to a graph obtained by deleting \emph{any} perfect matching from the four-shift graph. Such a deletion gives a cubic bipartite graph, and the deleted entries are simply set to zero. The remaining weights can still vary with the edge. Four determinants of order $|H|$ suffice whatever the sizes of the jumps.

For weights constant on each shift, one may use a single product over roots of unity in each determinant. Put $h=\operatorname{ord}(s)$ and $r=|H|/h$. Write $rt=js$ with $0\le j<h$. The vectors $(h,0),(-j,r)$ form a basis of $\Lambda$. Taking the product first over the $r$ choices of $Y$ in \eqref{e:char} gives
\[
 D_{\epsilon,\eta}=\prod_{X^h=\epsilon}
 \bigl((a-bX)^r-\eta X^j(c+dX)^r\bigr).
\]
In particular this counts cubic abelian bi-Cayley graphs, including translation graphs on products of cyclic groups. If two permutations commute after identifying the parts by one of the matchings, apply this formula on each joint orbit, since the action on a transitive orbit factors through a regular abelian group.

\subsection{Cubic cyclic biadjacency matrices}
Let $P_n$ have a one in row $i$ and column $i+1$ modulo $n$. The following coefficient formula keeps track of how many edges of each shift occur in a matching.

\begin{corollary}\label{c:three}
For distinct shifts $a,b,c\pmod n$ put $g=\gcd(n,b-a,c-a)$, $m=n/g$, $s=(b-a)/g$ and $t=(c-a)/g$. Set
\[
 F(x,y,z)=\prod_{j=0}^{m-1}(x+y\zeta^{sj}+z\zeta^{tj}),\qquad
 \zeta=\exp(2\pi\mathrm i/m).
\]
Then the weighted perfect-matching enumerator with weights $x,y,z$ on the three shifts is
\[
 \left(\sum_{i+j+k=m}\left|[x^iy^jz^k]F\right|x^iy^jz^k\right)^g .
\]
In particular, if the shifts are $a,a+h,a+2h$, with $g=\gcd(n,h)$ and $m=n/g\ge3$, their unweighted count is $(L_m+2)^g$, where $L_0=2$, $L_1=1$ and $L_{m+2}=L_{m+1}+L_m$.
\end{corollary}
\begin{proof}
After a column translation the cosets modulo $g$ give identical components. On one component $F=\det(xI+yP_m^s+zP_m^t)$. The coefficient of $x^iy^jz^k$ in the permanent counts matchings with the prescribed shift multiplicities. In the proof of Theorem~\ref{t:additive} these have the same total displacement $(j,k)$ in the standard lattice coordinates and hence the same number of nontrivial cycles. They therefore have the same determinant sign. This is the connected three-line coefficient theorem of De Poi et al.\ \cite{DePoi}. The unit-step case goes back to Loehr, Warrington and Wilf \cite{LWW}. Taking absolute values on each component gives the assertion.

For progression shifts, cyclically shifting columns and relabeling the component gives $I+P_m+P_m^{-1}$. A supported permutation is one of the two directed rim cycles, or consists of fixed vertices and pairwise disjoint adjacent transpositions. The latter are precisely the matchings of an $m$-cycle, of which there are $L_m$. Equivalently, there are $\frac{m}{m-j}\binom{m-j}{j}$ with $j$ transpositions, including one at $j=0$.
\end{proof}

There is also a refinement by alternating cycles. On one connected component put $c_{jk}=|[x^{m-j-k}y^jz^k]F|$. A nonzero term requires $m\mid sj+tk$. The number of cycles in the symmetric difference with the identity matching is
\[
 d_{jk}=\gcd\bigl(j,k,(sj+tk)/m\bigr),\qquad d_{00}=0.
\]
Indeed, the nontrivial permutation cycles have a common primitive lattice displacement. The largest integer dividing $(j,k)$ in $\Lambda$ is precisely $d_{jk}$, since all three integers must be divisible for the divided vector to be integral and belong to $\Lambda$. Thus the number of matchings giving exactly $h$ alternating cycles relative to that matching is the sum of $c_{jk}$ over the permissible contents with $d_{jk}=h$.

Thus every cubic cyclic Haar graph has an exact count for arbitrary jumps. This includes the cubic Kn\"odel graph with shifts $0,1,3$ and Levi graphs of cyclic $n_3$-configurations whose lines are the translates of a triple. The cube and the Heawood graph have counts $9$ and $24$, obtained from shift triples $\{0,1,2\}$ in order four and $\{0,1,3\}$ in order seven. Ordinary square Toeplitz and Hankel biadjacencies with constant degree introduce a useful simplification. If $B_{ij}=b_{j-i}$, the difference of successive row sums gives $b_{-i}=b_{n-i}$ for $1\le i<n$. This is exactly the wrap condition for a circulant. Column reversal turns a Hankel matrix into a Toeplitz matrix. Thus the corollary covers both regular cubic cases after relabeling.

\subsection{Two cyclic permanent identities}
We use the cyclic composition formula for structured permanents of Anwar \cite{Anwar}. We state the two specializations that account for the two extremal values below. For $m\ge1$ write
\begin{equation}\label{e:comp}
 \mathcal L_m(q_1,\ldots,q_w)=
 \sum_{\substack{\alpha_i\ge0\\\sum i\alpha_i=m}}
 \frac{m(|\alpha|-1)!}{\prod_i\alpha_i!}\prod_i q_i^{\alpha_i},
 \qquad |\alpha|=\sum_i\alpha_i .
\end{equation}
The parts of a composition are placed on a circle of $m$ labeled sites. For given multiplicities one may choose the start of a distinguished part in $m$ ways and order the parts in $|\alpha|!/\prod_i\alpha_i!$ ways. Forgetting the distinction divides by $|\alpha|$. Equivalently,
\[
 \mathcal L_m=-m[z^m]\log(1-\textstyle\sum_i q_i z^i)
 = S_m\bigl(X^w-\textstyle\sum_i q_i X^{w-i}\bigr),
\]
where the logarithm denotes its formal series. The second equality follows by factoring the polynomial in $z$.

\begin{proposition}\label{p:cyclicidentities}
Let $P=P_m$. For $m\ge3$,
\begin{equation}\label{e:threeprogression}
 \per(aI+bP+cP^2)=a^m+c^m+
 \sum_{j=0}^{\lfloor m/2\rfloor}\frac{m}{m-j}\binom{m-j}{j}b^{m-2j}(ac)^j .
\end{equation}
For $m\ge4$,
\begin{equation}\label{e:threetriple}
 \per(aI+bP+cP^3)=a^m+c^m+
 \mathcal L_m(b,0,a^2c)+\mathcal L_m(0,bc,ac^2).
\end{equation}
In particular the two unweighted counts are $L_m+2$ and $R_m$, respectively.
\end{proposition}
\begin{proof}
For offsets $0,\ldots,w$ with weights $a_0,\ldots,a_w$, the sum of the chosen offsets of a permutation is $um$ for some $0\le u\le w$. The two extremes give only constant shifts. When $u=1$ there is exactly one nontrivial permutation cycle, since every such cycle advances a positive multiple of $m$. On this cycle a step of length $i$ skips $i-1$ fixed points and contributes $a_i a_0^{i-1}$. Conversely a circular composition with those step lengths specifies the permutation. This proves \eqref{e:threeprogression} for $w=2$, including the term $b^m$ for $j=0$ in the displayed binomial sum. For $w=3$ the remaining sector has total advance $2m$. Replacing each offset $i$ by $3-i$ by reversing the indices and translating the columns reduces it to advance $m$ with reversed coefficients. Apply \eqref{e:comp} to $(a,b,0,c)$ and $(c,0,b,a)$ to obtain \eqref{e:threetriple}.
\end{proof}

For the Heawood graph, \eqref{e:threetriple} gives $2+(1+7+7)+7=24$. As a direct check, let $B=I+P_7+P_7^3$. Summing $\prod_i\sum_{j\in A} B_{ij}$ over sets of columns $A$ of size $h$ gives, in order $h=0,\ldots,7$,
\[
 0,\quad0,\quad0,\quad21,\quad672,\quad3024,\quad4536,\quad2187 .
\]
Inclusion--exclusion with signs $(-1)^{7-h}$ gives the same count. The composition formula retains the shift weights as well.

\section{The two largest counts}\label{s:extreme}

Let $G$ be a connected translation graph with three distinct shifts $0,s,t$ on an abelian group $H$ of order $n$. Set
\[
 \ell=\min_{(u,v)\in\Lambda\setminus\{0\}}
        \max\{|u|,|v|,|u+v|\}.
\]
The three coordinates $-u-v,u,v$ are the coefficients of an affine relation on the shifts. We may permute the shifts, translate the first to zero and reverse all three signs. A shortest relation can therefore be written
\begin{equation}\label{e:short}
 d s=b t,\qquad d=\ell,\qquad 0\le b\le d/2.
\end{equation}
Here $d\ge2$ since the shifts are distinct. The length is two precisely when a difference has order two or the shifts form an arithmetic progression. These are exactly the ways two distinct ordered differences can agree, which is equivalent to the presence of a square. The hexagon defined by $\max(|u|,|v|,|u+v|)\le1$ has area $3$. Translates by $\Lambda$ of the interior of the hexagon of radius $d/2$ are disjoint. Since the lattice has index $n$, we have
\begin{equation}\label{e:pack}
 3d^2\le4n.
\end{equation}

\begin{theorem}\label{t:two}
For $n\ge7$ the largest and second largest distinct values of $\pmg(G)$ are $L_n+2$ and $R_n$, respectively. The first is attained precisely by progressions. The second is attained by $\{0,1,3\}$ in $\Z/n\Z$, up to translating the shifts and applying a group isomorphism. For $n=8,10,12$ all triples with a difference of order two also attain the second value. There are no other cases.
\end{theorem}

\subsection{A bound from one relation}
Use normalized angular measure on the unit circle $\mathbb T$. For $Y\in\mathbb T$, put
\begin{align}
 m_{d,b}(z)&=\frac1d\int_{\mathbb T}\log|(1+Y)^d-(-1)^d zY^b|\,dY,\qquad |z|=1,\label{e:md}\\
 M_{d,b}&=\max_{|z|=1}m_{d,b}(z),\qquad
 U_d=\frac1d\int_{\mathbb T}\log(1+|1+Y|^d)\,dY.\nonumber
\end{align}
Continuity in $z$ follows from the root formula for the logarithmic Mahler measure of a monic polynomial. In particular $M_{d,b}\le U_d$, and $U_d$ decreases with $d$ by monotonicity of the norm of the vector $(1,|1+Y|)$.

\begin{lemma}\label{l:fiber}
If $(d,-b)$ is primitive in $\Lambda$ and $0\le b\le d/2$, then
\[
 n M_{d,b}\le \log\pmg(G)\le nM_{d,b}+(d+1)\log 2 .
\]
In particular this holds for \eqref{e:short}. Primitivity here refers to the relation lattice, so $d$ and $b$ need not be coprime.
\end{lemma}
\begin{proof}
Complete $(d,-b)$ to a basis of $\Lambda$ by $(p,q)$ with $dq+bp=n$. For unit $z,w$, take
\[
 D(z,w)=\prod_{X^dY^{-b}=z,\ X^pY^q=w}(1+X+Y).
\]
The character diagonalization of Theorem~\ref{t:additive} writes this as the determinant of a matrix with unit entries in modulus on the given support. Thus $|D(z,w)|\le\pmg(G)$. Conversely, the four products in that theorem are obtained by changing $X,Y$ to $-X,-Y$ and adjusting the twists. Hence $\pmg(G)\le2\max |D(z,w)|$.

Write $c=\gcd(d,b)$. The set $X^dY^{-b}=z$ has $c$ circle components. On each use the parametrization
\[
 X=X_0 T^{b/c},\qquad Y=Y_0 T^{d/c},\qquad T\in\mathbb T.
\]
Indeed $X^{d/c}Y^{-b/c}$ takes the $c$ distinct $c$th roots of $z$, and the two exponents in the parametrization are coprime. The second constraint prescribes $T^{n/c}$. On this component $1+X+Y$ is a polynomial $P(T)$ of degree $d/c$. For $P(T)=a\prod_j(T-r_j)$, averaging $\log\left|\prod_{T^N=\xi}P(T)\right|$ over unit $\xi$ gives
\[
 N\left(\log|a|+\sum_j\log^+|r_j|\right)
   =N\int_{\mathbb T}\log|P(T)|\,dT
\]
by Jensen's formula. Its maximum exceeds the average by at most $(\deg P)\log2$, since $|\xi-r_j^N|\le2\max(1,|r_j|^N)$. Here $N=n/c$. The mean over the $c$ components can also be taken by first choosing $Y$ uniformly and then averaging over the $d$ roots of $X^d=zY^b$. Multiplication over these roots gives \eqref{e:md}. Thus the average of $\log|D(z,w)|$ over $w$ is $nm_{d,b}(z)$ and its excess over that average is at most $d\log2$. Maximizing over $z$ proves the two inequalities.
\end{proof}

\begin{lemma}\label{l:numerical}
We have $\exp U_4<1.443$ and $\exp U_8<1.396$. Also $\exp M_{3,0}=3^{1/3}$.
\end{lemma}
\begin{proof}
For $d=2a$, factor $1+(2+Y+Y^{-1})^a$ using the roots $\zeta$ of $\zeta^a=-1$. If $R$ is the larger modulus of the roots of $Y+Y^{-1}=\zeta-2$, then
\[
 R+R^{-1}=\tfrac12(|\zeta|+|4-\zeta|)
           =\tfrac12(1+\sqrt{17-8\Re\zeta}).
\]
The first equality follows by adding $|Y+1|^2/|Y|$ and $|Y-1|^2/|Y|$ and dividing by two. Jensen's formula gives $\exp(2aU_{2a})=\prod_{\zeta^a=-1}R$. At $a=2$ each $R<2.0811$. At $a=4$ the two conjugate pairs have $R<1.5307$ and $R<2.4762$, respectively. These rational bounds follow by substitution in $R+1/R$, using $1.41421<\sqrt2<1.41422$. Taking roots proves the first two assertions.

For $d=3,b=0$ average first over $Y$. The three factors give $\prod_{X^3=z}\max(1,|1+X|)$. Rotate the triple of roots to angles $u,u\pm2\pi/3$ with $0\le u\le\pi/3$, using conjugation if necessary. The product is $4\cos(u/2)\cos(\pi/3-u/2)=1+2\cos(u-\pi/3)$, whose maximum is three.
\end{proof}

\begin{proof}[Proof of Theorem~\ref{t:two}]
A progression generates a cyclic group and gives $L_n+2$ by Corollary~\ref{c:three}. When a difference has order two, translate the shifts to $0,s,t$ with $2s=0$. The cosets of $\langle s\rangle$ give $n/2$ complete layers of size two joined by perfect matchings in cyclic order. Each perfect matching uses the same number $j=0,1,2$ of bridges at each layer. The contributions are $2^{n/2},2^{n/2},1$, respectively.

For $d=3,b=1$ we have $t=3s$, so $s$ generates $H$. Proposition~\ref{p:cyclicidentities} gives the count $R_n$ directly. We also record the transfer matrices used to represent its two nonconstant terms. The transfer of Theorem~\ref{t:bands} with scalar offsets $0,1,3$ gives two singleton blocks of weight one at sizes zero and three. In the orders $0,1,2$ and $01,02,12$ the other two matrices are
\[
 \begin{pmatrix}1&0&1\\1&0&0\\0&1&0\end{pmatrix},
 \qquad
 \begin{pmatrix}0&1&0\\1&0&1\\1&0&0\end{pmatrix}.
\]
Their characteristic polynomials give $R_n$. Let $\rho$ be the positive root of $X^3-X^2-1$ and let $\phi=(1+\sqrt5)/2$. Then
\[
 \rho^n\le R_n\le16\rho^n,\qquad L_n+2>\phi^n.
\]
For the first inequality, take the determinant product of $1-X-X^3$ over $X^n=w$ and average its logarithm over $w$. Its unique root inside the unit disk is $1/\rho$, and the other two have modulus $\sqrt\rho$. For the upper bound one may use the same root argument for $1+uX+vX^3$ with $|u|=|v|=1$. Each root has modulus at least $1/\rho$ by the triangle inequality. If two are inside the unit disk, the third has modulus at most the positive root of $X^3-X-1$, which is less than $\rho$. Thus the Mahler measure is at most $\rho$. Lemma~\ref{l:fiber} gives the bound, since the polynomials on its circle at $(3,-1)$ are of this form. The last inequality follows from the Lucas formula.

For $n\ge360$ the progression count exceeds $16\rho^n$, and $2^{n/2+1}+1<\rho^n$. All remaining cases are strictly below $\rho^n$. Indeed, if $(d,b)=(3,0)$ or $4\le d\le7$, the bound is $2^8(1.443)^n$. For $d\ge8$ it is $2^{1+2\sqrt{n/3}}(1.396)^n$ by \eqref{e:pack}. Both comparisons follow at $n=360$ from $1.4655<\rho<1.466$, and the logarithmic errors per vertex decrease thereafter.

We give the finite verification explicitly. The same determinant recurrence is used in \cite[Section~14]{companion} to compare minima. We derive it here to specify the calculation for the two largest values. Every lattice of index $n$ has a unique basis in the form $(h,0),(j,r)$ with $hr=n$ and $0\le j<h$. For the resulting quotient let $D_{xy}$ be the coefficient of $X^xY^y$ in $\det(I-XP_s-YP_t)$, where $P_s,P_t$ are the shift matrices. Put $D_{00}=1$. Only lattice points with $x,y\ge0$ and $x+y\le n$ occur. The formal logarithm of the determinant is
\[
 -n\sum_{\substack{(u,v)\in\Lambda,\ u,v\ge0\\u+v>0}}
        \frac{1}{u+v}\binom{u+v}{u} X^uY^v,
\]
since a translation has trace zero unless it is the identity. Applying $X\partial_X+Y\partial_Y$ gives, at each nonzero point,
\[
 (x+y)D_{xy}=-n\!
 \sum_{\substack{(a,c)\in\Lambda,\ 0\le a\le x,\ 0\le c\le y\\a+c<x+y}}
 \binom{x+y-a-c}{x-a}D_{ac}.
\]
The sign argument of Theorem~\ref{t:additive} gives $\pmg(G)=\sum|D_{xy}|$. For $3\le n\le360$ the loop over $h\mid n$ and $0\le j<h$ gives the following table. The tests are applied from top to bottom, allowing all six orders of the shifts.
\begin{center}\small
\begin{tabular}{@{}lrl@{}}
\toprule
First applicable condition&Lattices&Count for $n\ge7$\\
\midrule
Repeated shift&1,074&discarded\\
Progression&1,072&$L_n+2$\\
Difference of order two&1,069&$2^{n/2+1}+1\le R_n$\\
Shifts $0,s,3s$&2,117&$R_n$\\
Remaining triples&101,645&strictly below $R_n$\\
\bottomrule
\end{tabular}
\end{center}
In the third row equality occurs only at $8,10,12$. The modular test for $(x,y)\in\Lambda$ is $r\mid y$ and $h\mid x-j(y/r)$.
\end{proof}

\begin{proof}[Proof of Theorem~\ref{t:main}]
Take a cellular embedding of minimum orientable genus. Every facial walk has length at least six, as it has no immediate reversal. Euler's formula excludes genus zero and forces every face to be a hexagon. Each facial walk is simple, since a repeated vertex would give a shorter cycle. Make the faces regular Euclidean hexagons of side one. Three meet at each vertex with total angle $2\pi$. The universal cover is the Euclidean plane with its regular hexagonal tiling. Indeed the lifted metric is complete, simply connected and flat, and each successive tile is forced across its common edge.

Every deck transformation preserves orientation and acts without fixed points unless it is the identity. An orientation-preserving Euclidean isometry other than a translation has a fixed point, so every deck transformation is a translation. The translation group of the tiling has two vertex orbits, one for each color. Taking an edge to identify the two orbits, the other two neighboring white vertices are obtained by a basis of the translation lattice. Passing to the quotient gives precisely the abelian model $0,s,t$. Conversely, any such quotient with distinct shifts embeds on the torus. A square-free cubic bipartite graph has at least seven vertices in each part by counting the vertices at distance two from a vertex. The shifts $0,1,3$ have distinct ordered differences for $n\ge7$, so the assertion follows from Theorem~\ref{t:two}.
\end{proof}

\begin{corollary}\label{c:abw}
If every component of a cubic graph of girth at least six is toroidal, then $\pmg(G)\le24^{|V(G)|/14}$, with equality precisely for disjoint unions of Heawood graphs.
\end{corollary}
\begin{proof}
Put $a=24^{1/7}$. The two power sums in $R_n$ satisfy $u_n=u_{n-1}+u_{n-3}$ and $v_n=v_{n-2}+v_{n-3}$. Both are nonnegative and $v_n$ is nondecreasing from $n=4$ onwards, as follows from its recurrence and $v_4,v_5,v_6,v_7=2,5,5,7$. Thus $R_n\le R_{n-1}+R_{n-3}$ for $n\ge10$. The first three values are $24,33,45$, and $a^{-1}+a^{-3}<1$. Induction gives strict inequality $R_n<a^n$ for $n>7$. Multiply over components.
\end{proof}

\section{The permanent of a square-free matrix}\label{s:sparse}

The surface assumption in Corollary~\ref{c:abw} was used to obtain the exact connected maximum. We now prove the bound conjectured by Araujo, Balogh and Wang \cite[Conjecture~2]{ABW} without the surface or regularity assumption. Here a square-free matrix means a binary matrix with no $2$ by $2$ submatrix of ones.

\begin{theorem}\label{t:sparse}
Let $G$ be a $C_4$-free bipartite graph with $n$ vertices in each part and $m$ edges. Put $a=24^{1/7}$ and $r=a/2^{1/3}$. Then
\begin{equation}\label{e:sparse}
 \pmg(G)\le a^n r^{m-3n}.
\end{equation}
Equality in \eqref{e:sparse} holds precisely for disjoint unions of hexagons and Heawood graphs. In particular, the permanent of a square-free matrix of order $n$ with at most $3n$ ones is at most $24^{n/7}$. Equality in this last bound holds precisely for direct sums of biadjacency matrices of the Heawood graph, up to row and column permutations.
\end{theorem}

For the related determinant problem with unrestricted binary support, Tripodo \cite[Theorem~1]{Tripodo} obtains the projective-plane rate for integer density bounds from three to fourteen. The determinant bound does not imply the permanent estimate, even on square-free support, since signs may cancel.

The line in \eqref{e:sparse} on the logarithmic scale is determined by $C_6$ and the Heawood graph. At $m=2n$ the right hand side is $2^{n/3}$. Araujo, Balogh and Wang \cite{ABW} proved the bound $2^{(m-n)/3}$. Hu and Zuo \cite{HZ} improved this estimate for $m>5n$. Du and Xue \cite{DX} give a degree-dependent estimate by an entropy argument. We use the idea of Araujo, Balogh and Wang of a separate estimate for connected graphs having a vertex of degree two. Two changes are useful here. We charge the degrees above three separately, and we allow a small number of exceptions to the connected estimate. The first change makes the two terms at a vertex of degree two with neighbors of degree three add up to exactly one when all the other neighbors involved have degree at most three.

\subsection{The connected estimate}
For the stability estimate we use the following constants throughout this subsection. Write
\[
 \tau=\frac{200001}{200000},\quad e=1.00004,\quad
 \alpha=a/\tau,\quad b=2/\alpha,\quad s=\alpha/2^{2/3}.
\]
Put
\[
 c=2b/3,\qquad
 h(G)=\sum_{x\in V(G)}\max\{d(x)-3,0\}.
\]
Thus $bs^2=r/\tau$ and $\tau^7<e$. We have $s<1$ and $0.8467<c<0.847$. For a balanced bipartite graph set
\begin{equation}\label{e:norm}
 D(G)=\alpha^n b^{m-3n}s^{h(G)},\qquad f(G)=\frac{\pmg(G)}{D(G)}.
\end{equation}
For a union of balanced components $f$ is multiplicative, and $f(\varnothing)=1$. A graph having an unbalanced component has no perfect matching. In the following expansions we omit terms with zero permanent. Call a vertex of degree at least four a high vertex. Let $J_0$ consist of three internally disjoint paths of length three with the same two ends.

\begin{lemma}\label{l:sparse}
For a nonempty connected balanced $C_4$-free bipartite graph the following assertions hold.
\begin{enumerate}
\item Except for $K_2,C_6,J_0$ and the Heawood graph $H_7$, we have $f(G)\le1$. For $K_2$ and $C_6$ we have $f(G)<1.025$ and $f(G)<1.05$, respectively. Also $f(J_0)=f(H_7)=\tau^7<e$.
\item If the minimum degree is at most two and $n\ge5$, then $f(G)<0.868$. For $n\ge8$ we have $f(G)<c$. If the minimum degree is two and one part has at most two vertices of degree two, then $f(G)\le c\tau^7$ at every order.
\item If the minimum degree is three and there is a high vertex, then $f(G)<0.978$. At minimum degree at least three we have $f(G)<1$ unless $G=H_7$.
\end{enumerate}
\end{lemma}

\begin{proof}
We induct on $n$ and, for fixed $n$, on $m$. In each expansion a remaining graph having a perfect matching is evaluated component by component.

\smallskip\noindent
\emph{Factors in the expansion.}
Deleting $2j$ vertices, $j$ of each color, with a loss of $l$ edges and a decrease of $u$ in $h$ gives the factor
\begin{equation}\label{e:loss}
 D(G')/D(G)=\alpha^{-j}b^{3j-l}s^{-u}.
\end{equation}
For the deletion of the ends of an edge of degrees $i,k$ we have $l=i+k-1$ and
\[
 u\le(i-3)^++(k-3)^++i+k-2,\qquad x^+=\max(x,0).
\]
Only the excesses at the ends and one unit for each remaining edge there can be lost. The following are upper bounds for the factors, rounded upwards.
\[
\begin{array}{c|rrrrrrrr}
(i,k)&(2,3)&(2,4)&(2,5)&(3,3)&(3,4)&(4,4)&(4,5)&(5,5)\\\hline
 &0.5123&0.410&0.328&0.407&0.3254&0.2604&0.2084&0.1667
\end{array}
\]
Increasing either degree from three onwards multiplies this upper estimate before rounding by $\tau/r<0.8002$. For $(2,3)$ the factor is at most $0.5082$ if the other neighbor of the vertex of degree two has degree three. It is exactly $1/(\alpha b)=1/2$ if there is no loss in $h$. For $(2,4)$ with $u\le4$ the factor is at most $0.407$. All the numerical comparisons of factors in this proof can be made by raising to the power $21$, since
\[
 D(G)^{21}=\tau^{-21(4n-m+h(G))}24^{3(4n-m+h(G))}2^{21(m-3n)-14h(G)}.
\]

\smallskip\noindent
\emph{Unused edges.}
We can assume that a perfect matching exists. Call an edge \emph{unused} if it lies in no perfect matching. Remove such an edge if one exists. The factor is at most $1/(bs^2)=\tau/r$. The remaining graph is connected or has two balanced components. If at most one of them is $K_2$ or $C_6$, induction gives $f(G)\le0.8002\cdot1.05 e<c$. If both are of these types, the edge joined two vertices now of degree at most two, so the factor is $1/b$. The largest value is $f(C_6)^2/b<0.868$, with $n=6$. The only one of these joins having minimum degree two consists of two six-cycles joined by one edge. It has five vertices of degree two in each part. This proves the assertions in the unused edge case.

Consequently, apart from $K_2$, the graph may be taken to be 2-connected. Indeed, if the deletion of a vertex disconnects it, a perfect matching leaves all but one of the resulting components balanced. All edges from the deleted vertex to a balanced component are unused. In particular we have minimum degree at least two. After deleting the ends of any edge every remaining component meets the other neighbors of both ends. Thus if one end has degree two the remaining graph is connected.

\smallskip\noindent
\emph{Small orders.}
For minimum degree at least two we give the complete initial check through $n=8$. The middle two columns count the matrices retained by the rule below. The last column lists all triples $(m,\Delta(G),\pmg(G))$ with minimum degree two and $f(G)>c\tau^7$.
\[
\begin{array}{c|rr|l}
 n&\delta(G)=2&\delta(G)=3& (m,\Delta(G),\pmg(G))\\\hline
 3&1&0&(6,2,2)\\
 4&2&0&(9,3,3)\\
 5&10&0&(12,4,4)\\
 6&93&0&(13,3,4),\ (14,3,5)\\
 7&1795&1&(17,3,8)\\
 8&62406&8&\text{none}
\end{array}
\]
The first exception is $C_6$. For the second, there is one vertex of degree three in each part and all other degrees are two. The graph consists of three paths between the two vertices of degree three, since two disjoint cycles would require at least twelve vertices. The path lengths are odd and sum to nine. A path of length one would force another of length three and hence a quadrilateral. Thus all three lengths are three. This is $J_0$. For $n=4,5,6,7$ equality with $c\tau^7$ occurs at the triples $(8,2,2),(12,3,4),(16,3,8),(20,3,16)$, respectively, and there are no other equality triples. Each later exception has $f(G)<0.868$ and at least three vertices of degree two in each part. At $n=8$ there is no equality with $c$ at minimum degree two. All the graphs of minimum degree three in the table are cubic. The eight retained matrices at $n=8$ with minimum degree three all have permanent $33$ and $f(G)<1$. Their common isomorphism type is verified below in the proof of Theorem~\ref{t:cubicexact}. The one with $n=7$ has $f(G)=\tau^7$. Its seven triples cover each pair once, giving the Heawood graph. Minimum degree four would require $n\ge13$ by counting pairs.

Here are details for reproducing the table. Number the columns from $0$ and represent a row $R$ by $\sum_{i\in R}2^i$. Take the rows in decreasing order of size and in increasing numerical order within one size. At each step take all subsets of size at least two which repeat no pair of columns used in earlier rows. Within any group of columns equal on the rows already taken use an initial segment of the group in increasing column order. To see that this loses no graph, choose the lexicographically least sorted row list over the column permutations. A violation would allow an interchange of two columns decreasing the current row without changing earlier rows. Sorting again within the same size cannot increase the list. At the end retain connected matrices with every column sum at least two. Compute each permanent by expansion along the last row. For $n<3$ a square-free graph of minimum degree two is impossible. As a check, one can instead take rows in increasing order of size and evaluate the permanent by inclusion--exclusion over column subsets. This gives the same exceptional and equality triples. The numbers of row lists need not agree, since a graph may have several representatives in either ordering.

Henceforth let $n\ge9$. We first consider the case of minimum degree at least three.

\smallskip\noindent
\emph{Minimum degree three.}
Expand at a vertex of degree three. If the graph has high vertices, choose the vertex adjacent to at least one of them, as is possible by connectedness. In every term there are at most two components, each of minimum degree at least two. On the side containing the other two neighbors of the chosen vertex there are at most two vertices of degree two. Thus each component has $f\le e$, and if any vertex has degree two the product is at most $ce^2$.

If the graph is cubic the factor in each term is $1/(\alpha b^2)$ and the remaining graph has vertices of degree two. If connected it has $n-1\ge8$ vertices in each part, so $f<c$. If disconnected both components have a vertex of degree two, giving at most $(ce)^2<c$. Thus $f(G)<3c/(\alpha b^2)=1$. If the number of high neighbors is one, two or three, the respective upper bounds are
\[
 e^2(2\cdot0.407+0.3254)c,\qquad
 e^2(0.407+2\cdot0.3254c),\qquad 3e^2\cdot0.3254 .
\]
Indeed every other neighbor of degree three becomes a vertex of degree two. All three bounds are less than $0.978$.

\smallskip\noindent
\emph{Minimum degree at least four.}
If the minimum degree is $d\ge5$, expansion there gives at most
$d\cdot0.1667(0.8002)^{2(d-5)}<1$, since all remaining degrees are at least four. If the minimum degree is four and some degree is larger, expand at a vertex of degree four adjacent to one of larger degree. There are at most three components in a term. The bound is $e^3(3\cdot0.2604+0.2084)<1$.

Suppose $G$ is 4-regular. After deleting the ends of an edge the six other neighbors have degree three. They are independent by the absence of squares. All other vertices have degree four. Expand again at one of the six, whose three neighbors have degree four. The remaining graph has minimum degree at least two and at most two vertices of degree two in one part, by the same argument as before. It has a vertex of degree at most three among the five surviving vertices of the six. No component is cubic, since at most $5+5=10$ vertices can now have degree three and a square-free cubic bipartite graph needs at least fourteen vertices. Consequently the product of the remaining factors $f$ is at most $0.978$. This gives
\[
 f(G)\le4\cdot0.2604\cdot3\cdot0.3254\cdot0.978<1.
\]

\smallskip\noindent
\emph{A vertex of degree two next to a high vertex.}
We record two estimates for use also on smaller connected graphs with at least eight vertices in each part. Suppose $x$ has degree two, both its neighbors have degree at least three and at least one is high. If there is a further vertex of degree two, then
\begin{equation}\label{e:highlow}
 f(G)\le0.802.
\end{equation}
If both neighbors of $x$ are high, with or without another vertex of degree two, we have $f(G)\le0.8201$.

For these estimates an unused edge gives at most $0.8002 e^2$ if neither component after deletion is $K_2$ or $C_6$. In the case of one such component, $x$ cannot belong to it, since in $K_2$ it would have a neighbor of degree one, and in $C_6$ it would have no high neighbor. The other component has minimum degree at most two and at least five vertices in each part. This gives at most $0.8002\cdot1.05\cdot0.868$. Otherwise expand at $x$. Both remaining graphs are connected. In the first case the other vertex of degree two survives with degree at most two, giving $(0.5123+0.410)0.868<0.802$. In the second case we may simply use $2\cdot0.410 e<0.8201$. These arguments use the induction hypotheses only on smaller graphs.

For the graph on $2n$ vertices under consideration it remains in this case to allow $x$ to be the only vertex of degree two, with neighbors $u,v$ of degrees three and at least four, respectively. If $d(v)\ge5$, the bound is $(0.5123+0.328)e<c$. Let $d(v)=4$. If either other neighbor of $u$ has degree three, deleting $x,u$ leaves a vertex of degree two, as does deleting $x,v$. The bound is $(0.5123+0.410)c<c$. Otherwise both other neighbors of $u$ are high. They are not adjacent to $v$, by the absence of squares. In $G-x-v$ the vertex $u$ now has degree two with both neighbors high, giving the bound $0.8201$ just proved. If $v$ has a neighbor of degree three other than $x$, the factor for deleting $x,v$ is at most $0.407$, so
\[
 f(G)\le0.5123e+0.407\cdot0.8201<c.
\]
Otherwise $G-x-u$ has minimum degree three, with $v$ of degree three next to high vertices. We get $0.5123\cdot0.978+0.410\cdot0.8201<c$.

\smallskip\noindent
\emph{Paths of vertices of degree two.}
A cycle alone gives $f(G)=2(b/\alpha)^n<c$. Otherwise take a maximal path
\[
 u,x_1,\ldots,x_k,v
\]
with internal vertices of degree two and $d(u),d(v)\ge3$. The ends are distinct by 2-connectivity. Removing all internal vertices leaves a connected graph, as is seen by first deleting $u$. The same holds if an initial segment of the internal vertices is removed, with or without $u$.

Let $k\ge3$. Expand at $x_2$ and include the forced edge at $x_1$ or $x_3$. The two deletions are of $x_1,x_2,x_3$ together with $u$ or with the next vertex after $x_3$. If the fourth vertex has degree $i$, the number of lost edges is $i+3$ and the loss in $h$ is at most $(i-3)^++i$. By \eqref{e:loss} the factors for $i=2,3,\ge4$ are at most $0.521,0.414,0.331$, respectively. For $k=3$ both factors are at most $0.414$, giving $f(G)\le 2\cdot0.414 e<c$. For $k\ge4$ the deletion including $u$ leaves $x_4$ of degree one. If $d(u)=3$ the other deletion leaves $u$ of degree two. Hence the bounds according as $d(u)=3$ or $d(u)\ge4$ are
\[
 (0.414+0.521)0.868,\qquad 0.331\cdot0.868+0.521e,
\]
both less than $c$.

Now let $k=2$. Write $i=d(u)\le d(v)=j$, reversing the path if necessary. The ends are nonadjacent. Put
\[
 H=G-x_1-x_2,\qquad K=H-u-v.
\]
According as $x_1x_2$ is used or not, the number of completions is $\pmg(H)$ or $\pmg(K)$. The factor for $H$ is at most $0.646$, and is $1/\alpha<0.6351$ if $i=j=3$. For $K$ we lose $i+j+1$ edges and at most $(i-3)+(j-3)+i+j-2$ units of $h$. The factors for $(3,3),(3,4),(4,4),(4,5)$ are at most $0.328,0.263,0.210,0.169$, respectively. Each component of $K$ must meet the other neighbors of both $u$ and $v$, by 2-connectivity of $G$. If $K$ has no perfect matching, its term is zero and the bound $0.646e<c$ suffices. In estimating that term below we may therefore assume that every component of $K$ is balanced and has a perfect matching. There are at most $i-1$ components, each contributing at most $1.05$.

If $i=3$ and $j\ge4$, the bound is $0.646c+0.263(1.05)^2<c$. If $i\ge4$ and $j\ge5$, it is at most $0.646e+0.169(1.05)^3<c$, since each further increase of $i$ costs a factor at most $0.8002$ and allows at most one extra component.

For $i=j=4$ we get $0.646c+0.210(1.05)^3<c$ if $H$ has a vertex of degree two. Otherwise $K$ has minimum degree at least two and at most three vertices of degree two in either part. A component $C_6$ or $J_0$ would use all three attachments on both sides, impossible since $K$ has at least seven vertices in each part. Thus if $K$ has a vertex of degree two, we have $f(K)<0.868 e^2$ by the table and induction. This gives $0.646e+0.210\cdot0.868 e^2<c$. If $K$ has minimum degree at least three, $u$ has degree three in $H$ and all its neighbors there are high. We get $0.646\cdot0.978+0.210 e^3<c$.

It remains to treat $i=j=3$. Suppose that a component of $K$ has minimum degree at most two and is different from $K_2,C_6,J_0$. Then its value $f$ is less than $0.868$. This is assertion (2) for at least five vertices in each part. For a smaller component of minimum degree two, the initial table gives $f\le c\tau^7<0.868$. If it has a vertex of degree one, the edge there is forced. As the component is not $K_2$, another edge at its neighbor is unused, and the unused-edge estimate gives $f<0.868$. Therefore
\[
 f(G)\le0.6351c+0.328\cdot0.868\cdot1.05<c.
\]
If $K$ is connected with minimum degree at least three, $H$ has the two vertices $u,v$ of degree two with all their neighbors high. By \eqref{e:highlow} we get $0.6351\cdot0.802+0.328e<c$.

In the remaining case $K$ has two balanced components $A,B$, each with one neighbor of $u$ and one of $v$. In each component $X$ denote these two vertices by $p_X,q_X$ and put $g(X)=\pmg(X-p_X-q_X)/D(X)$. A matching of $H$ must match $u,v$ into the same component. Therefore
\[
 f(G)\le0.328\big(f(A)f(B)+g(A)f(B)+f(A)g(B)\big).
\]
For $C_6,J_0$ the ratio $g(X)/f(X)$ is at most $1/2,2/3$, respectively, by deleting the two vertices on the cycle or the three paths. For $K_2$ the ratio is one. At minimum degree at least three, $g(X)\le0.407(1.05)^4$. Indeed if the two degrees are $p,q$, at least $p+q-1$ edges disappear and at most $p+q-2$ components remain when the vertices are adjacent. For nonadjacent vertices there is one more lost edge and at most two more components. The factor for this change is at most $(1.05)^2\tau/r<1$, and increasing either degree costs at most $1.05\tau/r<1$. This proves the stated bound starting at $p=q=3$. In particular $g(X)\le0.701$ for every remaining component other than $K_2$. If neither component is $K_2$ we get
\[
 0.328\big((1.05)^2+2\cdot1.05\cdot0.701\big)<c .
\]
If one is $K_2$, the other has at least six vertices in each part and here has minimum degree at least three. The bound is $0.328\cdot1.025(2e+0.407(1.05)^4)<c$.

\smallskip\noindent
\emph{The remaining vertices of degree two.}
Every vertex of degree two now has two neighbors of degree three. Suppose $f(G)\ge c$. In a uniform perfect matching the probability of using either edge at such a vertex is at most $0.5082$, since the remaining graph is connected and the other neighbor drops to degree two. Thus the probability is at least $1-0.5082$ as well. Two vertices of degree two cannot have a common neighbor. Otherwise at that neighbor the third edge has probability at most $2\cdot0.5082-1$. But deleting just that edge leaves a connected graph with a vertex of degree two. By induction the probability of avoiding the edge is at most $\tau/r<0.8002$, a contradiction.

Choose $x$ of degree two with neighbors $u,v$. Each of the other two neighbors of $u$, and likewise of $v$, has degree at least three. If none is high, expansion at $x$ gives two factors $1/2$ with both remaining values strictly below $c$. Otherwise label the ends so that $u$ has at least as many high neighbors as $v$. The two sets of other neighbors are disjoint. Hence in $G-x-v$ the vertex $u$ has degree two next to a high vertex. If $v$ has a further neighbor of degree three, this gives another vertex of degree two in $G-x-v$. By \eqref{e:highlow} the bound is $0.5082(c+0.802)<c$. Otherwise both $u$ and $v$ have two high neighbors. Applying the second estimate in both terms gives $2\cdot0.5082\cdot0.8201<c$. This completes the induction.
\end{proof}

\begin{proof}[Proof of Theorem~\ref{t:sparse}]
Write $d=m-3n$, $B(n,m)=a^nr^d$, and $s_0=a/2^{2/3}$.
We may suppose that every component is balanced. Observe that
\[
 w=4n-m+h(G)=n+\tfrac12\sum_{v\in V(G)}|d(v)-3|
 \ge n+|d| .
\]
The denominator admits the two forms
\begin{equation}\label{e:changebase}
 D(G)=2^{(m-n)/3}s^w
     =B(n,m)\tau^{-w}s_0^{\,h(G)-2d}.
\end{equation}
In the last factor $s_0<1$ and $h(G)\ge2d$. On a connected
component other than the four exceptions of Lemma~\ref{l:sparse},
the bound $B(n,m)$ therefore has a saving of at least $\tau^w$.
For $K_2$ and $J_0$ the same saving holds by direct substitution,
since $1.025s_0^4<1$ and $\tau^7s_0^6<1$. For $C_6$ and $H_7$
there is equality with $B(n,m)$.

Let $u$ and $v$ be the numbers of $C_6$ and $H_7$ components,
respectively. On deleting them let $n',m'$ be the part size and
edge count left. Multiplication gives the stronger assertion
\begin{equation}\label{e:stabmid}
 \pmg(G)\le B(n,m)\tau^{-n'-|m'-3n'|}.
\end{equation}
In particular equality with $B(n,m)$ holds exactly for unions of
hexagons and Heawood graphs. For $m\le3n$ put $l=3n-m$.
Then $m'-3n'=3u-l$ and $r>\tau$. Consequently
\begin{equation}\label{e:stabcubic}
 \pmg(G)\le a^n\tau^{-n'-|3u-l|-l}
 \le a^n\tau^{-(n-7v)}.
\end{equation}
This proves all assertions.
\end{proof}

\subsection{An exact answer with at most twice as many ones as rows}
Write $P(n,m)$ for the largest permanent of a square-free binary
matrix of order $n$ having at most $m$ ones. We first give an
upper bound which depends only on the difference $m-n$.
For $k\ge0$ let $p=p(k)$ be the member of $\{0,1,2\}$ satisfying
$2p\equiv k\pmod 3$, and put $\eta=3/2^{5/3}$.

\begin{theorem}\label{t:residue}
For $0\le k\le n$ we have
\[
 P(n,n+k)=\left\lfloor 3^p2^{(k-5p)/3}\right\rfloor .
\]
The right side is an upper bound for every $k\ge0$, without the
restriction $k\le n$. If $k\ge5p$, equality holds precisely for
the following direct sums, up to independent permutations of the rows and columns, whenever they fit. Take $i$ copies of
$H_7$, $p-i$ copies of $J_0$ and $(k-5p-9i)/3$ hexagons, where
$0\le i\le p$ and $k\ge5p+9i$. Complete the order with single
edges. In particular the same formula holds for $k>n$ if one
of these choices fits.
\end{theorem}
\begin{proof}
For a connected balanced graph put $k=m-n$ and suppose its
permanent is positive. We claim that
\[
 \frac{\pmg(G)}{2^{k/3}}\le\eta^{p(k)},
\]
with equality only for $K_2,C_6,J_0,H_7$. Direct substitution gives
equality for each of these graphs. We have $s_0^7=\eta$ and
$\eta^2>0.892$. For minimum degree at most two and $n\ge5$,
Lemma~\ref{l:sparse} and \eqref{e:changebase} give a ratio
less than $0.868$. If $n\le4$, a connected graph of minimum
degree one other than $K_2$ has an unused edge and the estimate
in that case gives $f<0.868$ (the join of two hexagons has $n=6$).
The small table disposes of the rest.

Suppose the minimum degree is at least three. If $w\ge14$,
the ratio is at most $s^{14}<\eta^2$. Otherwise $w=m-2n\ge n$.
For $p=0$ there is nothing further to prove. For $p=1$ we may
assume $w\le7$, leaving just $H_7$ by counting pairs. Let $p=2$,
so $k\equiv1\pmod3$. In the cubic case this leaves $n=8,11$.
Their largest permanents are $33$ and $91$, strictly below
$36$ and $144$, respectively.

Here is the small enumeration for these two values. Regard rows
as triples on $0,\ldots,n-1$. Take the triples containing $0$ to be
$012,034,056$, since a pair cannot repeat. At the first point $i$
whose degree is less than three, add triples $\{i,j,l\}$ with
$i<j<l$, allowing no repeated pair and no degree above three.
For fixed $i$ order these choices by increasing $2^j+2^l$.
Among columns still identical on the chosen rows use initial
segments, by the same least-list argument as before. This enumeration
retains $2$ and $5995$ lists, respectively,
and computes the permanent of each by row expansion.

In the noncubic case $n\ge9$, by the small table. Minimum degree
four would give $w\ge2n$. For minimum degree three the ratio
is at most $0.978s^{w}$, which suffices for $w\ge12$. In the
remaining range $9\le n<w\le11$ and $k=n+w\equiv1\pmod3$,
so $(n,w)=(9,10)$. There is exactly one vertex of degree four
in each part, all other degrees being three. A degree-three
neighbor of a degree-four vertex has exactly one high neighbor.
The first of the three estimates at minimum degree three gives
\[
 e^2(2\cdot0.407+0.3254)c\,s^{10}<0.891<\eta^2 .
\]
This proves the claim.

For a union of balanced components the sum of the individual
$p$'s is at least $p(k)$ by reduction modulo three, and $\eta<1$.
Thus the bound multiplies. Moreover $2^{k/3}\eta^{p(k)}$ increases
strictly with $k$, the successive ratios being $9/8,4/3,4/3$
starting at $k=0$. This handles an upper budget on the ones.
When $k\ge5p$ the bound is integral and equality uses the full
budget, with exactly $p$ components among $J_0,H_7$. These have
excesses $5,14$, giving the stated list. Taking $i=0$ needs
$k-p$ rows, so it works for $k\le n$. The four remaining values
$k=1,2,4,7$ give $1,1,2,4$ after rounding down. They are attained
by $\lfloor k/3\rfloor$ hexagons and single edges.
\end{proof}

\subsection{Stability and the possible values near the maximum}
There are two different changes of behavior, at $2n$ and $3n$
ones. The following consequence of the proof holds with no
regularity assumption.

\begin{theorem}\label{t:stability}
Let $G$ be a $C_4$-free bipartite graph with $n$ vertices in each part and at most $M$ edges. In each row of the table let $d$
count the vertices in one part outside the indicated components.
If $G$ has a perfect matching, then
\[
\begin{array}{c|c|l}
 \text{budget}&\text{components retained}&\text{bound for }\pmg(G)\\\hline
 n\le M\le 2n& K_2,C_6 &2^{(M-n)/3}\tau^{-d}\\
 2n\le M\le3n& C_6,H_7 &B(n,M)\tau^{-d}\\
 M=3n&H_7 &24^{n/7}\tau^{-d}.
\end{array}
\]
In particular, at any fixed positive fraction $\lambda\le1$
of the displayed bound without the factor $\tau^{-d}$, there
are at most $\log(1/\lambda)/\log\tau$ rows outside the indicated
blocks.
\end{theorem}
\begin{proof}
The last two rows are \eqref{e:stabmid} and \eqref{e:stabcubic}.
For the first, \eqref{e:changebase} gives the saving $s^w\le
\tau^{-n}$ on a connected component other than the four
exceptions. For $H_7,J_0$ the ratio is $\eta<\tau^{-7}$.
Multiply and use $m\le M$.
\end{proof}

For example a sequence with at most $3n$ ones has
$\log\operatorname{per} A=n\log a-o(n)$ if and only if, up to row
and column permutations, it is a direct sum of Heawood blocks
and a matrix of order $o(n)$ with positive permanent. Necessity
follows from the theorem. For sufficiency the remaining factor
is at least one.

\begin{theorem}\label{t:period}
Fix $0<\lambda\le1$. For square-free binary matrices all possible ratios
$\operatorname{per} A/B(n,M)\ge\lambda$ with
$2n\le M\le3n$ and at most $M$ ones belong to a finite set
independent of $n,M$. Put $x=3n-M$ and $y=M-2n$. When both $x$
and $y$ are sufficiently large the entire set of these ratios
depends only on $x\bmod 3$ and $y\bmod 7$. This includes a
description of all the attaining matrices by finitely many
remaining blocks.

For each fixed $l\ge0$, for all sufficiently large $n$,
\[
 P(n+7,3(n+7)-l)=24P(n,3n-l).
\]
Every maximizer on the left is obtained from a maximizer on the
right by adjoining a Heawood block, up to row and column permutations.
\end{theorem}
\begin{proof}
Remove all hexagons and Heawood blocks. Write $F$ for the remaining
matrix, $d$ for its order, $m_F$ for its number of ones, and
$j=M-m$ for the unused budget. By \eqref{e:stabmid},
\[
 d\le\frac{\log(1/\lambda)}{\log\tau},
 \qquad j\le\frac{\log(1/\lambda)}{\log r}.
\]
The empty remainder is allowed. For every candidate $(F,j)$
the required numbers $u,v$ of removed blocks satisfy
\[
 3u=x-3d+m_F+j,\qquad 7v=y-m_F+2d-j .
\]
Conversely nonnegative integral solutions give the direct sum
with those blocks, with ratio
$\operatorname{per}F/(B(d,m_F)r^j)$. There are finitely many
candidates and for large $x,y$ only the congruences matter.

In particular, taking $\lfloor x/3\rfloor$ hexagons and
$\lfloor y/7\rfloor$ Heawood blocks and filling the remaining
at most eight places with single edges gives ratio at least
$a^{-8}$. Thus one fixed finite list suffices for the maximum
throughout this range. When $x=l$ is fixed, the condition on
$u$ is unchanged and increasing $n$ by seven increases $v$ by
one. For sufficiently large $n$ all the candidates at $n+7$
which meet the congruences and the condition on $u$ have $v\ge1$.
Removing a Heawood block proves the last assertion.
\end{proof}

There is a useful formulation without a bipartition.

\begin{corollary}\label{c:double}
Let $G$ be a simple graph on $2n$ vertices with no quadrilateral
and at most $3n$ edges. If $v$ of its components are Heawood
graphs, then
\[
 \pmg(G)\le24^{n/7}\tau^{-(n-7v)}.
\]
\end{corollary}
\begin{proof}
The adjacency matrix $A$ is square-free, since two distinct vertices have at most one common neighbor. Moreover
$\pmg(G)^2\le\operatorname{per}A$. Indeed superpose two ordered
perfect matchings. On each even cycle of length at least four
the two alternations correspond to the two orientations, using
the first matching for the outgoing edge of the least vertex.
Double edges give transpositions. This injects the ordered pairs
into the permutations counted by the permanent.

The support graph of $A$ is the bipartite double cover of $G$.
A connected bipartite component gives two copies of itself.
Over a connected nonbipartite component the cover is connected
because an odd cycle permits both parities of walks between any
two vertices. This cover cannot be the Heawood graph, since the
original component would be cubic on seven vertices. Thus the
cover has exactly $2v$ Heawood components. Apply
\eqref{e:stabcubic} to $A$ and take square roots.
\end{proof}

\subsection{The exact maximum for almost all budgets}\label{s:exact}
We prove Theorems~\ref{t:exact} and~\ref{t:cubicexact}. We introduce a second normalization by setting $\tau=1$ only in the definition of $\varphi$. The symbols $f,c,\tau$ retain their original meanings throughout this subsection. For a balanced $C_4$-free bipartite graph $G$ with $n$ vertices in each part and $m$ edges put
\begin{equation}\label{e:phi}
 \varphi(G)=\frac{\pmg(G)}{a^n(2/a)^{m-3n}s_0^{h(G)}},\qquad
 \psi(G)=\frac{\pmg(G)}{B(n,m)}=\varphi(G)\,s_0^{\,h(G)-2(m-3n)} .
\end{equation}
Both are multiplicative on disjoint unions. Since $h(G)\ge2(m-3n)$ we have $\psi(G)\le\varphi(G)$. There is equality if the minimum degree is at least three. By \eqref{e:changebase} the number $\varphi(G)$ is at most the number $f(G)$ of Lemma~\ref{l:sparse}, so the bounds of that lemma hold for $\varphi$ as well. We call $K_2,C_6,J_0,H_7$ the basic graphs. In the following search tables and block descriptions, order refers to the order of the biadjacency matrix. Direct substitution gives
\begin{equation}\label{e:basic}
 \psi(K_2)=s_0,\qquad\psi(C_6)=1,\qquad\psi(J_0)=s_0^6,\qquad\psi(H_7)=1 ,
\end{equation}
and $\varphi<1.0498$ for each of them. Recall that the graph $D_8$ has $R_8=33$ perfect matchings, so that $\psi(D_8)=\varphi(D_8)=33/a^8$, which lies between $0.8732$ and $0.8733$. An unused edge contributes the factor $1/r<0.8002$ to $\psi$.

We begin with graphs of maximum degree at most three, for which $h=0$.
\begin{proof}[Proof of Theorem~\ref{t:cubicexact}]
Put $T=192/a^{13}$ and $t=4T/(3a)$, so $T\simeq0.52487$ and $t=4/9$. We consider connected balanced $C_4$-free bipartite graphs of maximum degree at most three which have a perfect matching. We list those which have a vertex of degree at most two and satisfy $\varphi\ge t$, and the cubic ones with $\varphi\ge T$. We claim that these graphs can be found recursively, because each of them arises from smaller listed graphs.

Let $G$ be such a graph, $G\ne K_2$. Every component of a proper subgraph of $G$ has a vertex of degree at most two, since a cubic component would already be a component of $G$. By Lemma~\ref{l:sparse} we have $\varphi\le1$ for connected graphs except for $K_2$ and $C_6$. First let $G$ have a vertex of degree at most two. If an edge $e$ is unused, then $\varphi(G)=\frac a2\varphi(G-e)$ and $\varphi(G-e)\ge1.27t$. There are at most two components. Since $1.27>1.0498$ all of them are listed. If there is no unused edge, then $G$ is 2-connected as in the proof of Lemma~\ref{l:sparse}. A cycle on $2n$ vertices has $\varphi=2(2/a^2)^n$, which decreases with $n$, equals $t$ at $n=7$ and is strictly smaller thereafter. Otherwise take a maximal path $u,x_1,\ldots,x_k,v$ with internal vertices of degree two. For $k=1$ we have
\[
 \varphi(G)=\tfrac12\bigl(\varphi(G-x_1-u)+\varphi(G-x_1-v)\bigr).
\]
Both graphs on the right are connected, and one of them satisfies $\varphi\ge t$. For $k=2$ put $H=G-x_1-x_2$ and $K=H-u-v$. Then
\[
 \varphi(G)=\frac1a\,\varphi(H)+\frac1{2a}\,\varphi(K).
\]
Hence $\varphi(H)\ge t$ or $\varphi(K)\ge2(a-1)t>1.149t$. The graph $H$ is connected and $K$ has at most two components, each meeting a neighbor of $u$ and a neighbor of $v$. In the second case they are listed, since $1.149>1.0498$. For $k\ge3$ expand at $x_2$. The two terms delete $x_1,x_2,x_3$ together with $u$ or with the next vertex after $x_3$. Both remaining graphs are connected. The factors are $1/a^2$ for a fourth vertex of degree three and $2/a^3$ for one of degree two. Their sum is less than one, and again one of the two graphs is listed. Now let $G$ be cubic. Expansion at a vertex gives three terms with the factor $a/4$. One of the three remaining graphs satisfies $\varphi\ge t$. It has exactly two vertices of degree two in each part and at most two components. Each component meets the other neighbors of both deleted vertices. Its minimum degree is at least two and it has at most two vertices of degree two in each part. Thus no component is $K_2$ or $C_6$. Each has $\varphi\le1$, so a product at least $t$ forces every component to be listed.

Consequently all graphs in question are obtained as follows, starting with $K_2$ and the cycles. Take a listed graph or the union of two listed graphs and perform one of the following operations using only old vertices of degree at most two as attachment points. All attachments respect the bipartition.
\begin{enumerate}
\item Join two vertices by an edge which is then unused.
\item Add adjacent vertices $x,u$. Join $x$ to one vertex and $u$ to two.
\item Join two vertices by a path with two or four new internal vertices.
\item Add a path $u,x_1,x_2,x_3$. Join $u$ to two vertices and $x_3$ to one.
\item Add a path $u,x_1,x_2,v$. Join $u$ to two vertices and $v$ to two.
\item If there are exactly two vertices of degree two in each part and all other degrees are three, add two adjacent vertices and join each to the two vertices of degree two in the opposite part.
\end{enumerate}
Keep the connected graphs without quadrilaterals which satisfy the bounds for $\varphi$, one from each isomorphism class, where the two parts may be interchanged. The orders are treated successively, and at a given order the first operation is applied last and repeatedly. For operations (2)--(4) the smaller graph can be taken connected, by the deletions above. In (5) a two-component source need be tried only if its product is at least $1.149t$. Indeed the alternative $\varphi(H)\ge t$ already yields (3). In (5) and (6) both new ends must meet both components of a disconnected source. We try both relative orientations of the two parts. The result is as follows. The number of listed graphs with a vertex of degree at most two is $N$, and $\max\varphi$ is their maximum rounded upwards to four decimal places. The last two columns give the number $N_3$ of listed cubic graphs and their largest permanent.
\begin{center}\small
\begin{tabular}{@{}rrrrr@{\qquad}rrrrr@{}}
\toprule
$n$&$N$&$\max\varphi$&$N_3$&$\max\per$&$n$&$N$&$\max\varphi$&$N_3$&$\max\per$\\
\midrule
1&1&1.0246&0&--&11&21\,048&0.6999&28&91\\
2&1&0.8265&0&--&12&18\,369&0.6351&15&132\\
3&3&1.0498&0&--&13&13\,953&0.6314&2&192\\
4&7&1.0000&0&--&14&11\,655&0.5977&1&320\\
5&14&0.8468&0&--&15&6\,175&0.5510&1&512\\
6&58&0.8676&0&--&16&2\,928&0.5378&0&--\\
7&295&0.8676&1&24&17&1\,188&0.5093&0&--\\
8&1\,087&0.8067&1&33&18&222&0.4822&0&--\\
9&4\,761&0.7258&3&45&19&7&0.4581&0&--\\
10&13\,676&0.7410&10&65&&&&&\\
\bottomrule
\end{tabular}
\end{center}
The search through $n=25$ gives no listed graph for $20\le n\le25$. For a least counterexample with $n>25$ a connected source would have part size at least $n-2>19$. For a disconnected source the two part sizes must sum to at least $24$. The rounded upper bounds in the table give a product less than $t$ for every such pair. All three reductions admitting disconnected sources require a product at least $t$. This proves termination. For $7\le n\le13$ the numbers in the last column also result from the direct enumeration used for $n=8,11$ in the proof of Theorem~\ref{t:residue}. It retains $1$, $2$, $38$, $498$, $5995$, $80\,278$ and $1\,124\,054$ lists, respectively.

A cubic graph is the union of its components, and they satisfy $\varphi\le1$. For the direct sums in the theorem $\varphi$ is $1$, $33/a^8$, $33^2/a^{16}$, $65/a^{10}$, $91/a^{11}$, $132/a^{12}$, $192/a^{13}$ according to $n$ modulo seven, and all these numbers are at least $T$. Therefore only listed cubic components have to be considered. Each non-Heawood component has $\varphi\le 33/a^8$, and $(33/a^8)^5<T$, so at most four such components can occur in a maximizer. The products of the largest values of $\varphi$ which are at least $T$ and involve at least two components different from $H_7$ are
\[
\begin{array}{c|ccccccc}
\text{orders}&8,8&8,9&8,10&8,11&9,9&8,8,8&8,8,9\\\hline
\varphi&0.7625&0.6604&0.6058&0.5386&0.5719&0.6659&0.5767
\end{array}
\]
together with $0.5290$ for the orders $8,8,10$ and $0.5815$ for four components of order eight. All displayed decimals here are for orientation. Comparing seventh powers gives strict inequality against the proposed value in the same residue, except for the pair $(8,8)$, which gives that value. The connected graphs of orders $14$ and $15$ have $\varphi<0.57$ and belong to the residues zero and one. For $n=9$ the graph is connected. This proves the formula for the maximum and the structure of the matrices attaining it.

The graph $D_n$ is connected and square-free, with $R_n=33,45,65,91$ perfect matchings for $n=8,9,10,11$, respectively, by Proposition~\ref{p:cyclicidentities}. The enumeration gives exactly one connected cubic graph with this count at each of these orders, namely $D_n$. Every maximizing block is equivalent to its transpose by independent row and column permutations. We verified this also for both blocks of order thirteen. The maximizing blocks at orders twelve and thirteen have the following rows, where $\mathtt a,\mathtt b,\mathtt c$ stand for $10,11,12$.
\begin{center}\small
\begin{tabular}{@{}rrl@{}}
\toprule
order&permanent&rows\\
\midrule
12&132&\texttt{056 017 129 23b 048 457 146 67b 28a 389 35a 9ab}\\
13&192&\texttt{0ac 125 237 34a 049 567 16c 178 268 589 9ab 03b 4bc}\\
13&192&\texttt{014 126 238 3ac 456 05c 067 157 489 29a 8ab 39b 7bc}\\
\bottomrule
\end{tabular}
\end{center}
\end{proof}

For the remaining theorem we also need the graphs with vertices of larger degree. Put
\[
 t_0=0.7548,\qquad t_1=0.74245,\qquad T_0=0.8506 .
\]
\begin{lemma}\label{l:list}
Let $G$ be a connected balanced $C_4$-free bipartite graph with $n\ge9$ vertices in each part which has a perfect matching.
\begin{enumerate}
\item If the minimum degree is at least three, then $\varphi(G)<T_0$.
\item If the minimum degree is at most two, then $\varphi(G)<t_0$. If moreover a vertex of degree two has a high neighbor, then $\varphi(G)<t_1$. The exceptions to these two assertions taken together are exactly the four graphs in Table~\ref{tab:exceptions}, up to isomorphism. Each has at most two high vertices.
\end{enumerate}
\end{lemma}
\begin{proof}
We induct in lexicographic order on $(n,m)$, so deletion of an unused edge is also an induction step. We define listed graphs successively for $n=1,2,\ldots$. They are connected and satisfy $\varphi\ge t_1$ if the minimum degree is at most two, and $\varphi\ge T_0$ if it is at least three. For $n\le8$ all graphs with these properties are listed. For $n\ge9$ we list those which arise from graphs already listed by the operations given at the end of the proof. This is a search for all violations, so it need not produce every low-degree graph in the interval $[t_1,t_0)$ if no degree-two vertex has a high neighbor. We shall show by induction that every graph which violates one of the inequalities in (1) or (2) is listed. The final list then gives the lemma.

First let $n\le8$. For minimum degree at least two we use the enumeration in the proof of Lemma~\ref{l:sparse}. If $G$ has a vertex of degree at most two and an unused edge $e$, then
\begin{equation}\label{e:unusedphi}
 \varphi(G)\le\tfrac a2s_0^{-2}\,\varphi(G-e)<0.8002\,\varphi(G-e).
\end{equation}
For a listed graph this gives $\varphi(G-e)>0.927$. A component of $G-e$ which is not basic has $\varphi\le0.8733$ by Lemma~\ref{l:sparse}, and $0.8733\cdot1.0498<0.927$. Hence the components are basic. An additional edge in a basic graph would give a quadrilateral, so there are two components. This includes all graphs with a vertex of degree one except $K_2$. The numbers of listed graphs are
\[
\begin{array}{c|cccccccc}
 n&1&2&3&4&5&6&7&8\\\hline
 &1&1&1&3&6&6&13&11
\end{array}
\]
up to isomorphism. Only $H_7$ and $D_8$ among them have minimum degree three. For cubic graphs with $n\ge9$ the lemma follows from the preceding proof, since $45/a^9<T_0$.

Let $n\ge9$ and let $G$ violate one of the inequalities. It suffices to estimate terms whose remaining graphs have perfect matchings. A graph $F$ which remains after a deletion is called \emph{unlisted} if one of its components is not listed or if $\varphi(F)<t_1$. For connected unlisted $F$ the induction hypothesis gives
\begin{equation}\label{e:unlisted}
 \begin{aligned}
 \varphi(F)&<T_0,&&\\
 \varphi(F)&<t_0&&\text{if }\delta(F)\le2,\\
 \varphi(F)&<t_1&&\text{if a vertex of degree two has a high neighbor.}
 \end{aligned}
\end{equation}
We show that at least one of the smaller graphs used in each reduction is listed. Suppose, to the contrary, that they are all unlisted. An unused edge is treated directly. By induction every smaller connected nonbasic graph has $\varphi\le0.8733$. For part sizes at most eight this follows from Lemma~\ref{l:sparse} and the small table, and at larger sizes it follows from the two assertions and the values of the four exceptions in Table~\ref{tab:exceptions}. The factors are those of \eqref{e:loss} for $\tau=1$, with the greatest possible loss $u$ in $h$. Increasing a degree from four onwards multiplies them by at most $\frac a2s_0^{-2}<0.8002$, so that it suffices to consider the smallest degrees.

\smallskip\noindent
\emph{Minimum degree at least three.}
An unused edge gives at most $0.8002$. After its deletion the minimum degree is at least two and at most one vertex per part has degree two. Thus no component is $K_2$ or $C_6$ and the remaining product is at most one. Apart from the cubic case, already treated, assume all edges are used. Let the minimum degree be three and expand at a vertex $x$ of degree three with a high neighbor. If a remaining graph $F$ is disconnected, it has two components, since all edges are used. None of them is $K_2$, $C_6$ or $J_0$, because all degrees are at least two and at most two vertices of degree two are on the side of the neighbors of $x$. A Heawood component contributes one, so in its presence the other component is unlisted and determines both the product and whether the minimum degree is at most two. If there is none, then $\varphi(F)<t_1$ or one of the components is unlisted and $\varphi(F)<0.8733\,T_0<t_0$. So the first two bounds in \eqref{e:unlisted} hold for $F$. Any neighbor of $x$ of degree three has degree two in the terms where it survives. For example, if there is exactly one high neighbor, deleting a degree-three neighbor loses at most three units in $h$, giving $(a/4)s_0^{-3}<0.40333$. Deleting the high neighbor costs at most $(a^2/8)s_0^{-4}<0.32013$, using degree four for that neighbor. For one, two or three high neighbors the resulting bounds are
\[
 (2\cdot0.40333+0.32013)\,t_0<T_0,\qquad
 0.4067\,T_0+2\cdot0.3228\,t_0<0.8333,\qquad
 3\cdot0.3254\,T_0<0.8304 .
\]
Suppose the minimum degree is at least four. After deleting the ends of an edge, no component can be $H_7$ or $D_8$. Every vertex in such a component would need an extra neighbor among the deleted vertices. Yet an outside vertex has at most one neighbor in $H_7$ and at most two in $D_8$. Indeed the three-element neighborhoods of those neighbors inside the component must be pairwise disjoint to avoid a quadrilateral. In $H_7$ every pair of vertices in the same part already has a common neighbor. The remaining components all have minimum degree at least three. Their part sizes are consequently at least nine by the small table and each has $\varphi<T_0$ by induction. If the minimum degree is four and a larger degree occurs, expansion as in Lemma~\ref{l:sparse} gives $(3\cdot0.2604+0.2084)T_0<T_0$. For larger minimum degree we have $5\cdot0.1667\,T_0<T_0$. Each further increase of the minimum degree multiplies the last bound by at most $\frac65(0.8002)^2<1$.

Finally let $G$ be 4-regular. Then $n\ge13$. Delete adjacent vertices $x,y$, then a neighbor $r\ne x$ of $y$ and a neighbor $z\ne y$ of $r$. No neighbor of $x$ is adjacent to a neighbor of $y$, except for $x$ and $y$ themselves. So $r$ has degree three after the first deletion and all its neighbors are high. The factors are at most $0.2604$ and $0.3254$. Let $F$ be the remaining graph. Since $x$ and $r$ have only the common neighbor $y$, and $y$ and $z$ only $r$, exactly five vertices in each part of $F$ have degree three. All others have degree four. In particular no component of $F$ is cubic, as a cubic graph has at least seven vertices in each part. Thus all components have part size at least nine. If $F$ is disconnected, then $\varphi(F)<T_0^2<t_0$ by induction. If $F$ is connected, we expand at one of the three remaining neighbors $p$ of $x$. Its degree is three. It is adjacent to no neighbor of $y$ and to at most one neighbor of $z$. Thus it has at least two high neighbors, and we want to apply the preceding bounds. Let $F'$ be one of the graphs remaining after this expansion. The six deleted vertices span at least five edges, namely $xy,yr,rz,xp$ and the edge at $p$ chosen in the last expansion. Thus at most $12-5=7$ surviving vertices in either part have lost a neighbor. It follows that $F'$ has at least $n-10\ge3$ high vertices in each part, while an exception in (2) has at most two in all. Its part size is $n-3\ge10$. Thus \eqref{e:unlisted} holds by induction for connected $F'$, irrespective of whether it was generated. If $F'$ is disconnected, its components are not $K_2$, $C_6$ or $J_0$, as above. They are not $H_7$ or $D_8$ either, because each of their vertices would have to be adjacent in $G$ to one of the three deleted vertices in the opposite part. These have at most three neighbors in $H_7$ and at most six in $D_8$. By Lemma~\ref{l:sparse} and induction each component has $\varphi<0.868$, and $(0.868)^2<t_0$. Therefore $\varphi(F)<0.8333$ in all cases, and
\[
 \varphi(G)<4\cdot0.2604\cdot3\cdot0.3254\cdot0.8333<T_0 .
\]

\smallskip\noindent
\emph{Minimum degree at most two.}
If there is an unused edge $e$, then \eqref{e:unusedphi} again gives $\varphi(G-e)>0.927$. By induction the components of $G-e$ which are not basic have $\varphi\le0.8733$. So $G$ arises from two basic graphs by adding an edge. Otherwise all edges are used. Thus $G$ is 2-connected and its minimum degree is two. If a vertex of degree two has a high neighbor, we take the following path through such a vertex, and we have to contradict $\varphi(G)\ge t_1$. Otherwise we have to contradict $\varphi(G)\ge t_0$. Let $u,x_1,\ldots,x_k,v$ be a maximal path with internal vertices of degree two and $i=d(u)\le j=d(v)$. Cycles have $\varphi<0.3$.

Let $k=1$. The two remaining graphs are connected. If $i=j=3$, let $p$ and $q$ be the numbers of high neighbors of $u$ and $v$. The factors for deleting $u$ and $v$ are $\frac12s_0^{-p}$ and $\frac12s_0^{-q}$. In the first case $v$ remains with degree two and $q$ high neighbors, and conversely. For $p=q=0$ both remaining graphs have $\varphi<t_0$, and so has $G$. Otherwise the largest bounds are
\[
 \tfrac12(s_0^{-2}t_0+t_1)<t_0\quad(p=2,\,q=0),\qquad s_0^{-2}t_1<t_0\quad(p=q=2).
\]
Let $i=3$ and $j=4$. If both other neighbors of $u$ are high, we get at most $0.5123\,T_0+0.4067\,t_1<0.738$. Otherwise a vertex of degree at most two remains in both cases and the bound is $(0.5082+0.4067)t_0<0.691$. For $i=j=4$ the bound is $2\cdot0.4100\,T_0<0.698$. All three are less than $t_1$. For $i=3$, $j>4$ the degree of $u$ still drops to two when $v$ is removed, and both subcases use the same bounds. For $i,j\ge4$ the last bound applies by monotonicity.

Let $k\ge3$ and expand at $x_2$ as before. The remaining graphs are connected. For a deleted fourth vertex of degree $2,3,4$ the factor is at most $0.5207,0.4133,0.3307$, respectively. For $k\ge4$ the deletion of $u$ leaves a vertex of degree one. If $k=3$ we have at most $2\cdot0.4133\,T_0<0.704$. If $k\ge4$ and $i=3$, a vertex of degree at most two remains in both cases, and the bound is $(0.4133+0.5207)t_0<0.706$. If $k\ge4$ and $i\ge4$ it is $0.3307\,t_0+0.5207\,T_0<0.693$.

Let $k=2$, $H=G-x_1-x_2$ and $K=H-u-v$. The graph $H$ is connected. The number $\varphi(G)$ is the sum of a multiple of $\varphi(H)$ and a multiple of $\varphi(K)$. For $i=j=3$ let $q$ be the number of high vertices among the four other neighbors of $u$ and $v$. Then the factors are $1/a<0.6351$ and $\frac1{2a}s_0^{-q}$. If $q\ge1$, then $\varphi(H)<t_1$. The second factor is at most $0.3228,0.3255,0.3281$ for $q\le2,3,4$. Suppose that $K$ is connected. For $q\le3$ it has a vertex of degree at most two, and we get at most $(0.6351+0.3255)t_0<t_0$. For $q=4$ we get at most $0.6351\,t_1+0.3281\,T_0<0.751$. Now let $K$ have two components $X,X'$, each with one neighbor of $u$ and one of $v$. If neither is basic, then $\varphi(K)<t_0$ since either the product is below $t_1$ or an unlisted component gives the bound $0.8733\,T_0$, and the bound is $(0.6351+0.3281)t_0$. If $\varphi(K)<t_1$, the same bound holds. So let $X$ be basic and $X'$ not listed. In case $\delta(X')\le2$ the bound is
\[
 0.6351\,t_0+0.3281\cdot1.0498\,t_0<t_0 .
\]
If $\delta(X')\ge3$, both its neighbors of $u$ and $v$ are high in $G$, so $q\ge2$. For $X=J_0,H_7$ we have $\varphi(X)=1$ and the bound for $q=4$ is as before. For $X=K_2$ we have $q=2$ and the bound $0.6351\,t_1+0.3228\cdot1.0246\,T_0<0.7529$. For $X=C_6$ we use the formula at the end of the case $k=2$ in the proof of Lemma~\ref{l:sparse}. Here we use $D_0(Y)=a^n(2/a)^{m-3n}s_0^{h(Y)}$ for a component $Y$ of part size $n$ and size $m$, and $g_0(Y)=\pmg(Y-p_Y-q_Y)/D_0(Y)$ with the same attachment vertices as before. Then $g_0(X)\le\frac12\varphi(X)$ and $g_0(X')\le0.407(1.05)^4<0.495$. It gives
\[
 \varphi(G)\le0.3228\cdot1.0498\,(1.5\,T_0+0.495)<0.61 .
\]
For $i=3$, $j\ge4$ the factors are at most $0.6403$ and $0.2625$, and $H$ has the vertex $u$ of degree two. Here $K$ has at most two components, and $\varphi(K)<1.0498\,T_0$ if it is unlisted. The bound is $0.6403\,t_0+0.2625\cdot1.0498\,T_0<0.718$.

For $i=j=4$ the factors are at most $0.6455$ and $0.2100$. If $\delta(H)\le2$, then $\varphi(K)\le(1.0498)^3$ is sufficient, since $0.6455\,t_0+0.2100(1.0498)^3<0.731$. Let $\delta(H)\ge3$. Two vertices in the same part of a basic graph have a common neighbor, except in $K_2$. So $u$ and $v$ have at most one neighbor each in a basic component of $K$. The vertices of degree less than three in $K$ are adjacent to $u$ or $v$. Hence all basic components of $K$ are Heawood graphs. If there is another component, then $\varphi(K)\le0.8733$ and the bound is $0.6455\,T_0+0.2100\cdot0.8733<0.733$. If not, there are three Heawood components. Deleting a row vertex and a column vertex of a Heawood graph leaves at most eight perfect matchings. For row zero the seven minors of $I+P_7+P_7^3$ have permanents $8,8,6,8,6,6,6$ by row expansion. Translation gives the other rows. So $G$ has at most $24^3+3\cdot8\cdot24^2=2\cdot24^3$ perfect matchings, and $\varphi(G)<0.42$. For $i\ge4$, $j\ge5$ the bound $0.6455\,T_0+0.1681<0.718$ suffices if $\delta(H)\ge3$. If $\delta(H)\le2$, each increase of a degree costs a factor $0.8002\cdot1.0498<1$ in the second term as before. All bounds for $j\ge4$ are less than $t_1$.

For clarity, the inverse operations have a common description. Insert a path on two or four new vertices, with one end in each part. Attach the ends to nonempty sets of old vertices in the opposite parts. For two new vertices the smaller of the two attachment sizes is one or two. The second possibility comes from expansion at a degree-three vertex. For four new vertices both sizes may be arbitrary. In a two-component source both ends must meet both components, by 2-connectivity, and the product of the two listed values must be at least $t_1$. The remaining operation joins two basic graphs by one edge. In that case the individual graphs are listed, even when one has minimum degree three.

The calculation for $9\le n\le24$ gives $0,4,2$ graphs of minimum degree at most two for $n=9,10,11$, and none thereafter. It gives no graph of minimum degree at least three. Two graphs at $n=10$ have $m=29$, $h=2$, $\pmg=54$ and $\varphi<0.744$. Neither has a degree-two vertex next to a high vertex. The four remaining graphs are in Table~\ref{tab:exceptions}. Since all listed sources have part size at most eleven, the two-source operations cannot first produce a larger example beyond $2\cdot11+2=24$. This completes the induction.
\end{proof}

\begin{table}[htbp]
\centering\small
\caption{The four exceptions in Lemma~\ref{l:list}. Entries in the last column are row neighborhoods, with $\mathtt a=10$. The displayed values of $\varphi$ are rounded.}\label{tab:exceptions}
\begin{tabular}{@{}rrrrrl@{}}
\toprule
$n$&$m$&$h$&$\pmg$&$\varphi$&Rows\\
\midrule
10&28&1&48&0.833179&\texttt{013 02 12 345 367 468 578 569 479 389}\\
10&29&2&56&0.771511&\texttt{08 1238 145 246 356 347 257 167 89 019}\\
11&31&2&72&0.800148&\texttt{0124 03 13 23 456 478 579 689 67a 58a 49a}\\
11&31&1&72&0.793701&\texttt{012 034 13 23 456 478 579 689 67a 58a 49a}\\
\bottomrule
\end{tabular}
\end{table}

\begin{lemma}\label{l:second}
Let $G$ be a connected balanced $C_4$-free bipartite graph with a perfect matching. If $G$ is neither basic nor isomorphic to $D_8$, then $\psi(G)<T_0=0.8506$.
\end{lemma}
\begin{proof}
If there is an unused edge, then $\psi(G)<0.8002$. In particular we may suppose that the minimum degree is at least two. Let it be equal to two. For $n\ge8$ Lemma~\ref{l:sparse} gives $\psi(G)\le f(G)<c<0.847$. For $n\le7$ we have $\psi(G)\le f(G)\le c\tau^7<0.847$ or one of the triples $(12,4,4)$, $(13,3,4)$, $(14,3,5)$, $(17,3,8)$ of the table there. For these $\psi(G)<0.82$. If the minimum degree is at least three, the small table and the uniqueness at $n=7,8$ in Theorem~\ref{t:cubicexact} imply $n\ge9$, and $\psi(G)=\varphi(G)<T_0$ by Lemma~\ref{l:list}.
\end{proof}

The preceding lemma allows us to determine all permanents in a fixed interval below the bound in Theorem~\ref{t:sparse}. We give the result for a budget $M$, since the number of ones need not be prescribed.

\begin{theorem}\label{t:ratios}
Let $2n\le M\le3n$, $x=3n-M$ and $y=M-2n$. Put
\[
 \gamma=33/a^8,\qquad s_0=a/2^{2/3},\qquad
 w\equiv 2x\pmod3,\quad w\equiv-y\pmod7,\quad 0\le w\le20.
\]
Write $w=6p_0+q_0$, where $0\le q_0<6$.
Among square-free matrices $A$ of order $n$ with at most $M$ ones, the following are all the values of $\per A/B(n,M)$ which are at least $0.8506$.
\begin{enumerate}
\item The value $s_0^w$ occurs if and only if $x\ge 2q_0+3p_0$.
\item The value $\gamma s_0^q$, $0\le q\le3$, occurs if and only if
\[
 x=2q+3u,\qquad y=8-q+7v
\]
for some nonnegative integers $u,v$.
\end{enumerate}
In (1) all the attaining graphs are the direct sums of $q$ single edges, $p$ copies of $J_0$, $u$ hexagons and $v$ Heawood graphs, where
\[
 q+6p=w,\qquad 2q+3p+3u=x,\qquad p-q+7v=y
\]
and all multiplicities are nonnegative integers. In (2) take one $D_8$, $q$ single edges, $u$ hexagons and $v$ Heawood graphs. Whenever (1) occurs it gives the maximum. Otherwise (2) gives the maximum if it occurs, and then $u=0$.
\end{theorem}
\begin{proof}
Suppose $A$ has $m$ ones and a positive permanent. The ratio in question is
\[
 r^{m-M}\prod_F\psi(F),
\]
where $F$ runs over the components of its graph. Each factor is at most one. As $1/r<0.8002$, we must have $m=M$ to reach the stated interval. Lemma~\ref{l:second} leaves only the four basic components and $D_8$. The comparisons needed below are
\[
 \max\{s_0^{21},\gamma s_0^4,\gamma^2\}<0.8506
    <s_0^{20}<\gamma s_0^3 .
\]
They follow on taking twenty-first powers, using $s_0^{21}=27/32$ and $\gamma^{21}=33^{21}/24^{24}$.

First suppose that $D_8$ does not occur. With the multiplicities in (1), the ratio is $s_0^{q+6p}$ by \eqref{e:basic}, so $q+6p\le20$. Counting the rows and the ones gives
\[
 x=2q+3p+3u,\qquad y=p-q+7v.
\]
Consequently $q+6p$ satisfies the two congruences defining $w$ and hence equals $w$. Subject to $q+6p=w$, the least possible $2q+3p=2w-9p$ is attained at $p=p_0$, $q=q_0$. Conversely, if $x\ge 2q_0+3p_0$, set
\[
 u=(x-2q_0-3p_0)/3,\qquad v=(y+q_0-p_0)/7 .
\]
Both are integers and $u\ge0$. Also $y+q_0-p_0\ge-3$, so divisibility by seven gives $v\ge0$. This proves (1).

If $D_8$ occurs, the comparisons above allow just one copy, no $J_0$ and at most three single edges. Counting as before gives (2), including its converse. For fixed $x,y$ there is at most one such $q$, since $y\equiv 1-q\pmod7$. In this case $w=q+6$, so the value in (1), when available, is larger, as $s_0^6>\gamma$ by $3\cdot24>2\cdot33$. Indeed we may replace $D_8$ and a hexagon by $J_0$ and a Heawood graph of the same total order and size. Thus (2) gives a maximum only when $u=0$.
\end{proof}

There are therefore exactly $25$ different ratios in this interval as $n,M$ vary, and at most two for any given $n,M$. All $21$ powers of $s_0$ occur by taking $p_0,q_0$ as above and adding sufficiently many Heawood blocks. The other four occur with $u=0$. Taking twenty-first powers distinguishes the two sets by the prime $11$. For instance $n=17$, $M=47$ gives $x=4$, $y=13$ and $w=8$. Only (2) applies. Thus $P(17,47)=33\cdot24=792$, attained only by $D_8$, a Heawood graph and two single edges.

\begin{proof}[Proof of Theorem~\ref{t:exact}]
Every choice in the displayed maximum gives a direct sum of the indicated blocks, completed by single edges. For $k\le n$ one such choice attains the maximum by Theorem~\ref{t:residue}. Now suppose $n\le k\le2n-14$ and take $M=n+k$. In Theorem~\ref{t:ratios} we have $x\ge14$. Since $6p_0+q_0\le20$ and $q_0\le5$, we have $2q_0+3p_0\le16$. This last quantity is congruent to $x$ modulo three. Hence it cannot exceed $x$. Part (1) now gives both the maximum and the assertion concerning all maximizers.
\end{proof}

\begin{corollary}\label{c:gap}
Let $A$ be a square-free binary matrix of order $n$ with at most $3n$ ones. If $A$ is not up to permutations of rows and columns a direct sum of Heawood matrices, then
\[
 \per A\le33\cdot24^{(n-8)/7}.
\]
Equality holds precisely if the graph of $A$ is the disjoint union of $D_8$ and Heawood graphs. In particular the right side is the largest permanent for $n\equiv1\pmod7$, $n\ge8$.
\end{corollary}
\begin{proof}
We may suppose that $\per A>0$. Let $m\le3n$ be the number of ones. Then $\per A$ is the product of $a^nr^{m-3n}$ and the numbers $\psi$ of the components. If a component is not basic, its factor is at most $33/a^8$ by Lemma~\ref{l:second}, with equality only for $D_8$. Equality in the corollary then requires $m=3n$ and $\psi=1$ for all other components, which excludes hexagons. If all components are basic but not all of them are Heawood graphs, then $m\le3n-2$ and $r^{-2}<0.65$.
\end{proof}

\subsection{The same maximum without a bipartition}

The double cover gives the correct exponent in the sparse range.
There is a small difficulty with the constant. When $k\equiv1\pmod3$,
taking a square root only gives the factor $\eta^{1/2}$ in place of
$\eta^2$. We use the connected estimate once more to settle this case.

\begin{theorem}\label{t:general}
Let $G$ be a simple graph on $2n$ vertices containing no quadrilateral.
If $G$ has at most $n+k$ edges, $k\ge0$, then
\[
 \pmg(G)\le\left\lfloor3^{p(k)}2^{(k-5p(k))/3}\right\rfloor,
 \qquad 0\le p(k)\le2,\qquad 2p(k)\equiv k\pmod3 .
\]
For every $0\le k\le n$ this is the exact maximum. In particular
requiring $G$ to be bipartite does not change this maximum.
Whenever $k\ge5p(k)$, equality in the displayed bound occurs precisely for the disjoint unions specified in Theorem~\ref{t:residue}. In particular every such equality graph is bipartite.
\end{theorem}

\begin{proof}
Write $U(k)=2^{k/3}\eta^{p(k)}$. We prove $\pmg(G)\le U(k)$ first for a connected graph having a perfect matching and exactly $n+k$ edges. The bipartite case follows from the proof of Theorem~\ref{t:residue}. We show that the inequality is strict for every connected nonbipartite graph.

Let $F$ be its bipartite double cover, with $2n$ vertices in each part and $2(n+k)$ edges. It is connected and $C_4$-free. The injection in Corollary~\ref{c:double} and Theorem~\ref{t:residue} give
\[
 \pmg(G)^2\le\pmg(F)\le2^{2k/3}\eta^{p(2k)}.
\]
For $k\equiv0,2\pmod3$ we have $p(2k)=2p(k)$. Equality would require $F$ to be one of $K_2,C_6,J_0,H_7$. Three have odd part size and $J_0$ has an odd number of edges, so none is possible.

For $k\equiv1\pmod3$ we need the stronger factor $\eta^4=s_0^{28}$ for the square of the count. At $k=1,4,7$ the preceding bound for the square gives $3/2,6,24$, respectively. Thus the integer counts are at most $1,2,4$, strictly below the respective unrounded values.

Let $k\ge10$. Then $n\ge4$, since a $C_4$-free graph on at most six vertices cannot have $n+10$ edges. Indeed $\sum_v\binom{d(v)}2\le\binom{2n}2$ by counting common neighbors. Put $d=n+|k-2n|\ge4$. For the cover, \eqref{e:changebase} gives $w(F)\ge2d$, and the normalization \eqref{e:phi} gives
\[
 \pmg(F)=2^{2k/3}s_0^{w(F)}\varphi(F).
\]
If $\delta(F)\le2$, its part size is at least eight and Lemma~\ref{l:sparse} gives $\varphi(F)\le f(F)<c<0.847$. If $\delta(F)\ge3$, the part size cannot be eight, since the small-order table forces a cubic graph there and hence $k=8$. Thus Lemma~\ref{l:list}(1) gives $\varphi(F)<T_0$. In both cases $\varphi(F)<T_0<s_0^{20}$. It follows that
\[
 \pmg(G)^2<2^{2k/3}s_0^{2d+20}\le 2^{2k/3}s_0^{28}=U(k)^2 .
\]

For a disconnected graph with a perfect matching, each component has even order and nonnegative excess. The component excesses add. Since $\sum_i p(k_i)\ge p(\sum_i k_i)$ and $\eta<1$, the bounds multiply, strictly if any component is nonbipartite. Strict monotonicity of $U$ handles unused budget. For $k\ge5p(k)$ the bound is integral, so every equality graph is bipartite and Theorem~\ref{t:residue} gives the classification. Its constructions also attain the rounded bound throughout $0\le k\le n$.
\end{proof}

\subsection{Equality in the four rounded cases}
Let $G^+$ denote the spanning subgraph of $G$ consisting of the edges in at least one perfect matching. The possible unused edges are unrestricted subject to the original budget and the exclusion of quadrilaterals.

\begin{corollary}\label{rounded}
Suppose $0\le k\le n$, $|V(G)|=2n$, $|E(G)|\le n+k$ and $G$ has no quadrilateral. For $k=1,2,4,7$ equality in Theorem~\ref{t:general} holds precisely when $G^+$ has the following form, with single edges added to complete the order.
\begin{enumerate}
\item For $k=1,2$ there is no other component.
\item For $k=4$ there is one cycle of length six or eight.
\item For $k=7$ there are either two hexagons, a hexagon and an octagon, or a single component from the following list. Each pair of digits denotes an edge.
\[
\begin{array}{c|l}
 |V|&E\\ \hline
 8 &01,\ 02,\ 03,\ 12,\ 16,\ 27,\ 34,\ 35,\ 45,\ 46,\ 57\\
 10&01,\ 04,\ 05,\ 16,\ 17,\ 23,\ 24,\ 28,\ 36,\ 39,\ 59,\ 78\\
 10&02,\ 03,\ 04,\ 05,\ 16,\ 17,\ 18,\ 19,\ 26,\ 37,\ 48,\ 59
\end{array}
\]
\end{enumerate}
\end{corollary}
\begin{proof}
Deleting unused edges does not alter the count. In $G^+$ a component with a unique matching is a single edge. A component with exactly two matchings is their alternating cycle. On $2r$ vertices a cycle uses excess $r\ge3$. The required counts are $1,1,2,4$ respectively. This settles all possibilities except a connected component with four perfect matchings and every edge used.

Write $l$ for its excess and $2r$ for its order. Then $6\le l\le7$ by the bound $2^{l/3}$. The minimum degree is at least two, so $r\le l$. The component has no cut vertex, by the same parity argument as for unused edges in Lemma~\ref{l:sparse}. If $r=l$ it is a cycle. If $r=l-1$, the total excess of the degrees above two is two. A single vertex of degree four would be a cut vertex. Two of degree three give three paths between them. In this case the edge chosen at the first end determines all other choices, so there are at most three matchings. Thus $r\le5$. Counting pairs of neighbors excludes $r\le3$.

For completeness the list for $r=4,5$ can be obtained as follows. On vertices $0,\ldots,2r-1$ choose the neighbors of $0$ as $1,\ldots,d$ for each $2\le d\le 2(l-r)+2$. At each successive vertex take every subset of the later vertices as its remaining neighbors, requiring degree at least two and no pair of vertices with two common neighbors. Among later vertices with identical current neighborhoods take an initial segment. Stop when $r+l$ edges have been chosen. Keep the connected graphs of minimum degree at least two for which the list of perfect matchings has size four and covers every edge. Compare the retained graphs with the displayed representatives by testing degree-preserving bijections. For $l=6$ the list is empty. For $l=7$ the three rows above occur $9,20,3$ times respectively before repetitions are removed. Conversely the graphs in these rows have four matchings each.
\end{proof}

\subsection{The largest distinct values for an arbitrary edge budget}

There is a uniform way of determining any prescribed number of
the largest counts, even for graphs which need not be bipartite.
The order of the remaining graph is bounded by a linear function of
the number of values requested, independently of the order of
the original graph. We include the dependence on the budget
since the components which can be removed change at $2n$.

\begin{theorem}\label{t:top}
Let $n\le M\le3n$ and $j\ge1$. Consider all quadrilateral-free
graphs of order $2n$ and size at most $M$, or restrict to the
bipartite members of this class. The largest $j$ distinct positive
matching counts, or all such counts if fewer occur, and all graphs
attaining them are given by the following finite rule. Here
a matching count means the number of perfect matchings. Put
\[
 L=\left\lceil\frac{(7j+8)\log 2}{\log\tau}\right\rceil,
 \qquad
 J=\left\lceil\frac{(7j+8)\log 2}{\log r}\right\rceil,
 \qquad r=24^{1/7}/2^{1/3}.
\]
For each of the two ranges retain the indicated components
separately.
\[
\begin{array}{c|cc|c}
 &\text{first}&\text{second}&\text{upper bound }U(n,M)\\\hline
 n\le M\le2n & K_2&C_6&2^{(M-n)/3}\\
 2n\le M\le3n&C_6&H_7&B(n,M)
\end{array}
\]
Take all quadrilateral-free graphs $F$ in the chosen class on $2d\le2L$ vertices with at most
$3L$ edges, omitting those having a retained component or no
perfect matching. Include the empty graph. For each integer
$0\le e\le J$ solve for the multiplicities $u,v$ of the two
retained components, writing $m_F=|E(F)|$.
\[
\begin{array}{ll}
 u+3v=n-d,\quad u+6v=M-e-m_F & (M\le2n),\\
 3u+7v=n-d,\quad6u+21v=M-e-m_F & (M\ge2n).
\end{array}
\]
Keep the nonnegative integral solutions. Sort the distinct values
$\pmg(F)2^v$ or $\pmg(F)2^u24^v$, respectively, and take the
first $j$ in descending order, with all ties, up to isomorphism. In particular the
whole calculation requires at most
$2^{O(j\log(j+1))}(n+1)^{O(1)}$ bit operations.
\end{theorem}

\begin{proof}
The estimates of Theorem~\ref{t:stability} extend to arbitrary
graphs by the double cover argument just given. In the first
range a connected nonbipartite component with a perfect matching
cannot have cover $C_6$, since it would have order three. In
the second range the same observation and the exclusion of
$H_7$ in Corollary~\ref{c:double} apply. More precisely, for
$e=M-|E(G)|$ we obtain
\[
   \pmg(G)\le U(n,M)r^{-e}\tau^{-d}.
\]
In the first range use $2^{1/3}\ge r$. In the second use
\eqref{e:stabmid} at the actual edge count, which is valid
also below $2n$. It gives the additional factor
$\tau^{-|m_F-3d|}$. In the first range we use the degree excess to obtain the same additional factor. By \eqref{e:changebase}, on the
remaining components in that range we have a saving of at least
$\tau^{-w}$, where $w=4d-m_F+h(F)$, and hence
$w\ge d+|m_F-3d|$. For $J_0$ and $H_7$ this follows directly
from $w=7$ and $\eta<\tau^{-7}$. For nonbipartite components
apply the same bound to the double cover and take square roots.
Thus in both ranges we may strengthen the estimate to
\[
       \pmg(G)\le U(n,M)r^{-e}\tau^{-d-|m_F-3d|}.
\]

We next give a lower bound for the last requested value.
For $M\le2n$ take $\lfloor(M-n)/3\rfloor$ hexagons and fill
the remaining places with single edges. If there are at least
$j-1$ hexagons, replace successively up to $j-1$ of them by
single edges. This gives $j$ distinct counts at least
$2^{-j}U(n,M)$. Otherwise $U(n,M)\le 2^j$, and every positive
value suffices. For $M\ge2n$ start with the two rounded numbers
of blocks in the proof of Theorem~\ref{t:period}. The initial
ratio is at least $a^{-8}$. Replacing any one of these blocks
by single edges decreases the count by a factor at most $24$.
If fewer than $j-1$ blocks are available, $n\le7j+8$ and
$U(n,M)\le a^{7j+8}$. Thus in all cases the last requested
value is at least $2^{-(7j+8)}U(n,M)$.

Combining the estimates gives $e\le J$ and
$d+|m_F-3d|\le L$, whence $m_F\le3L$. The two equations in
each range now count vertices and edges. Conversely every graph
so obtained satisfies the original restrictions. There are at
most $2^{O(L\log(L+1))}$ choices of labeled graphs on at most
$2L$ vertices with at most $3L$ edges. Expanding at a vertex
counts their matchings within the same bound. The multiplicities
are uniquely determined, and the resulting integers have
polynomial bit length in $n+1$. This proves the assertion.
\end{proof}

\begin{corollary}\label{fixed-top}
For fixed $j$, in the interior of the first range the largest
$j$ counts divided by $2^{(M-n)/3}$, together with their possible
remainders $F$, depend only on $(M-n)\bmod3$. In the second
range the corresponding data after division by $B(n,M)$ depend
only on $(3n-M)\bmod3$ and $(M-2n)\bmod7$. Here interior means
that the distances from both ends of the indicated interval
exceed a constant depending only on $j$.
\end{corollary}
\begin{proof}
In each range the two multiplicities are positive for all
candidates once the two distances are large enough. Only the
integrality conditions in Theorem~\ref{t:top} remain.
The two retained blocks attain the corresponding upper bound,
so after division the value for each candidate depends only on
$F$ and $e$.
\end{proof}

\section{Short relations and the growth of the count}\label{s:rates}
The comparison in Lemma~\ref{l:fiber} is useful when a relation is fixed. The next estimate is uniform, including sequences in which the two periods have very different lengths. Write
\[
 h_0=\int_{\mathbb T^2}\log|1+X+Y|\,dX\,dY
     =\int_{\mathbb T}\log^+|1+Y|\,dY .
\]
The last equality is Jensen's formula. This is the honeycomb entropy per vertex of one part. For the asymptotic expansion of dimer counts on tori see Kenyon, Sun and Wilson \cite{KSW}. Lavi \cite{Lavi} studies sharp uniform lower bases for circulants of fixed degree.

\begin{theorem}\label{t:growth}
There are absolute constants $c,C>0$ such that for every connected cubic translation graph,
\begin{equation}\label{e:gap}
 c\,\frac{n}{\ell^2}\le \log\pmg(G)-nh_0\le C\,\frac{n}{\ell^2}.
\end{equation}
Consequently $\pmg(G)^{1/n}\to\exp h_0$ exactly when $\ell\to\infty$. The complete set of subsequential limits of $n^{-1}\log\pmg(G)$ as the group order tends to infinity is
\[
 \{h_0\}\ \cup\ \{M_{d,b}:d\ge2,\ 0\le b\le d/2,\ d,b\in\Z\}.
\]
\end{theorem}

\begin{proof}
We first prove the lower bound. With $d=\ell$ and $b$ as in \eqref{e:short}, the mean of $m_{d,b}$ over the circle is $h_0$. For $-1/2\le u\le1/2$ put
\[
 r(u)=\min\{2\cos(\pi u),(2\cos(\pi u))^{-1}\},
\]
with endpoint values zero. For a positive multiple $j$ of six, the Fourier coefficient of $m_{d,b}(e^{2\pi i v})$ at frequency $j$ is
\begin{equation}\label{e:coeff}
 -\frac{1}{2dj}\int_{-1/2}^{1/2}r(u)^{dj}
               \cos\big(\pi j(d-2b)u\big)\,du.
\end{equation}
Indeed $1+e^{2\pi i u}=2\cos(\pi u)e^{\pi i u}$. Factor out the larger modulus in \eqref{e:md} and use the Fourier coefficient $-a^j/(2j)$ of $\log|1-ae^{2\pi i v}|$ for $0\le a<1$. Conjugation removes the sine term and even $j$ removes the sign. The two equality points in $u$ have measure zero. The absolute integral of the logarithmic remainder in $v$ is bounded uniformly in $a$, since it has mean zero and positive part at most $\log2$.

Let $N=dj$ and $\beta=1-2b/d$. The integral in \eqref{e:coeff}, multiplied by $N$, is
\[
 2\int_{\mathbb R}e^{-\pi\sqrt3 |x|}\cos(\pi\beta x)\,dx+o(1)
   =\frac{4\sqrt3}{\pi(3+\beta^2)}+o(1)
\]
as $N$ tends to infinity, uniformly for $0\le\beta\le1$. To see this, use evenness and set $u=1/3+x/N$ on the positive half. The phase at $1/3$ is a multiple of $2\pi$. The derivative of $\log(2\cos(\pi u))$ there is $-\pi\sqrt3$. On $[0,1/2]$ we have $r(u)\le e^{-c_1|u-1/3|}$ for an absolute $c_1>0$, by continuity and the nonzero derivative. Extending the rescaled integrands by zero, the nonoscillating factors converge in $L^1(\mathbb R)$, proving uniformity.

Choose one sufficiently large multiple $j$ of six, independent of $d,b$. The absolute coefficient in \eqref{e:coeff} is then at least $c_2/d^2$. It is bounded above by the integral of the nonnegative function $M_{d,b}-m_{d,b}$, namely $M_{d,b}-h_0$. Apply Lemma~\ref{l:fiber}.

For the upper bound use angular coordinates $x,y\in\mathbb R/\Z$ and put $P=1+e^{2\pi i x}+e^{2\pi i y}$. Replace $f=\log|P|$ by the smooth majorant
\[
 f_\varepsilon=\tfrac14\log(|P|^4+\varepsilon^4),\qquad 0<\varepsilon\le1.
\]
We shall use
\[
 \int(f_\varepsilon-f)=O(\varepsilon^2),\qquad
 \|\partial_x^4 f_\varepsilon\|_1+\|\partial_y^4 f_\varepsilon\|_1
      =O(\varepsilon^{-2}).
\]
There are two zeros of $P$, at $(1/3,2/3)$ and $(2/3,1/3)$, each with nonsingular real Jacobian. Near either zero $|P|$ is comparable to distance $r$ from it. The first estimate follows by integrating $r\log(1+C_1\varepsilon^4/r^4)$ and scaling $r$ by $\varepsilon$. The fourth derivatives are $O((r+\varepsilon)^{-4})$. Indeed the derivatives of order $k\le4$ of $|P|^4$ are $O(r^{4-k})$ and the denominator before taking the logarithm is bounded below by a positive multiple of $(r+\varepsilon)^4$. Integration gives the second estimate. Away from the two neighborhoods the estimates are immediate.

Each determinant product in Theorem~\ref{t:additive}, after sign changes, samples $P$ on a translate of the annihilator of $\Lambda$. Averaging $f_\varepsilon$ on that translate retains only frequencies $v\in\Lambda$. Four integrations by parts bound the nonconstant contribution in absolute value by
\[
 C_2\varepsilon^{-2}\sum_{0\ne v\in\Lambda}|v|^{-4}
       \le C_3\varepsilon^{-2}\ell^{-4}.
\]
Here $|v|$ denotes Euclidean length. The last estimate follows by packing disjoint disks of radius proportional to $\ell$ about the lattice points and summing over dyadic annuli. Take $\varepsilon=1/\ell$. The factor two in the four-determinant bound contributes at most $\log2$, absorbed by \eqref{e:pack}. This proves \eqref{e:gap}.

If the shortest lengths stay bounded on a subsequence, pass to a further subsequence with $(d,b)$ fixed. Lemma~\ref{l:fiber} then gives the limit $M_{d,b}$. Conversely the lattices generated by $(d,-b),(0,k)$, with $k\to\infty$, realize each such limit. Any vector of bounded length is eventually a multiple of $(d,-b)$, so the shifts are distinct for all sufficiently large $k$. The lattices $k\Z^2$ realize $h_0$. This proves the last assertion.
\end{proof}

For cyclic groups alone the lower base is still attained in the limit. For instance take $n=k^2$ and shifts $0,1,k$. A relation $u+kv\equiv0\pmod{k^2}$ of length less than $k$ forces $u=v=0$, and $(0,k)$ is a relation. Thus the excess in \eqref{e:gap} stays bounded above and bounded away from zero in this example.

\section{Cyclic supports and accordions}\label{s:rim}
We give the counts for cyclic families related to Theorem~\ref{t:additive}. The ordinary cubic circulant has a single cyclic vertex set, whereas the cubic translation graph in Theorem~\ref{t:two} has one cyclic or abelian group on each side. This distinction matters for the count. Anwar and Ali \cite{AA} consider $C_{2n}(a,n)$ for odd $a,n$, even prisms and the accordion $A[2m,2]$. We give the count for arbitrary $a,n$ and treat all bipartite accordions.

\subsection{Prisms, M\"obius ladders and involutions}
Write $V_j(s,t)$ for the sum of the $j$th powers of the roots of $X^2-sX+t$, counted with multiplicity. Suppose that the three matchings have matrices $I,P,Q$ with $P,Q$ fixed-point-free involutions and disjoint supports. The transpositions of $P$ and $Q$ form disjoint alternating cycles of even lengths $2h$. For a cycle of length $2h$ its factor in $\per(aI+bP+cQ)$ is
\begin{equation}\label{e:involution}
 V_h(a^2+b^2+c^2,b^2c^2)+2(bc)^h .
\end{equation}
Indeed a permutation either runs round the whole cycle in one of two directions, or uses fixed points and disjoint transpositions of weights $b^2,c^2$. The sum for the latter is the trace of $(M_{b^2}M_{c^2})^h$, with $M_w=\left(\begin{smallmatrix}a&w\\1&0\end{smallmatrix}\right)$. The two-step matrix has trace $a^2+b^2+c^2$ and determinant $b^2c^2$. More generally, suppose that $I,P,Q$ have pairwise disjoint supports, $Q^2=I$ and $QPQ=P^{-1}$, without assuming $P^2=I$. Then relabeling the columns by $Q$ gives the same formula with the two involutions $Q$ and $QP$ and with the weights correspondingly permuted.

For the prism $C_{2h}\square K_2$ give the rungs weight $a$ and give the two copies of each rim edge the same alternating weight $b,c$. Identifying the parts by the rungs gives one alternating cycle in \eqref{e:involution}. Its count at $a=b=c=1$ is $L_{2h}+2$. For the M\"obius ladder on $2m$ vertices with $m\ge3$ odd, weight the opposite edges $a$ and alternate $b,c$ around the rim. Label a black vertex $2i$ by $i$ and its opposite white vertex by the same index. The two rim steps on indices are $(1-m)/2$ and $(-1-m)/2$, opposite units modulo $m$. The resulting factor is
\begin{equation}\label{e:mobius}
 V_m(a,-bc)+b^m+c^m .
\end{equation}
This follows by taking the two directed cycles and then the monomer--dimer sum with transposition weight $bc$. At unit weights it gives $L_m+2$.

We record also the full count for the ordinary cubic circulant $C_{2n}(a,n)$ with steps $\pm a,n$, $1\le a<n$. Put $d=\gcd(a,n)$, $m=n/d$, $h=a/d$. Then
\begin{equation}\label{e:ordinary}
 \pmg(C_{2n}(a,n))=\bigl(L_m+2\,\mathbf1_{\{h,m\ {\rm odd}\}}\bigr)^d .
\end{equation}
The $d$ components are identical. For odd $h$, multiplication by its inverse modulo $2m$ gives the M\"obius ladder. For even $h$, $m$ is odd and the $h$-step cycles are the two rims of an odd prism \cite{DD,McS}. If some rungs are chosen, the intervening runs of unused columns must have even length and fill uniquely. This gives $L_m-2\mathbf1_{\{m\ {\rm even}\}}$ possibilities. With no rung there are two choices for the M\"obius rim, and none for the two odd prism rims. The case $m=2$ gives $K_4$ and its three matchings. In particular the ordinary circulant is bipartite precisely when $h$ and $m$ are both odd, and its count then agrees with the progression formula.

\begin{corollary}\label{c:ordinary}
Let $B_m=I_m+P_m+P_m^2$ for $m\ge3$. The following formulas hold.
\begin{enumerate}
\item For $m\ge3$ and $Y_m=C_m\square K_2=GP(m,1)$,
\[
 \pmg(Y_m)=L_m+2\mathbf1_{\{m\ {\rm even}\}} .
\]
For $m\ge2$ and the M\"obius ladder $M_m=C_{2m}(1,m)$,
\[
 \pmg(M_m)=L_m+2\mathbf1_{\{m\ {\rm odd}\}} .
\]
In each bipartite case the count is $\per B_m$.
\item For every bipartite $C_{2n}(a,n)$, with $d=\gcd(a,n)$ and $m=n/d$,
\begin{equation}\label{e:ordinaryexplicit}
 \pmg(C_{2n}(a,n))=(\per B_m)^d
 =\left(2+\sum_{j=0}^{\lfloor m/2\rfloor}
     \frac m{m-j}\binom{m-j}{j}\right)^d .
\end{equation}
Two such graphs of the same order are isomorphic precisely when their values of $d$ agree. There are $\tau(n_{\rm odd})-1$ classes, where $n_{\rm odd}$ is the odd part of $n$ and $\tau$ counts positive divisors.
\end{enumerate}
\end{corollary}
\begin{proof}
In the even prism give both ends of rung $i$ the index $i$ in their respective parts. The black end sees white indices $i,i-1,i+1$. Translating the columns gives $B_m$. For the fundamental class $C_{2m}(1,m)$ with $m$ odd, label the parts $2i$ and $2j+1$. Its biadjacency in this order is
\[
 A_m=I_m+P_m^{(m-1)/2}+P_m^{m-1}.
\]
Multiplication of both index sets by the unit $-2$ modulo $m$ takes the three offsets to $0,1,2$. Thus $A_m$ and $B_m$ are permutation similar and $\pmg(M_m)=\per A_m=\per B_m$. Apply \eqref{e:threeprogression}. An odd prism must use a rung. The intervening even runs correspond bijectively to tilings of the labeled cycle by single sites and adjacent pairs, counted by $\mathcal L_m(1,1)=L_m$. The even M\"obius ladder is covered by \eqref{e:ordinary}.

In the bipartite circulant the $d$ components are all $M_m$ with $m$ odd. The biadjacency is therefore a direct sum of $d$ copies of $B_m$ up to independent row and column permutations. Multiplicativity and \eqref{e:threeprogression} give \eqref{e:ordinaryexplicit}. The number of components distinguishes different $d$, and every odd divisor $m>1$ occurs by taking $a=n/m$. In particular, when $n$ is an odd prime there is just one class and its count is $L_n+2$.
\end{proof}

\subsection{All bipartite accordion graphs}
The accordion $A[n,k]$ has two $n$-cycles $(u_i)$ and $(v_i)$ and edges $u_iv_i,u_iv_{i+k}$, with $1\le k\le n/2$. It is bipartite precisely when $n$ and $k$ are even, by alternating the colors on each rim. Lu, Zhang and Lin \cite{Lu} enumerated the more general shifted toroidal grids $Q_{n,h,k}$. The accordion is $Q_{n,2,k}$. Here the translation formula reduces the answer to products in one variable.

\begin{theorem}\label{t:accordion}
For $m\ge2$ and $1\le r\le\lfloor m/2\rfloor$ put
\[
 E_{\epsilon,\eta}(m,r)=
 \prod_{z^m=\epsilon}\bigl(1-4z+z^2-\eta(z^{r+1}+z^{1-r})\bigr),
 \qquad \epsilon,\eta\in\{1,-1\}.
\]
Then
\[
 \pmg(A[2m,2r])=
 \tfrac12(-E_{+,+}+E_{-,+}+E_{+,-}+E_{-,-}).
\]
In particular $\pmg(A[2m,2])=2^{2m}+2^{m+1}$.
\end{theorem}
\begin{proof}
Take the square lattice modulo the periods $(2m,0),(2r,2)$. The images of $(i,0)$ and $(i,1)$ are $u_i$ and $v_i$. The downward edge from $u_i$ ends at $v_{i+2r}$. The black vertices have even coordinate sum. Identify their white partners by translation by $(1,0)$. The four shifts are now $0,s,t,s+t$ where $s=(-1,1)$ and $t=(-1,-1)$ form a basis of the even sublattice. In this basis the periods can be written $(m,m)$ and $(r-1,r+1)$, upon changing their signs. Thus in \eqref{e:char} we have $(XY)^m=\epsilon$ and $X^{r-1}Y^{r+1}=\eta$.

Write $z=XY$. Then $Y^2=\eta z^{1-r}$ and $X=z/Y$. For fixed $z$ there are two opposite choices for $(X,Y)$. The product of their factors $1-X-Y-XY$ is
\[
 (1-z)^2-(X+Y)^2=1-4z+z^2-\eta(z^{r+1}+z^{1-r}).
\]
Equation~\eqref{e:fourdet} proves the result. At $r=1$ the factors for $\eta=+$ and $\eta=-$ reduce to $-4z$ and $2(z-1)^2$. Their products are $-\epsilon4^m$ and $2^m(1-\epsilon)^2$, respectively. Substitution gives the stated integer.
\end{proof}
For the case of shift two see also \cite{AA} and Corollary~\ref{c:quartic} below. For example, $A[8,2]$ and $A[8,4]$ have $288$ and $260$ perfect matchings. At rim length $12$ the counts for shifts $2,4,6$ are $4224,2640,3096$. Each product can also be evaluated exactly as a resultant with $z^m-\epsilon$, first reducing the Laurent powers modulo this polynomial.

\section{Bands and two cyclic layers}\label{s:bands}
We specialize the block permanent transfer of Anwar \cite{Anwar} to the biadjacency matrices of graphs with one or two cyclic layers. We give the transfer explicitly, since an open band and a cyclic band have different boundary conditions. Locally write $J_d=\{0,\ldots,d-1\}$, including $J_0=\varnothing$, and set $\sigma_b(S)=\{j-b:j\in S,\ j\ge b\}$.

Partition each part into $m$ groups of size $b$. For an open band of block offsets $-p,\ldots,q$ put $w=p+q$ and form the $b\times b(w+1)$ matrix
\[
 H_i=[B_{i,i-p}\ \cdots\ B_{i,i+q}]
\]
of block row $i$, using zero blocks outside the graph. In a cyclic band with offsets $0,\ldots,w<m$, form $H_i=[B_{i,i}\ \cdots\ B_{i,i+w}]$ cyclically. For a $b$-subset $A$ of $J_{b(w+1)}$ let $h_i(A)$ be the weighted count of bijections of these $b$ rows onto $A$. For $b=1$ it is the selected entry. For $b=2$, $A=\{a,c\}$, it is
\[
 h_i(A)=H_i(1,a)H_i(2,c)+H_i(1,c)H_i(2,a),
\]
where the two rows are numbered 1 and 2 and the slots start at zero. For $k$-subsets $U,V$ of $J_{bw}$ set
\begin{equation}\label{e:transfer}
 T_{i,k}(U,V)=
 \sum_{\substack{|A|=b,\ A\subseteq J_{b(w+1)}\setminus U\\J_b\subseteq U\cup A,\ \sigma_b(U\cup A)=V}} h_i(A).
\end{equation}

\begin{theorem}\label{t:bands}
For the open band take $0\le p,q<m$ and put $k=bp$, $U_*=J_{bp}$. Its weighted perfect-matching count is
\begin{equation}\label{e:open}
 Z=\bigl(T_{0,k}\cdots T_{m-1,k}\bigr)_{U_*,U_*}.
\end{equation}
For the cyclic band it is
\begin{equation}\label{e:trace}
 Z=\sum_{k=0}^{bw}\operatorname{tr}(T_{0,k}\cdots T_{m-1,k}).
\end{equation}
If an open band has a constant block stencil, let $T$ be the transfer for that stencil at $k=bp$, and $T'$ its principal submatrix obtained by deleting $U_*$. Then
\[
 Z=[z^m]\frac{\det(I-zT')}{\det(I-zT)}.
\]
\end{theorem}
\begin{proof}
Before processing a block row, $U$ records the occupied slots of the first $w$ blocks in its window. Choose distinct free slots for its $b$ vertices. All slots in the first block must now be occupied, as no later row can use them. Dropping that block leaves $V$ and preserves the size of the state. On an open band the $p$ fictitious blocks at the left are initially occupied. At the end precisely the last $p$ real blocks are occupied in the window. These are the states in \eqref{e:open}. The same initial and final conditions allow us to use the full stencil at the two ends because every matching counted between these states uses only real columns. The $U_*,U_*$ entry of $(I-zT)^{-1}$ gives the quotient of determinants.

For a cyclic band lift the block indices to the integers. A matching gives a periodic sequence of states, since the used slots at any cut are determined by the preceding $w$ rows. Conversely, in a closed walk of length $m$ every slot enters empty, is filled exactly once, and leaves occupied. It therefore gives a matching after reduction modulo $m$. The cut before row zero is fixed, so each matching is counted exactly once. Summing the traces gives \eqref{e:trace}.
\end{proof}

For cubic scalar bands, the first and last rows force $q,p\ge2$. Thus the narrowest ordinary band has $p=q=2$, with just $\binom42=6$ states even when the three neighbors change from row to row. For example, the six rows with supports $012,012,013,245,345,345$ (indices $0$ to $5$) give a connected graph of this type with $20$ perfect matchings. For the two-vertex block bands, \eqref{e:transfer} involves only pairs of entries. Cubicity refers to the individual row and column sums of the full matrix. In particular a fixed \emph{open} nonnegative block Toeplitz stencil with $m>p+q$ has an interior block row. If the scalar row sums are constant, comparison with the first and last block rows forces every off-diagonal block to vanish. A diagonal block of size two cannot supply three distinct neighbors. Row-dependent open bands and periodic block rows both avoid this obstruction.

\subsection{Generalized Petersen graphs and \texorpdfstring{$I$}{I}-graphs}
The graph $I(N,j,k)$ has edges $u_i u_{i+j}$, $v_i v_{i+k}$ and $u_i v_i$ modulo $N$. Take $1\le j,k<N/2$ for simplicity of the graph. With $d=\gcd(N,j,k)$ it has $d$ isomorphic components with all three parameters divided by $d$. On a connected component the bipartite condition is that its reduced $N$ is even and its reduced jumps are odd. Indeed a coloring must reverse the color on an index shift by either jump. When the jumps generate the group, this determines a homomorphism onto $\Z/2\Z$, and its kernel consists of the even indices. Conversely parity gives a coloring with opposite colors at the ends of each spoke.

Write $N=2m$, $j=2h+1$, $k=2r+1$. Give the spokes weight $a$. From black vertices $u_{2i},v_{2i+1}$ give the outer forward and inner backward edges weight $b$, and the other rim edges weight $c$. With the two white groups ordered $u_{2i+1},v_{2i}$ the biadjacency is
\begin{equation}\label{e:igraph}
 B=\begin{pmatrix}
 bP_m^h+cP_m^{-h-1} & a I_m\\
 a I_m & bP_m^{-r}+cP_m^{r+1}
 \end{pmatrix}.
\end{equation}
This follows by listing the neighbors of a black vertex. The cyclic transfer \eqref{e:trace} applies after shifting all column indices to put the offsets in a consecutive interval beginning at zero, when that interval has width less than $m$.

For $GP(2m,k)=I(2m,1,k)$, odd $3\le k<m$, adding $r$ to the column offsets gives the $2\times2$ blocks
\begin{equation}\label{e:petersenblocks}
 D_l=\mathbf1_{l=0}bE_{22}+\mathbf1_{l=r-1}cE_{11}
     +\mathbf1_{l=r}(bE_{11}+aE_{12}+aE_{21})
     +\mathbf1_{l=k}cE_{22}.
\end{equation}
Here $E_{ij}$ is a matrix unit. In particular $Z=\sum_{v=0}^{2k}\operatorname{tr}(T_v^m)$ with the single stencil in \eqref{e:petersenblocks}. For each fixed $k$ this gives a fixed finite collection of power sums for every $m>k$. Repeated squaring evaluates these traces using $O_k(\log m)$ arithmetic operations.

\begin{theorem}\label{t:gp3}
With $S_m$ as in the introduction, put $q=bc$ and
\begin{align*}
 f_{b,c}(x)&=x^4-b^2x^3-a^2q x^2-q^2c^2 x+q^4,\\
 g(x)&=x^6-a^2x^5-q(b^4+c^4+2a^2q)x^3-a^2q^4x+q^6 .
\end{align*}
For all $m\ge4$, the full three-weight count of $GP(2m,3)$ is
\[
 Z=2q^m+S_m(f_{b,c})+S_m(f_{c,b})+S_m(g).
\]
In particular its number of perfect matchings is
\[
 2+2S_m(x^4-x^3-x^2-x+1)+S_m(x^6-x^5-4x^3-x+1).
\]
\end{theorem}
\begin{proof}
For jump three the local two-row matrix in \eqref{e:petersenblocks} is
\[
 H=\begin{pmatrix} c&0&b&a&0&0&0&0\\0&b&a&0&0&0&0&c\end{pmatrix}.
\]
In a closed walk the only slots that can occur in the state are $R=\{0,1,3,5\}$. Indeed the only occupied slots newly produced after dropping two positions are $0,1,5$, and shifting previously occupied slots adds only $3$ and $1$. Thus \eqref{e:trace} reduces to the subsets of $R$. Using \eqref{e:transfer}, their characteristic polynomials are
\[
\begin{array}{c|ccccc}
 |U|&0&1&2&3&4\\ \hline
 \text{order}&1&4&6&4&1\\
 \det(xI-T)&x-q&f_{b,c}(x)&g(x)&f_{c,b}(x)&x-q .
\end{array}
\]
For example, in lexicographic order the six two-subsets give
\[
 T=\begin{pmatrix}
 a^2&0&q&0&ac&0\\
 b^2&0&0&0&0&0\\
 0&b^2&0&ab&0&0\\
 ac&0&0&0&c^2&0\\
 0&ac&0&0&0&c^2\\
 0&0&0&q&0&0
 \end{pmatrix}.
\]
For a singleton the rows have, respectively, the nonzero entries
$(b^2,ab)$ in columns $1,2$, $(ac,c^2)$ in columns $1,4$, and $q$ in columns $2$ and $3$, respectively. The three-subsets have rows $(0,q,0,0),(a^2,0,q,ac),(b^2,0,0,0),(ac,0,0,c^2)$. Expansion gives the displayed polynomials. The trace of a power equals the corresponding power sum, also for repeated roots.
\end{proof}
The first six unweighted counts, for $m=4,\ldots,9$, are $33,60,129,229,417,821$. The first two are the M\"obius--Kantor and Desargues graphs.

The coefficient formula for cyclic translations in Corollary~\ref{c:three} need not hold for the matrix \eqref{e:igraph}. For $GP(16,3)$ the coefficient of $a^8b^4c^4$ in its permanent is $60$ by Theorem~\ref{t:gp3}, whereas in its determinant it is $52$. To check the latter, exchange the two groups of eight columns and take a block determinant. It equals $\det(a^2I-R)$ where $R=b^2P_8^{-1}+c^2P_8+bc(P_8^2+P_8^{-2})$. Here $\operatorname{tr}R=0$, $\operatorname{tr}R^2=32b^2c^2$ and $[b^4c^4]\operatorname{tr}R^4=304$. Newton's identity for the fourth elementary symmetric function gives $32^2/8-304/4=52$.

The same graphs have a second natural weighting. Give each spoke weight $a$, every outer edge weight $b$ and every inner edge weight $c$. This choice makes sense also for odd $N$. Ren, Yang and Wang \cite{Ren} gave an exponential lower bound for the number of perfect matchings of generalized Petersen graphs with odd jump. For jump three we can determine both the count and its growth constant in either parity.

\begin{theorem}\label{t:petersenall}
Let $N\ge7$. Put $q=bc$ and
\begin{align*}
 p_2(x)&=x^2-q,\\
 p_6(x)&=x^6-a x^5-aq^2x-q^3,\\
 p_8(x)&=x^8-qx^6-a^2qx^4-q^3x^2+q^4 .
\end{align*}
With the above spoke and rim weights the perfect-matching sum of $GP(N,3)$ is $S_N(p_2)+S_N(p_6)+S_N(p_8)$. For odd $N$ it is just $S_N(p_6)$. At unit weights, for both parities,
\[
 \pmg(GP(N,3))\sim\alpha^N,\qquad
 \alpha^6=\alpha^5+\alpha+1,\quad
 \alpha=1.4196327628\ldots .
\]
\end{theorem}
\begin{proof}
Scan the index $i$ around the two rims. A state $(e,f,g,h)$ records occupancy of $u_i,v_i,v_{i+1},v_{i+2}$ by previously selected rim edges. Each coordinate is zero or one. If the spoke is omitted, every free vertex at $i$ must take its forward rim edge and the transition is
\[
 (e,f,g,h)\longrightarrow(1-e,g,h,1-f)
       \quad\text{with weight }b^{1-e}c^{1-f}.
\]
When $e=f=0$, there is also the transition to $(0,g,h,0)$ of weight $a$, selecting the spoke. These alternatives exhaust all choices. Lifting to the integers and closing after $N$ steps counts each matching once, with its cut state determined by the preceding three indices.

The resulting matrix has three diagonal blocks. The two alternating strings $0101,1010$ form one block. The six strings $0000,0011,0110,1001,1100,1111$ form the second, and the eight odd-parity strings form the third. Substituting the two displayed transitions into $\det(xI-T)$ gives $p_2,p_6,p_8$, respectively. For example, in the six-state order just displayed the successive rows have nonzero entries in columns $1,4$, $3,6$, $5$, $2$, $1$, and $3$, with the weights prescribed by the two transitions. Taking traces of the $N$th powers proves the formula. Both $p_2$ and $p_8$ are even polynomials, so their odd power sums vanish.

At unit weights, $x^{-1}+x^{-5}+x^{-6}$ decreases strictly from $3$ to zero on $[1,\infty)$, giving a unique simple positive root $\alpha>1$ of $p_6$. For any other root $z$ with $|z|\ge1$, the triangle inequality in $z^6=z^5+z+1$ gives $|z|\le\alpha$. Equality forces $z$ positive, so all the other roots have smaller modulus. For $p_8$ put $u=x^2$ and $y=u+u^{-1}$. Its equation becomes $y^2-y-3=0$. One value of $y$ lies in $(-2,2)$ and the other in $(2,5/2)$, giving $|u|<2$ for every root. Thus all roots of $p_8$ have modulus below $\sqrt2$, whereas $p_6(\sqrt2)=7-5\sqrt2<0$ gives $\alpha>\sqrt2$. The roots of $p_2$ are $1,-1$. The single term $\alpha^N$ therefore gives the asserted asymptotic.
\end{proof}

For reference there is a direct unweighted identity for every pair of jumps. For $S\subseteq\Z/N\Z$ and a step $h$, consider the cycles of addition by $h$. A cycle disjoint from $S$ contributes two if its length is even and zero otherwise. A cycle meeting $S$ contributes one if every run outside $S$ has even length, and zero otherwise. Let $w_h(S)$ be their product. Then
\begin{equation}\label{e:spokes}
 \pmg(I(N,j,k))=\sum_{S\subseteq\Z/N\Z}w_j(S)w_k(S).
\end{equation}
Indeed $S$ specifies the used spokes. After their endpoints are removed each rim consists of paths and untouched cycles. In particular the matching of all spokes has a disconnected complement, for both rim layers survive. This excludes every bipartite $I$-graph in this range from the 2-factor Hamiltonian class. Although \eqref{e:spokes} has $2^N$ terms, there is a uniform smaller bound for evaluating the count.

\begin{theorem}\label{t:ijump}
For a connected bipartite $I(N,j,k)$ let $\|v\|_N$ be the least absolute residue in magnitude and put
\[
 \lambda=\min_{1\le t<N}\max\{\|tj\|_N,\|tk\|_N\}.
\]
The perfect-matching count, also with arbitrary individual edge weights, can be evaluated in $N^{O(1)}2^{O(\lambda)}$ arithmetic operations. We always have $\lambda=O(\sqrt N)$. In particular the count is polynomial-time whenever $\lambda=O(\log N)$.
\end{theorem}
\begin{proof}
Try the $N-1$ multipliers and choose one attaining $\lambda$. Set $d=\gcd(t,N)$, $L=N/d$, $w=\lambda/d$. The map $i\mapsto (t/d)i\pmod L$ partitions the indices into $L$ levels of size $d$. The signed residues of $tj,tk$ are divisible by $d$. At least one is nonzero since $\gcd(N,j,k)=1$, so $w\ge1$. Every level has $d$ vertices of each color, one of each from every spoke. A rim edge changes level by a signed residue of magnitude at most $w$. A spoke stays at its level.

After shifting the right level labels by $w$, all block offsets lie between $0$ and $2w$. If $2w<L$, apply \eqref{e:trace} with block size $d$ and width $2w$. There are at most $2^{2dw}=2^{2\lambda}$ states in all. To form a transition, try at most $3^d$ assignments of neighbors to the $d$ rows, discarding repetitions. Even dense multiplication of the transfer matrices has the stated bound. If $2w=L$, then $N=2\lambda$. The usual column-subset recurrence for the permanent uses $O(N2^N)$ operations and gives the same bound.

To bound $\lambda$, partition $\{0,\ldots,N-1\}$ into $Q=\lfloor\sqrt{N-1}\rfloor$ intervals of length at most $\lceil N/Q\rceil$. The $N$ points $(uj\bmod N,uk\bmod N)$ are distinct, and two must lie in the same one of the $Q^2<N$ boxes. Subtract their indices modulo $N$ to obtain a nonzero multiplier with both least absolute residues smaller than $\lceil N/Q\rceil$. This proves the bound. Disconnected graphs are evaluated one component at a time.
\end{proof}
In particular logarithmic numerical jumps suffice by taking $t=1$, but the criterion allows much larger jumps that become short in the same ordering. The uniform bound for arbitrary jumps is subexponential in $N$.

\section{Repeated neighborhoods, layers and cuts}\label{s:blocks}
The block expansion of Rodtes and Anwar~\cite{RA} takes a particularly simple form for repeated neighborhoods. Suppose the black classes have sizes $a_1,\ldots,a_p$ and the white classes have sizes $b_1,\ldots,b_q$. In block $(i,j)$ every entry has the same weight $c_{ij}$, with zero denoting an absent block. For equal part totals the block-constant permanent formula of Anwar \cite{Anwar} gives
\begin{equation}\label{e:blockconstant}
 Z=\left(\prod_j b_j!\right)
 [x_1^{b_1}\cdots x_q^{b_q}]\prod_i\left(\sum_j c_{ij}x_j\right)^{a_i}.
\end{equation}
Indeed, first assign each labeled black vertex to a white class and then pair the assigned vertices with the labeled members of that class. In the unweighted cubic case the sum of the neighboring class sizes at every class equals three. The coefficient formula applies with any number of classes. Its straightforward coefficient table has $\prod_j(b_j+1)$ entries.

Expanding the powers also gives the factorial form
\begin{equation}\label{e:factorial}
 Z=\left(\prod_i a_i!\right)\left(\prod_j b_j!\right)
 \sum_K\prod_{i,j}\frac{c_{ij}^{k_{ij}}}{k_{ij}!},
\end{equation}
where $K=(k_{ij})$ ranges over nonnegative integer tables of row sums $a_i$ and column sums $b_j$. The entry $k_{ij}$ records how many matching edges use block $(i,j)$. A zero block forces $k_{ij}=0$, with the corresponding factor taken to be one.

A special case occurs when a neighborhood is an interval in a common ordering of one part (a convex bipartite graph). In such a graph of constant degree $d\ge1$ all $d$ neighborhoods containing the first vertex are the same initial interval of length $d$. These vertices form a whole $K_{d,d}$ component. Removing it and repeating exhausts the graph. The same conclusion holds for chordal bipartite graphs. Indeed each nontrivial component has a bisimplicial edge by Golumbic and Goss \cite{GG}, so the two endpoint neighborhoods form a $K_{d,d}$ with all degrees saturated. In particular, cubic convex, biconvex, bipartite permutation and chordal bipartite graphs have $6^h$ perfect matchings for $h$ components. With weights $a,b,c$ on any proper three-edge-coloring the answer is $(a^3+b^3+c^3+3abc)^h$. In a $K_{3,3}$ there are three monochromatic matchings. A matching using two edges of one color must use the third, leaving the other three matchings with one edge of each color.

There is also a complete count for the cyclic row pattern $B_{ij}=\mathbf1_{\{j-ti\in S\}}$ modulo $n$, where $|S|=3$. Put $d=\gcd(t,n)$. A column $j$ has degree $d\,|\{s\in S:s\equiv j\pmod d\}|$. Thus a cubic graph requires $d=1$ or $3$. For $d=1$ relabeling the rows gives Corollary~\ref{c:three}. For $d=3$ there must be exactly one shift in each residue class. Every triple of rows with the same value of $ti$ has the same three neighbors, whose degrees are now saturated. The graph has $n/3$ complete bipartite components and its count is $6^{n/3}$.

\subsection{Complete layers joined by partial matchings}
Let $X_i,Y_i$ be the black and white sets at layer $i$ of a cycle with $m\ge2$ layers. Write $u_i=|X_i|$, $v_i=|Y_i|$. Join the two sets within each layer completely with common edge weight $x_i$. The edges from $X_i$ to $Y_{i+1}$ form a specified matching $Q_i$ of size $r_i$ with arbitrary individual weights. These are all the edges. Let $e_j(Q_i)$ be the $j$th elementary symmetric polynomial in the $r_i$ bridge weights and set $e_0=1$.

\begin{theorem}\label{t:layers}
When $\sum u_i=\sum v_i$, set $s_{-1}=0$ and $s_i=\sum_{h=0}^i(u_h-v_h)$ for $0\le i<m$, so $s_{m-1}=0$. The weighted count is
\[
 Z=\sum_z\prod_{i=0}^{m-1}
       e_{z+s_i}(Q_i)\,(u_i-z-s_i)!\,x_i^{u_i-z-s_i}.
\]
Take precisely the integers $z$ with $0\le z+s_i\le r_i$ for all $i$. Unequal part totals give zero. If $u_i=v_i=q$ and each bridge is a perfect matching of the two consecutive sets, the unweighted count is
\[
 \sum_{j=0}^{q}\left(\frac{q!}{j!}\right)^m.
\]
For two vertices of each color per layer this gives $2^{m+1}+1$, for every choice of the straight or crossed bridges.
\end{theorem}
\begin{proof}
If $k_i$ bridges leave $X_i$, then $u_i-k_i=v_i-k_{i-1}$ vertices must be matched inside layer $i$. Hence $k_i=z+s_i$, where $z=k_{m-1}$. Choices of bridge subsets at different layers use disjoint endpoints. At layer $i$ their weight sum is $e_{k_i}(Q_i)$, and any bijection of the two remaining sets is allowed. This gives the first formula. For equal sizes and complete bridges, the factor at a layer with $j$ bridges is $\binom qj(q-j)!=q!/j!$.
\end{proof}

\subsection{Blow-ups of cycles and graphs}
Let $G$ be a blow-up of an even cycle of $2l$ clusters, $l\ge2$, with black clusters $X_i$ and white clusters $Y_i$ of sizes $u_i$ and $v_i$. Now $X_i$ is joined \emph{completely} to both $Y_{i-1}$ and $Y_i$. Assume the part totals agree. Subscripts are modulo $l$.
\begin{theorem}\label{t:blow}
Set $s_0=0$ and $s_i=\sum_{j=0}^{i-1}(u_{j+1}-v_j)$ for $1\le i<l$. Then
\[
 \pmg(G)=\left(\prod_i v_i!\right)\sum_{z\in\Z}\prod_i\binom{u_i}{z+s_i}.
\]
Binomial coefficients outside their usual range are zero. For equal cluster sizes $q$ this gives $(q!)^l\sum_{z=0}^q\binom qz^l$.
\end{theorem}
\begin{proof}
Let $r_i$ be the number from $X_i$ sent to $Y_i$. The equations $r_i+u_{i+1}-r_{i+1}=v_i$ give $r_i=z+s_i$ with $z=r_0$. Equality of the part totals gives the closing equation. Choose the $r_i$ labeled black vertices, then the bijection at each $Y_i$. At most $1+\min_i u_i$ values of $z$ occur.
\end{proof}
For instance $u=(2,3,2)$, $v=(3,2,2)$ gives $24(1+12+3)=384$. The case $q=2$ is another way to count $A[2l,2]$. Its equivalent circulant biadjacency has shifts $0,1,l,l+1$ \cite{AA,GZ}, and pairing the indices modulo $l$ gives the required clusters.

For a connected simple graph $F$ one may replace each vertex $v$ by an independent set of size $n_v$ and each edge $e$ by a complete bipartite block of weight $w_e$. The formula extends to nonbipartite base graphs as well.
\begin{equation}\label{e:blowgeneral}
 Z=\left(\prod_v n_v!\right)
 \sum_{\substack{z_e\ge0\ {\rm integral}\\\sum_{e\ni v}z_e=n_v\ (v\in V(F))}}
            \prod_e\frac{w_e^{z_e}}{z_e!}.
\end{equation}
Indeed, partition each vertex set according to the edge leading to its partner. The two multinomial denominators on an edge lose one factorial when the groups are paired. Put $c=|E(F)|-|V(F)|+1$ and $M=\max_v n_v$. In the bipartite case fix the entries outside a spanning tree and eliminate the leaves, testing nonnegativity and the last equation. This takes at most $(M+1)^c$ assignments. In the nonbipartite case keep one odd cycle and attach trees to span $F$. After leaf elimination, the equations $z_{i-1}+z_i=b_i$ around that cycle have at most one solution. Checking integrality and nonnegativity leaves at most $(M+1)^{c-1}$ assignments. Trees and graphs with a single odd cycle therefore require at most one term.

\subsection{A quartic circulant and the shift-two accordion}
\begin{corollary}\label{c:quartic}
For $m\ge2$ put $C=I_m+P_m$. Then
\begin{equation}\label{e:quartic}
 \pmg(C_{4m}(1,2m-1))=\pmg(A[2m,2])
 =\per\begin{pmatrix}C&C\\ C&C\end{pmatrix}
 =2^{2m}+2^{m+1}.
\end{equation}
More generally, let $0<a<n$, $d=\gcd(n,a)$ and $h=n/d\ge3$. Then
\[
 \pmg(C_{2n}(a,n-a))=
 \begin{cases}
 (2^h+2^{1+h/2})^d & h\ \text{even},\\
 2^{hd} & h\ \text{odd}.
 \end{cases}
\]
\end{corollary}
\begin{proof}
For the first graph label its parts $2i$ and $2j+1$. With $P=P_{2m}$ the offsets give
\[
 D=I+P^{m-1}+P^m+P^{2m-1},\qquad DP=I+P+P^m+P^{m+1}.
\]
The column shift preserves the permanent. Grouping the indices by their residues modulo $m$ gives the displayed block matrix in two copies of the residue order. In $A[2m,2]$ the pair $\{u_i,v_{i+1}\}$ has as common neighborhood the two adjacent pairs. Both graphs are thus obtained from a $2m$-cycle by replacing each vertex by two independent vertices and each edge by a complete bipartite block. By the block formula \eqref{e:blockconstant}, or Theorem~\ref{t:blow} with $q=2$, the permanent is
\[
 2^m\sum_{j=0}^2\binom 2j^m=2^m(2+2^m).
\]
Equivalently, $\pmg(C_{2n}(1,n-1))=2^n+2^{1+n/2}$ for every even $n\ge4$. For example $C_{20}(1,9)$ and $A[10,2]$ each have $1088$ perfect matchings.

In the general graph pair each vertex $i$ with $i+n$. Each pair is completely joined to the two pairs at distance $\pm a$ modulo $n$. The quotient is a disjoint union of $d$ cycles of length $h$. For even $h$ the preceding calculation applies. For odd $h$ the numbers on consecutive blocks add to two and hence are all one. Each pair has two choices of which vertex goes forward. This gives $2^h$ matchings per component, also by \eqref{e:blowgeneral}.
\end{proof}

\subsection{Cubic graphs with bounded cut ranks}
Index the two parts by the same set $\{1,\ldots,n\}$. A cut $I\mid I^c$ puts both vertices with index $i$ on the same side. Its width is
\[
 k(I)=\operatorname{rank} B_0[I,I^c]+\operatorname{rank} B_0[I^c,I],
\]
where $B_0$ is the unweighted support matrix and ranks may be taken over $\mathbb Q$. Use a rooted binary tree with one index at each leaf, and associate to a node the set of its descendant indices. For cubic supports a direct counting formula also gives an exponential dependence only on the width of a supplied tree.

\begin{proposition}\label{p:cutrank}
Given such a tree with $k(I)\le K$ at every node, the weighted count is a tree of finite sums and products using $n^{O(1)}2^{O(K)}$ arithmetic operations. For a supplied ordering with $k(\{1,\ldots,i\})\le K$, it is also one bordered determinant of order $O(n2^{3K}+1)$.
\end{proposition}
\begin{proof}
A submatrix of $B_0$ of rank $r$ has at most $3r$ nonzero columns because $r$ basis rows cover their supports. Applying this to the transpose bounds the nonzero rows as well. Thus at most $3k(I)$ vertices inside a cut touch its boundary. Let $V_I$ be the vertices with indices in $I$ and let $F_I(S)$ count matchings of the induced graph covering precisely $V_I\setminus S$, where $S$ is a subset of these boundary vertices. Set all other states to zero. At a leaf, leaving both vertices free contributes one when allowed, matching them contributes the weight of their edge if present, and all other possibilities contribute zero.

For children $A,B$ of $I$, run through matchings $M$ of the edges between $V_A,V_B$ that avoid $S$, including the empty matching. Then
\[
 F_I(S)=\sum_M w(M)
 F_A((S\cup V(M))\cap V_A)\,F_B((S\cup V(M))\cap V_B).
\]
Here $w(M)$ is the product of the edge weights. A matching counted on the left has a unique set of edges between the children. There are at most $9K$ such candidate edges by cubicity and the boundary bound at a child. The root value is $F_{[n]}(\varnothing)$, proving the first assertion.

For an ordering, add one index at each step. The leaf factors give a linear transition between successive prefix state vectors. Let $W$ be the block upper triangular adjacency matrix with these transitions in successive superdiagonal blocks, starting and ending with the unique empty state at the empty and full prefixes. If $s,t$ are these two states, $((I-W)^{-1})_{st}$ is the sum over paths, hence the required count. Since $W$ is strictly triangular, $\det(I-W)=1$ and
\[
 Z=\det\begin{pmatrix}I-W&e_t\\-e_s^{\mathsf T}&0\end{pmatrix}.
\]
The size follows from the prefix bound.
\end{proof}

For comparison, a tree decomposition of ordinary graph width $w$ also gives an explicit determinant of order $n^{O(w+1)}$ in a cubic graph. A bag of at most $w+1$ vertices can be chosen to separate a subgraph into parts of size at most half its order. Assign each vertex to one bag containing it and take a weighted centroid of the decomposition tree. Choose one incident matching edge at each separator vertex, retaining exactly the consistent choices. There are at most $3^{w+1}$. For each choice remove the endpoints and multiply the counts of the remaining components, with the product of the chosen weights. Summing is exact because each matching induces just one such choice. The restricted decomposition applies recursively. At each depth the sum of subproblem orders grows by at most $3^{w+1}$, and the depth is $O(\log n)$, giving the stated formula size. Replace each addition by parallel composition and each multiplication by series composition of acyclic path networks. The bordered determinant in the proof then applies to the resulting single network. A different single determinant is available whenever the bipartite graph is Pfaffian, in particular for planar bipartite graphs, where a signing makes every matching term of the determinant have the same sign. In a given cellular embedding of orientable genus $g$ the surface formula uses $4^g$ signed determinants \cite{CimRes}.

\section{The permanent on the cyclic tridiagonal face}\label{s:face}
The progression in Theorem~\ref{t:two} is the support of $I+P+P^{-1}$ after a column shift. We now keep this support fixed and vary its weights. A matrix is doubly stochastic if it is nonnegative with all row and column sums one. Minc \cite{Minc} evaluated the permanent for constant weights along each diagonal. His computations through order eighteen suggested that successive orders $2k-1$ and $2k$ have the same minimizing triple. Suchan \cite{Suchan} excluded the boundary of the triangle of weights and settled orders three and four. Song and Jun \cite{SJ} treated the ordinary tridiagonal support without the two cyclic corner entries. We allow the entries to vary separately and first recover the symmetry from the cofactors.

Subscripts in this section are taken modulo $n$, where $n\ge3$. Write $P=P_n$ for the matrix with its $1$ in row $i$ and column $i+1$. Let $\mathcal F_n$ be the set of all doubly stochastic matrices supported on $I+P+P^{-1}$. Every allowed position can be positive. The bipartite support graph is connected and has $3n$ edges, so this face has dimension $3n-(2n-1)=n+1$.

\begin{theorem}\label{t:face}
For odd $m\ge3$ let $t=t_m$ be the unique solution in $(0,1)$ of
\[
 t^m(1+t)=1-t,\qquad D=1+2t-t^2.
\]
For $n=m$ and $n=m+1$, the unique matrix of minimum permanent in $\mathcal F_n$ is
\[
 A_n^*=\frac{(1-t^2)I_n+t(P_n+P_n^{-1})}{D}.
\]
Writing $d_n=\per A_n^*$, we have
\[
 \boxed{\quad d_{m+1}=\frac{1}{(1+t)^2D^{m-1}},\qquad d_m=2d_{m+1}.\quad}
\]
\end{theorem}

We first prove that a minimizing matrix is circulant. Section~\ref{s:weights} determines its three weights. We use the following cofactor criterion of Foregger \cite{Foregger}. On a doubly stochastic face with fully indecomposable support, a minimizing matrix is fully indecomposable. If its permanent is $W$, the permanent obtained by deleting row $i$ and column $j$ equals $W$ at every positive entry and is at least $W$ at every allowed zero entry. The support here is fully indecomposable because it contains $I+P$, the biadjacency of a spanning cycle.

Here is a proof of the criterion in the form we use. Let $A$ minimize the permanent on the face, write $C_{ij}=\per A(i\mid j)$, and let $W=\per A>0$. By expansion along rows and columns, $M_{ij}=a_{ij}C_{ij}/W$ defines a doubly stochastic matrix supported on the positive entries of $A$. For small positive and negative $t$, $A+t(M-A)$ is feasible. Dividing the derivative of its permanent at zero by $W$ gives
\[
 0=\sum_{ij}a_{ij}\left(\frac{C_{ij}}{W}-1\right)^2 ,
\]
where we used $\sum_{ij}a_{ij}(C_{ij}/W-1)=0$. This proves equality at each positive entry.

For completeness, suppose the positive support has more than one connected component in its bipartite graph. Every component has equally many rows and columns by double stochasticity. On the components form a directed graph using the allowed entries across components, from the component of the row to that of the column. Assigning weight $1/3$ to every allowed position gives a doubly stochastic matrix positive throughout the allowed support. Its cross-component weights are a nonzero circulation on the directed graph. Choose a directed cycle of distinct components and increase the corresponding entries by $t$. In each component of the cycle a row and a column must each lose $t$. Join them by a path of positive entries and change its entries alternately by $-t,+t,\ldots,-t$. This preserves the row and column sums. The cofactor of each increased cross-component entry is zero, since deleting its row and column unbalances two components. The net change of the positive entries on each path is $-t$, each with cofactor $W$. Thus the directional derivative is negative. The positive support must be connected. Finally, at an allowed zero, increasing that entry and compensating along a positive path between its row and column gives derivative $C_{ij}-W\ge0$.

Write the entries of a minimizing matrix as
\[
 b_i=A_{ii},\qquad u_i=A_{i,i+1},\qquad v_i=A_{i+1,i},\qquad w_i=u_i v_i .
\]
On the undirected cycle of indices, an edge $i(i+1)$ represents the transposition of its endpoints and has weight $w_i$. A vertex left uncovered has weight $b_i$. Let $Z$ be the sum of the products of these weights over all edge matchings of the cycle. Let $U_i$ denote the corresponding sum after deleting $i$, and $V_i$ the sum after deleting $i$ and $i+1$. Every supported permutation is either one of the two directed cycles or a product of disjoint adjacent transpositions. Consequently
\begin{equation}\label{e:partition}
 W=Z+\prod_i u_i+\prod_i v_i,\qquad
 \alpha=\frac{\prod_i u_i}{W},\quad \beta=\frac{\prod_i v_i}{W},\quad
 s=\alpha+\beta,\quad q_i=\frac{w_i V_i}{W}.
\end{equation}
Here $W>0$ by Hall's theorem. Multiplying the cofactor of $u_i$ by $u_i$ counts the forward cycle and all matchings that use transposition $i(i+1)$. At a positive entry that cofactor is $W$. At a zero entry both contributions vanish. Applying the same argument to $v_i$ gives
\begin{equation}\label{e:marginal}
 u_i=\alpha+q_i,\qquad v_i=\beta+q_i,\qquad
 b_i=1-s-q_{i-1}-q_i .
\end{equation}
The diagonal cofactor is $U_i$, so $\theta_i=U_i/W\ge1$, with equality whenever $b_i>0$.

\begin{lemma}\label{l:path}
For every $i$,
\[
 U_i U_{i+1}- ZV_i
 =(-1)^{n-1}\prod_{j\ne i}w_j-w_i V_i^2 .
\]
\end{lemma}
\begin{proof}
Cut the edge $i(i+1)$ to obtain a path and order its vertices from $1$ to $n$. Write $K_{a,b}$ for the matching sum on the subpath from $a$ to $b$, and put $K_{a,a-1}=1$. If $h_j$ is the edge weight between $j$ and $j+1$, expansion at the first vertex gives
\[
 K_{2,n}K_{1,n-1}-K_{1,n}K_{2,n-1}
 =-h_1\bigl(K_{3,n}K_{2,n-1}-K_{2,n}K_{3,n-1}\bigr).
\]
For $n=2$ the difference is $-h_1$. Induction gives $(-1)^{n-1}\prod_{j=1}^{n-1}h_j$. Restoring the cut edge adds $w_iV_i$ to $K_{1,n}$ and leaves the three other path sums unchanged.
\end{proof}

\begin{proposition}\label{p:rigidity}
Every global minimizer on $\mathcal F_n$ is circulant.
\end{proposition}
\begin{proof}
The circulant subfamily contains a matrix of permanent strictly below $2^{1-n}$ by Suchan \cite[Theorem~4]{Suchan}, as also follows from the expansion in Section~\ref{s:weights}. Thus $W<2^{1-n}$. Write $\epsilon=(-1)^{n-1}$. Multiply Lemma~\ref{l:path} by $w_i/W^2$ and use \eqref{e:partition}. This gives
\[
 \theta_i\theta_{i+1}w_i-(1-s)q_i
   =\epsilon\alpha\beta-q_i^2 .
\]
Since $w_i=(\alpha+q_i)(\beta+q_i)$ and $\theta_i\theta_{i+1}\ge1$,
\begin{equation}\label{e:quadratic}
 2q_i^2+(2s-1)q_i+(1-\epsilon)\alpha\beta\le0 .
\end{equation}
Equality holds when $b_i,b_{i+1}>0$. If all $q_i$ vanish, \eqref{e:marginal} already gives a circulant. Otherwise $s<1/2$, every $q_i\le1/2-s$, and hence $b_i\ge s$.

\smallskip\noindent
\emph{Both directed cycles have positive weight.}
In this case $b_i\ge s>0$ and $w_i,V_i>0$. Thus all $q_i$ are positive and equality holds in \eqref{e:quadratic} throughout. For odd $n$ it gives $q_i=1/2-s$ for every $i$. For even $n$ it gives $(q_i+\alpha)(q_i+\beta)=q_i/2$, or equivalently $V_i=2W$. To see that the $w_i$ are equal, let $T_i$ be the matching sum after deleting $i,i+1,i+2$. Expand $U_i$ and $U_{i+2}$ at vertex $i+1$ in their respective paths. We obtain
\[
 W=b_{i+1} V_i+w_{i+1}T_i,\qquad
 W=b_{i+1} V_{i+1}+w_i T_i .
\]
Their difference gives $w_{i+1}=w_i$ since $T_i>0$. Thus also $q_i=2w_i$ is constant. In both parities \eqref{e:marginal} gives the assertion.

\smallskip\noindent
\emph{Exactly one directed cycle has positive weight.}
By transposition take $\alpha=s>0$ and $\beta=0$. Then all $b_i>0$, and \eqref{e:quadratic} holds with equality. Each positive $q_i$ is $1/2-s$. Let $z$ be the number of zero $q_i$, equivalently the number of zero $v_i$. By \eqref{e:marginal} the forward entries are $s$ at these $z$ positions and $1/2$ elsewhere. If $z=1$, then $sW=\prod_i u_i=s\,2^{1-n}$, contrary to the strict upper bound. If $z\ge2$, choose $j$ with $q_j=0$. Another zero edge makes $\prod_{i\ne j}w_i=0$. Lemma~\ref{l:path} gives $V_j/W=1/(1-s)$. The cofactor at the allowed zero $v_j$ is
\[
 \prod_{i\ne j}v_i+u_j V_j=\frac{s}{1-s}W<W ,
\]
contradicting the cofactor criterion.

\smallskip\noindent
\emph{Both directed cycles have zero weight.}
We have $u_i=v_i=q_i\le1/2$. Two zero $q_i$ would split the index cycle into separate diagonal blocks, contrary to connectedness of the positive support. There is exactly one gap. If $b_j=0$, then $q_{j-1}=q_j=1/2$ by \eqref{e:marginal}. Any positive $q_i$ with both endpoint diagonals positive equals $1/2$ by equality in \eqref{e:quadratic}. All positive edges of the remaining path therefore have weight $u_i=v_i=1/2$. Its endpoints have diagonal $1/2$, and the internal diagonals vanish. There are exactly two matchings of positive weight, determined by whether the first endpoint is fixed or transposed with its neighbor. Each has weight $2^{-n}$. This again contradicts $W<2^{1-n}$.
\end{proof}

\section{The minimizing weights}\label{s:weights}
Multiplication on the right by $P$ sends $aP^{-1}+bI+cP$ to $aI+bP+cP^2$ and preserves the permanent. Matrices in this section have constant weights on their three cyclic diagonals. Put
\[
 d_n^{\rm circ}=\min_{\substack{a,b,c\ge0\\a+b+c=1}}\per(aI_n+bP_n+cP_n^2).
\]
\begin{proposition}\label{t:min}
Let $m\ge3$ be odd. Let $t$ be the unique root in $(0,1)$ of
\[
 t^m(1+t)=1-t,\qquad D=1+2t-t^2.
\]
For both $n=m$ and $n=m+1$, the unique minimizing triple is
\[
 (a,b,c)=D^{-1}(t,1-t^2,t).
\]
The two circulant minima are
\[
 d_m^{\rm circ}=2d_{m+1}^{\rm circ},\qquad d_{m+1}^{\rm circ}=\frac{1}{(1+t)^2D^{m-1}}.
\]
\end{proposition}
\begin{proof}
Write $r$ and $-s$ for the roots of $z^2-bz-ac$. In the interior of the simplex, $r,s>0$, $r-s=b$ and $rs=ac$. Minc's formula \cite[Theorem~2]{Minc} is
\[
 \per(aI+bP+cP^2)=a^n+c^n+r^n+(-s)^n .
\]
Put $u=a/r$ and $v=c/r$. Then $s=ruv$ and $b=r(1-uv)$. Conversely every $u,v>0$ with $uv<1$ gives a unique interior triple by taking $r=(1+u+v-uv)^{-1}$. In these coordinates the function is
\begin{equation}\label{e:objective}
 F_n(u,v)=\frac{1+u^n+v^n+(-uv)^n}{(1+u+v-uv)^n}.
\end{equation}
We include a short verification of the boundary comparison of \cite{Suchan}. On the boundary, the two pure powers of the remaining weights give a lower bound of $2^{1-n}$ by convexity. Set $u=1-z/(n-1)$ and $v=z$. Expanding \eqref{e:objective} at $z=0$ gives
\[
 2^{n-1}F_n(u,v)=1-\frac{3n}{8(n-1)}z^2+O(z^3).
\]
Indeed, the numerator is $1+u^n+O(z^3)$ and the base of the denominator is $2-z/(n-1)+z^2/(n-1)$. Thus $d_n^{\rm circ}<2^{1-n}$ and every minimizer is interior. We can therefore use the two stationary equations. Write $T(x)=(1-x)/(1+x)$.

\smallskip\noindent
\emph{Even order.} For $n=m+1$ the numerator in \eqref{e:objective} is $(1+u^n)(1+v^n)$. Differentiating in both variables and cancelling positive factors gives
\[
 u^m=T(v),\qquad v^m=T(u).
\]
In particular $u,v\in(0,1)$. We show that these equations have only the solution $u=v=t$. Define $h(x)=T(x^m)$ on $[0,1]$. The map $h$ interchanges 0 and 1, is strictly decreasing, and has the unique fixed point $t$. Since $T$ is an involution, the equations also give $h(u)=v$ and $h(v)=u$.

For completeness, $g=h\circ h$ has at most three fixed points on $[0,1]$. For a function $f$ with nonzero derivative put $Sf=f'''/f'-\tfrac32(f''/f')^2$. Differentiation gives $S(f\circ h)=((Sf)\circ h)(h')^2+Sh$. Since $ST=0$ and $S(x^m)=-(m^2-1)/(2x^2)$, we have $Sg<0$ on $(0,1)$. Also $g'>0$, so
\[
 \left((g')^{-1/2}\right)''=-\tfrac12(Sg)(g')^{-1/2}>0 .
\]
Four fixed points of $g$ would give three distinct points with $g'=1$ by Rolle's theorem. Strict convexity puts the value of $(g')^{-1/2}$ at the middle point strictly below the common value at the outer points. Thus $0,t,1$ are all the fixed points of $g$ and $u=v=t$.

\smallskip\noindent
\emph{Odd order.} Take $n=m$. If $u=1$ or $v=1$, equation~\eqref{e:objective} gives $F_m=2^{1-m}$, which excludes these points. The stationary equations elsewhere are
\begin{equation}\label{e:odd}
 u^{m-1}=A(v),\qquad v^{m-1}=A(u),\qquad
 A(x)=\frac{1+x^m}{(1+x)(1+x+\cdots+x^{m-1})}.
\end{equation}
For example, differentiation in $u$ first gives
$u^{m-1}(1-v^m)(1+v)=(1-v)(1+v^m)$.
For every positive $x$ we have $0<A(x)<1$, so $u,v<1$.

We claim that $|xA'(x)/A(x)|\le m/2$ for $0<x<1$. First $A=T(x)/T(x^m)$ is decreasing there. Indeed,
\[
 -\frac{xA'(x)}{A(x)}
 =\frac{2x}{1-x^2}-\frac{2m x^m}{1-x^{2m}}\ge0,
\]
since $1+x^2+\cdots+x^{2m-2}\ge m x^{m-1}$ by the arithmetic--geometric mean inequality. For the upper bound, logarithmic differentiation of the expression in \eqref{e:odd} gives
\[
 -\frac{xA'(x)}{A(x)}=
 \frac{x}{1+x}+
 \frac{\sum_{j=0}^{m-1}j x^j}{\sum_{j=0}^{m-1}x^j}
 -\frac{mx^m}{1+x^m}\le\frac12+\frac{m-1}{2}.
\]
The middle quotient is at most $(m-1)/2$ by pairing $j$ with $m-1-j$ and using $x<1$. Applying the mean value theorem in the variable $\log x$ to \eqref{e:odd} yields
\[
 |\log u-\log v|\le\frac{m}{2(m-1)}|\log u-\log v|.
\]
As $m\ge3$, this forces $u=v$. The diagonal equation has a unique solution because its left side is increasing and $A$ is decreasing. The number $t$ satisfies it, since $t^m=T(t)$ gives $T(t^m)=t$ and $A(t)=t^{m-1}$.

Existence of an interior minimum now gives uniqueness in both orders. At $(t,t)$ we have $1+t^{m+1}=D/(1+t)$ and $1+2t^m-t^{2m}=2D/(1+t)^2$. Substitution in \eqref{e:objective} gives the stated values.
\end{proof}

By Proposition~\ref{p:rigidity}, $d_n=d_n^{\rm circ}$, completing the proof of Theorem~\ref{t:face}. The minimizing weights also distinguish all different pairs of orders. Indeed $t_{m+2}>t_m$ by the defining equation, and $t/(1+2t-t^2)$ has positive derivative $(1+t^2)/(1+2t-t^2)^2$.

For $m=3$, the triple is $(1/3,1/3,1/3)$ and $(d_3,d_4)=(2/9,1/9)$. For $m=5$ the outer weights are approximately $0.368293571$, and $d_5\approx0.051447434$.

\begin{theorem}\label{t:degree}
Let $n=2k-1$ or $2k$, with $k\ge2$. Every positive entry of the unique minimizer on $\mathcal F_n$ has algebraic degree
\[
 \begin{cases}
  k,& k\ \text{odd},\\
  k-1,& k\ \text{even}.
 \end{cases}
\]
In particular the minimum is attained by a rational matrix precisely in orders three and four.
\end{theorem}
\begin{proof}
Put $m=2k-1$, $t=t_m$ and $y=t^{-1}-t$. The two weight expressions are $a=1/(2+y)$ on the outer diagonals and $b=y/(2+y)$ on the middle diagonal. Each generates the field $\mathbb Q(y)$.

Consider the monic polynomial
\[
 f(X)=X^m(1+X)+X-1 .
\]
Its roots are algebraic units. The identity $X^{m+1}f(-1/X)=-f(X)$ pairs roots $z$ and $-1/z$, with multiplicity. A root on the unit circle must satisfy $|1-z|=|1+z|$, so the only possibilities are $i$ and $-i$. They occur exactly when $m\equiv3\pmod4$, or equivalently when $k$ is even. They are then simple, since $f'(i)=1-m-(m+1)i$, and $f'(-i)$ is its conjugate. Remove these two roots when they occur.

For each remaining pair take the common value $y_z=z^{-1}-z$. The monic polynomial with these values as roots, taken once per pair with multiplicity, has integer coefficients. Its roots are algebraic integers and every automorphism of the splitting field over $\mathbb Q$ permutes the pairs. Its degree is $k$ or $k-1$, as in the statement. We prove it is irreducible.

Every $y_z$ has positive real part. In fact $|z|^m=|1-z|/|1+z|$, so $|z|<1$ implies $\Re z>0$, and $|z|>1$ implies $\Re z<0$. In both cases
\[
 \Re(y_z)=(|z|^{-2}-1)\Re z>0.
\]
The roots of $f$ sum to $-1$. The removed roots, if present, sum to zero, and each remaining pair sums to $-y_z$. Hence the $y_z$ sum to $1$. In any nonconstant monic integer factor, the sum of the roots is a real integer with positive real part. Two such factors would have total root sum at least $2$. This proves irreducibility. Since $t$ belongs to one of the remaining pairs, $y$ has the asserted degree.
\end{proof}

\begin{corollary}\label{c:valuefield}
For $n=2k-1$ or $2k$, the minimum $d_n$ generates the same number field as either positive weight of $A_n^*$. In particular the minimum itself has the degree in Theorem~\ref{t:degree}.
\end{corollary}
\begin{proof}
Use $m=2k-1$ and $y=t^{-1}-t$ as above. It suffices to consider $d_{m+1}$, since $d_m=2d_{m+1}$. We have $d_{m+1}\in\mathbb Q(y)$ by the permanent formula. By Theorem~\ref{t:face} its inverse is
\[
 B(t),\qquad B(z)=(1+z)^2(1+2z-z^2)^{m-1}.
\]
At every root of $f$ from Theorem~\ref{t:degree}, $B(-1/z)=B(z)$. This follows by substituting $1-z=z^m(1+z)$. Each embedding of $\mathbb Q(y)$ can therefore be evaluated using the root $z$ from its pair with $|z|<1$. We show that $|B(z)|>B(t)$ for every pair other than the one containing $t$.

Put $r=|z|^2$, $w=r^m$ and $x=\Re z$. Taking absolute values in the root equation gives
\[
 x=\frac{(1+r)(1-w)}{2(1+w)},\qquad
 |1+z|^2=\frac{2(1+r)}{1+w}.
\]
Also $|z|^m\ge(1-|z|)/(1+|z|)$, with equality only for $z$ positive real. Hence $r>t^2$ in every other pair. Write
\[
 K=1+6r+r^2+4(1-r)x-4x^2,\qquad L=\tfrac12(1+w)^2K .
\]
Here $K=|1+2z-z^2|^2$. The prescribed $x$ is in $(0,\sqrt r]$ for $t^2\le r<1$, by the defining equation for $t$ and monotonicity of $(1-\sqrt r)/(1+\sqrt r)$. Thus $K>0$ throughout this interval, since $1+2z-z^2$ has no zero with positive real part and modulus less than one.

With $x,w$ given by the displayed formulas, $|B(z)|$ equals the one-variable function $H(r)=2(1+r)K^{(m-1)/2}/(1+w)$. Logarithmic differentiation, using $r w'=mw$, gives
\[
 \frac{rH'(r)}{H(r)}
 =\frac{r-w}{(1+r)(1+w)L}
 \left[2m^2w(1+r)^2+m(1-r^2)(1-w^2)+2r(1+w)^2\right].
\]
Every factor is positive for $t^2\le r<1$. Consequently $H(r)>H(t^2)=B(t)$ for the other pairs. Only the identity embedding of $\mathbb Q(y)$ fixes $d_{m+1}$. Since the extension is separable, $[\mathbb Q(y):\mathbb Q(d_{m+1})]=1$.
\end{proof}

\begin{corollary}\label{permutation-cycles}
Let $Q$ be a permutation matrix with cycle lengths $n_1,\ldots,n_h\ge3$. The minimum permanent over all doubly stochastic matrices supported on $I+Q+Q^{-1}$ is $\prod_{j=1}^h d_{n_j}$. In cycle order the unique minimizing matrix is the direct sum of the corresponding $A^*_{n_j}$.
\end{corollary}
\begin{proof}
The support splits into disjoint square blocks. Each block is doubly stochastic and the permanent multiplies over the blocks. Theorem~\ref{t:face} applies separately to every block.
\end{proof}

\section{The complementary cycles of the extremal graph}\label{s:extcycles}

The two extremal supports from Theorem~\ref{t:two} lead to different refinements of their counts. Sections~\ref{s:face} and~\ref{s:weights} allowed the weights on the progression to vary. We now return to the graph $D_n$ with shifts $0,1,3$, which is extremal under the girth restriction. In the notation of Chia and Ong \cite{CO,COsurvey}, this is $H(n,5)$. Their dihedral generating reflections have exponents $-1,0,2$, which become $0,1,3$ by translating the white part. They describe the Hamiltonian cycles of this family. We count all its spanning 2-factors by their numbers of components, with the Hamiltonian count as a specialization.

For a nonempty cubic graph $G$ let $c(M)$ denote the number of cycles in $G-M$ and set
\[
 Q_G(z)=\sum_M z^{c(M)-1},\qquad Q_{G,e}(z)=\sum_{M\ni e}z^{c(M)-1},
\]
where $M$ runs over perfect matchings. Thus $Q_G(1)=\pmg(G)$, and $Q_G(0)=H(G)$ is the number of Hamiltonian cycles. Write $[\mathcal A]$ for the indicator of a statement $\mathcal A$.

\begin{proposition}\label{p:minorcycles}
Let $B$ be the biadjacency matrix of a cubic bipartite graph $G$. For each cycle $C$ let $D(C)$ consist of all edges incident with its vertices other than the cycle edges, including any chords. For a family $\mathcal C$ of vertex-disjoint cycles put $D=\bigcup_{C\in\mathcal C}D(C)$. Set $A(\mathcal C)=0$ if $D$ is not a matching. Otherwise let $A(\mathcal C)$ be the permanent of the submatrix of $B$ left by deleting all vertices covered by $D$, with the empty permanent equal to one. Then
\begin{equation}\label{e:minorcycles}
 zQ_G(z)=\sum_{\mathcal C}(z-1)^{|\mathcal C|} A(\mathcal C),
\end{equation}
where the empty family contributes $\per B$. In particular $G$ is 2-factor Hamiltonian if and only if $A(\{C\})=0$ for every nonspanning cycle $C$.
\end{proposition}
\begin{proof}
A perfect matching leaves all members of $\mathcal C$ as components of its complement precisely when it contains $D$. An edge joining two cycles is prescribed just once. The number of extensions is $A(\mathcal C)$. Summing first over the subsets of the $c(M)$ cycles of a fixed complement gives $(1+(z-1))^{c(M)}$. The last assertion follows since a disconnected 2-factor has a nonspanning component.
\end{proof}

Thus the permanent of the whole matrix counts every matching, whereas a family of its minors detects the obstruction to Hamiltonicity. We first compute the polynomial directly for the extremal three-shift graph.

\begin{theorem}\label{t:polynomial}
For $n\ge7$ the distribution of the complementary cycles in $D_n$ is given by
\begin{align}
 Q_{D_n}(z)={}&1+z^{[2\mid n]}+z^{2[3\mid n]}+2[2\mid n]z^{[4\mid n]}\notag\\
 &+S_n(X^5-2X^2-X-z)-3[3\mid n]\label{e:fullpoly}\\
 &+\frac{S_n(X^3-X-z)-2[2\mid n]}{z}.\notag
\end{align}
The quotient is a polynomial. In particular
\begin{equation}\label{e:hamnumber}
 H(D_n)=S_n(X^4-2X-1)+2-4[3\mid n]+(n+1)[2\nmid n]+2[n\equiv2\pmod4].
\end{equation}
\end{theorem}
\begin{proof}
Place the pairs $X_i,Y_i$ in cyclic order. Label the four forward edges crossing the boundary just before position $i$ as follows.
\[
 \begin{array}{c|cccc}
 \text{label}&0&1&2&3\\ \hline
 \text{edge}&X_{i-1}Y_i&X_{i-3}Y_i&X_{i-2}Y_{i+1}&X_{i-1}Y_{i+2}
 \end{array}
\]
At each boundary record the subset of these labels in the matching. A string such as $02$ denotes $\{0,2\}$. The old labels $2,3$ pass to the new labels $1,2$ respectively. Either we use $X_iY_i$ and none of the old $0,1$ or new $0,3$, or we use one of the old $0,1$ and one of the new $0,3$. Thus the size $k$ of the recorded set is constant. The state sequence with a fixed origin determines the matching uniquely, and conversely every cyclic sequence following these rules gives one matching. We never use $0,1$ together or $0,3$ together since they share a vertex.

For the complement, the unused passing labels still pass straight through. When $X_iY_i$ belongs to the matching, the old $0,1$ are joined at $Y_i$ and the new $0,3$ at $X_i$. Otherwise the unused one of the old $0,1$ is joined to the unused one of the new $0,3$ through $Y_iX_i$. The following cases trace these connections.

\smallskip\noindent
\emph{Constant matchings.}
For $k=0$ all shifts are zero, and for $k=3$ all are three. Indeed summing the numbers of marked edges at all boundaries gives the sum of the shifts, namely $kn$. These two complements have $\gcd(n,2)$ and one cycle, respectively. For $k=1$ the constant state $0$ uses only shift one and gives $\gcd(n,3)$ cycles. These are the first three terms in \eqref{e:fullpoly}.

\smallskip\noindent
\emph{One marked edge.}
The possible transitions are
\[
 0,1\longrightarrow 0\text{ or }3,\qquad 3\longrightarrow2\longrightarrow1.
\]
Except for the constant state $0$, the cyclic sequence is built from blocks $3,2,1,0^a$ with $a\ge0$, where $0^a$ means $a$ copies of the state $0$. In the two steps $3\to2\to1$ the complementary paths pair the input labels $0,1$ and pair the output labels $0,3$, leaving a path from input $2$ to output $2$. The segment from state $1$ through $a$ zeros to the next $3$ carries three paths bijectively across. Its image of label $2$ is
\[
 \begin{array}{c|ccc}
 a\bmod 3&0&1&2\\ \hline
 \text{image}&1&0&2 .
 \end{array}
\]
Indeed $1\to3$ sends $2$ to $1$, and $1\to0$ also sends $2$ to $1$. Each $0\to0$ then acts by $1\to3\to2\to1$, and $0\to3$ sends $1,2,3$ to $0,1,2$.

If the image is $2$, the paired ends close into one additional cycle. In the other two cases the three paths together with the two end pairs give a single path between the unpaired ends. After these connections one cycle runs through all the blocks. Thus the number of extra cycles is exactly the number of blocks of length $2\pmod3$. The generating function of one block, with $x$ marking its length, is
\[
 A=\frac{x^3(1+x+zx^2)}{1-x^3}.
\]
The contribution from these matchings is
\[
 n[x^n]\sum_{j\ge1}\frac{A^j}{j}
   =n[x^n]\log\frac{1-x^3}{1-2x^3-x^4-zx^5}.
\]
To justify the factor $n/j$, mark one of the $j$ block starts. Its position has $n$ choices and the ordered list of lengths determines the marked sequence. Each unmarked sequence has $j$ markings, also when it is periodic.

\smallskip\noindent
\emph{Two marked edges.}
The possible transitions are
\[
 02\to13,\qquad 12\to13,\qquad 13\to02\text{ or }23,
 \qquad 23\to12 .
\]
If $23$ is absent we have two alternating sequences for even $n$ and none for odd $n$. The two steps $02\to13\to02$ interchange the two unused labels $1,3$, giving two complementary cycles when $4\mid n$ and one otherwise. This accounts for the fourth term of \eqref{e:fullpoly}.

At every $23\to12$ the two unused inputs are paired and the two unused outputs are paired. Every intervening step is a bijection on two paths. Thus if $23$ occurs $j>0$ times there are exactly $j$ cycles, one per interval. The blocks are $23,12,13$ followed by any number of repetitions of $02,13$. Their generating function is $B=x^3/(1-x^2)$. As above the contribution is
\[
 n[x^n]\sum_{j\ge1}\frac{z^{j-1}B^j}{j}
 =\frac{n}{z}[x^n]\log\frac{1-x^2}{1-x^2-zx^3}.
\]
For a monic polynomial $f$ of degree $d$, factoring into linear terms gives
\[
 -n[x^n]\log(x^df(1/x))=S_n(f).
\]
Applying this to the two logarithms proves \eqref{e:fullpoly}. At $z=0$ only $j=1$ contributes in the last sum, giving $n[2\nmid n]$. The quintic acquires a zero root, giving \eqref{e:hamnumber}.
\end{proof}

At $z=1$, the factorization $X^5-2X^2-X-1=(X^2+X+1)(X^3-X^2-1)$ recovers $R_n$. For example $Q_{D_8}(z)=6+27z$, whereas $Q_{D_7}(z)=24$. In fact $H(D_n)<R_n$ for every $n\ge8$. A block of length five in the first construction produces an extra cycle and can be followed by a block of length $n-5$.

\begin{corollary}\label{c:asymcycles}
Let $\alpha$ and $\rho$ denote the positive roots of $X^4-2X-1$ and $X^3-X^2-1$, respectively. Then
\[
 \frac{H(D_n)}{\pmg(D_n)}\sim (\alpha/\rho)^n,\qquad \alpha/\rho\simeq0.952077 .
\]
For a uniformly chosen matching let $C_n$ be the number of complementary cycles. Put
\[
 p_3=2\rho^{-3},\quad p_4=\rho^{-4},\quad p_5=\rho^{-5},
 \qquad m=\sum_{j=3}^5 j p_j,
\]
\[
 \mu=\frac{p_5}{m},\quad
 \sigma^2=\frac{1}{m}\sum_{j=3}^5p_j([j=5]-j\mu)^2.
\]
Then $\mathbb E C_n=1+\mu n+o(1)$, $\operatorname{Var}(C_n)=\sigma^2 n+o(1)$, and
\[
 \frac{C_n-1-\mu n}{\sigma\sqrt n}\ \xrightarrow{\ d\ }\ \mathcal N(0,1).
\]
\end{corollary}
\begin{proof}
The positive root of each polynomial in the first assertion strictly dominates its other roots in modulus. For example, equality in $|X|^4\le2|X|+1$ at $|X|=\alpha$ forces $X$ positive. The same argument applies to the two cubics in $R_n$, and the positive root of $X^3-X-1$ is smaller than $\rho$. Also $\alpha<\rho$ by substituting $\rho$ into the quartic. The asymptotic ratio follows from \eqref{e:hamnumber}.

For complex $t$ near zero let $\lambda(t)$ be the simple root of $X^5-2X^2-X-e^t$ with $\lambda(0)=\rho$. By the factorization above, all other roots in \eqref{e:fullpoly} have strictly smaller modulus at zero. By continuity there is a fixed $0<q<1$ such that, uniformly on a small disk,
\[
 \mathbb E e^{t(C_n-1)}=\frac{Q_{D_n}(e^t)}{R_n}
  =\exp\{n u(t)\}\bigl(1+O(q^n)\bigr),\qquad
 u(t)=\log(\lambda(t)/\rho),\quad u(0)=0.
\]
The root equation reads $\sum_{j=3}^5p_j\exp([j=5]t-ju(t))=1$. Differentiating twice gives $u'(0)=\mu$ and $u''(0)=\sigma^2>0$. The analytic error remains exponentially small under differentiation at zero by Cauchy's estimate. Taking logarithmic derivatives gives the moments. Substitution of $t=\mathrm i s/(\sigma\sqrt n)$ and Taylor expansion after centering gives the limiting characteristic function $e^{-s^2/2}$, as required.
\end{proof}

\section{Star products and the limits of edge counts}\label{s:counts}
The polynomial $Q_{D_n}$ distinguishes the Heawood graph from the later extremal graphs. Could we recognize Hamiltonian complements from the number of matchings through each edge? These numbers are the permanental cofactors at the ones of the biadjacency matrix. We show that even when they are all equal, the distribution of the number of cycles can vary widely.
For the connection with minimally one-factorable graphs and their permanents, see \cite{Lab01,LabDet}.
For a cubic bipartite graph $G$, write $p_G(e)$ for the number of perfect matchings through $e$. In the star product $G_1*G_2$ delete a vertex from each factor and join their three neighbors by a matching. Index the edges incident to the two deleted vertices by $e_i,f_i$ in the order of the pairing. Then
\begin{equation}\label{e:star}
 \pmg(G_1*G_2)=\sum_{i=1}^3 p_{G_1}(e_i)p_{G_2}(f_i).
\end{equation}
Indeed, removing a vertex from one bipartition class leaves one surplus vertex in the other class. All three cut edges are incident with this surplus class on that shore, so a perfect matching crosses the cut just once. Choosing the crossing edge and extending separately on the two sides gives \eqref{e:star}.

For weighted graphs the same argument works if the deleted incident edges are assigned weight one in the two factors and each new edge is given its own weight in the sum. More generally, if a cut with edges $e_i=u_iv_i$ is tight, every perfect matching uses just one cut edge. With $u_i\in S$, $v_i\notin S$ and $w_i$ the weight of $e_i$, its contribution gives
\[
 Z(G)=\sum_i w_i\,Z(G[S]-u_i)\,Z(G[V(G)\setminus S]-v_i).
\]
The boundary counts specify what must be retained when the two pieces are assembled.

To refine \eqref{e:star}, use the polynomials of Section~\ref{s:extcycles}. When the matching uses the $i$th joining edge, the cycles through the deleted vertices are spliced into one cycle. All other cycles survive. This proves the refinement
\begin{equation}\label{e:join}
 Q_{G_1*G_2}(z)=\sum_{i=1}^3 Q_{G_1,e_i}(z)Q_{G_2,f_i}(z).
\end{equation}
In particular, if each factor satisfies $Q_{G,e}=Q_G/3$ at every edge, then so does their star product, and its polynomial is $Q_{G_1}Q_{G_2}/3$. For a joining edge this follows from the single summand in \eqref{e:join}. For an edge retained from $G_1$, restrict the first factor in each summand to matchings containing that edge and take the common second factor $Q_{G_2}/3$ outside the sum. The argument for $G_2$ is identical.

\begin{lemma}\label{l:uniform}
Every edge of a 2-factor Hamiltonian cubic bipartite graph belongs to exactly one third of its perfect matchings.
\end{lemma}
\begin{proof}
The complement of any perfect matching is one even cycle. It has a unique unordered decomposition into two perfect matchings. Thus every perfect matching belongs to a unique unordered partition of the edges into three perfect matchings. In each such partition precisely one matching contains a specified edge.
\end{proof}

\begin{theorem}\label{t:star}
Let $G$ be any iterated bipartite star product with $a$ copies of $K_{3,3}$ and $b$ copies of the Heawood graph, where $a+b\ge1$. Then
\[
 \pmg(G)=3\cdot2^{a+3b}
          =3\cdot2^{(|V(G)|-2)/4},\qquad
 p_G(e)=2^{(|V(G)|-2)/4}\quad(e\in E(G)).
\]
The count is independent of all choices of vertices and pairings.
\end{theorem}
\begin{proof}
The two base counts are $6$ and $24$, respectively \cite{Lab01}. Every intermediate star product is 2-factor Hamiltonian \cite{FJLS}. By \eqref{e:star} and Lemma~\ref{l:uniform}, each join multiplies the counts and divides by 3. There are $a+b-1$ joins and each removes two vertices. Hence $|V(G)|=4a+12b+2$, which gives both formulas.
\end{proof}

\begin{theorem}\label{t:samecounts}
There are two cubic bipartite braces on $14$ vertices with $24$ perfect matchings and exactly $8$ through every edge, having respectively $24$ and $12$ Hamiltonian cycles.

More generally, let $a,b\ge0$ with $a+b\ge1$. For each $0\le j\le b$ there is a connected Hamiltonian cubic bipartite graph $G_j$ on $4a+12b+2$ vertices such that
\begin{equation}\label{e:distribution}
 Q_{G_j}(z)=3\cdot 2^{a+3b-j}(1+z)^j,\qquad
 Q_{G_j,e}(z)=Q_{G_j}(z)/3\quad(e\in E(G_j)).
\end{equation}
Thus the total count and all edge counts are independent of $j$, while the fraction of matchings with Hamiltonian complement is $2^{-j}$.
\end{theorem}

\begin{proof}
Take the Heawood graph for the first graph. For the second, label both parts by $0,\ldots,6$ and take the three matchings with images $i$, $i+1\pmod7$ and $q(i)$, where
\[
 (q(0),\ldots,q(6))=(2,4,5,6,0,1,3).
\]
The identity and unit shift form a Hamiltonian cycle. The complement of the unit-shift matching has cycles of lengths $10$ and $4$, since $q$ has cycles $(0,2,5,1,4)$ and $(3,6)$.

Here a brace is a connected bipartite graph in which every pair of independent edges extends to a perfect matching. For the Heawood graph the condition $|N(S)|\ge |S|+2$ for $1\le |S|\le5$ follows from its incidence structure. A single row meets three columns and two meet five. Three rows meet at least six columns by inclusion--exclusion. Four rows meet at least six, and five meet all seven. We verify the same condition for the second graph. The seven row neighborhoods and the seven column neighborhoods are distinct within each part. Among the rows, only the pairs $\{0,1\}$ and $\{3,6\}$ have two common neighbors. Three rows with at most four neighbors would have pairwise intersections of size at least two, which these pairs exclude. Four rows with at most five neighbors would leave two columns with their entire neighborhoods in the same three remaining rows, forcing equal neighborhoods. Five rows meet every column. Thus $|N(S)|\ge |S|+2$ for all black sets of size $1$ through $5$. Deleting the endpoints of any two independent edges leaves Hall's condition, so they extend to a perfect matching. Every single edge extends as well, by regularity.

For completeness, let $B$ be the second biadjacency and let $C_{ij}=\per B(i\mid j)$. With rows and columns in the stated order the cofactor matrix is
\[
 C=\begin{pmatrix}
 8&8&8&6&6&6&6\\
 6&8&8&6&8&6&6\\
 8&6&8&8&8&8&6\\
 6&6&6&8&8&6&8\\
 8&6&6&6&8&8&6\\
 8&8&6&6&8&8&8\\
 8&6&6&8&6&6&8
 \end{pmatrix}.
\]
An explicit calculation of any entry uses the row sets $R_h=\{h,h+1,q(h)\}$ modulo seven. Delete row $i$, order the other rows $h_1,\ldots,h_6$, set $F(\varnothing)=1$, and for a $k$-subset $A$ of the columns put
$F(A)=\sum_{a\in A\cap R_{h_k}}F(A\setminus\{a\})$.
Then $C_{ij}=F(\{0,\ldots,6\}\setminus\{j\})$. Every supported position has cofactor $8$, and expansion along a row gives $24$.

Write $B_0$ for the second graph. We also need the counts by number of cycles. For the $24$ choices of a permutation $m$ with $m(i)\in R_i$, the complementary cycle lengths and multiplicities are
\[
 \begin{array}{c|rrr}
 \text{lengths}&14&4,10&6,8\\ \hline
 \text{multiplicity}&12&4&8
 \end{array}
\]
Through each edge there are four matchings with one complementary cycle and four with two. Here is a direct enumeration rule for both calculations. Run over the $3^7$ tuples in $\prod_i R_i$, discarding any tuple with a repeated entry. Join rows $i,k$ when $R_i\setminus\{m(i)\}$ and $R_k\setminus\{m(k)\}$ intersect. Double the sizes of the connected components to obtain the displayed lengths, since this contracts the white vertices of the complement. Increment the count for each $(i,m(i))$ at the resulting number of components.

Consequently $Q_{B_0}(z)=12(1+z)$ and $Q_{B_0,e}(z)=4(1+z)$. Take any iterated star product of $a$ copies of $K_{3,3}$, $b-j$ Heawood graphs and $j$ copies of $B_0$. The first two types have constant polynomials $6$ and $24$ and satisfy the edge identity by Lemma~\ref{l:uniform}. Equation~\eqref{e:join} proves \eqref{e:distribution}, independently of the choices of vertices and pairings. Its constant term is positive.
\end{proof}

In particular the number of cycles in the complement of a uniformly chosen matching has distribution $1+\operatorname{Bin}(j,1/2)$, even after conditioning on the use of any one edge. Setting $a=0$, $j=b$ and comparing with $j=0$ gives an exponential separation in the proportion of Hamiltonian complements at the same order and with the same edge counts.

One can express the missing connectivity information as a coefficient. Give each edge its own variable $x_e$. Write $Z_G(\mathbf x)$ for the perfect-matching polynomial and $\tau_G(\mathbf x)=\sum_T\prod_{e\in T}x_e$ for the spanning-tree polynomial. For a nonempty cubic graph on $v$ vertices the number $H(G)$ of Hamiltonian cycles satisfies
\begin{equation}\label{e:mixed}
 vH(G)=\left[\prod_{e\in E(G)} x_e\right]
      Z_G(\mathbf x)\,\tau_G(\mathbf x)\,\sum_{e\in E(G)}x_e .
\end{equation}
Indeed a matching and a disjoint spanning tree use exactly $3v/2-1$ edges. The remaining edge supplies the last variable. For each matching $M$ its complement is a union of cycles. A disconnected complement supplies no spanning tree, and a Hamiltonian complement supplies $v$, one for each deleted cycle edge. Thus 2-factor Hamiltonicity is equivalent to equality between the coefficient in \eqref{e:mixed} and $v\pmg(G)$.

\begin{proposition}\label{p:joint}
Let the edges of a nonempty cubic graph be ordered so that at each cut of the order at most $w$ vertices are incident with edges on both sides. Both the weighted sum of perfect matchings and the weighted sum over those with Hamiltonian complement can be evaluated using $|V(G)|^{O(1)}8^w$ arithmetic operations. In the second sum the weights are on the matching edges.
\end{proposition}
\begin{proof}
We give the specialization of the determinant method of Bodlaender, Cygan, Kratsch and Nederlof \cite{BCKN} to \eqref{e:mixed}. Give the edges arbitrary directions and let $D$ be the signed vertex-edge incidence matrix with one root row deleted. For a set $T$ of $v-1$ columns, $\det D_T$ is zero unless $T$ is a spanning tree, when it is $\pm1$. This follows by dependence on a cycle and expansion at leaves in a tree. Expand $(\det D_T)^2$ as two independent assignments of the columns of $T$ to distinct rows.

Scan the given edge order. Each edge is put in the matching, put in $T$, or set aside as the single extra edge in \eqref{e:mixed}. Store a bit for whether the extra edge has been used. At each vertex still incident with both a processed and an unprocessed edge store three bits, marking its use by the matching and by the two determinant assignments. A matching edge marks its two ends and contributes its weight. A tree edge chooses a nonroot incident row in each assignment and contributes the product of the two incidence entries. Repeated uses within any one of the three sets are forbidden. When a vertex leaves the active set require all bits, except that the root uses only its matching bit.

For the signs order the rows by the index of their last incident edge, breaking ties once and for all. Appending row $i$ contributes the factor $(-1)^a$, where $a$ is the number of previously selected rows greater than $i$ in that assignment. Every forgotten row is smaller than $i$, and rows ending at the current step are forgotten only after both choices are made. Thus the bits suffice for the inversion signs. The final state gives $v$ times the desired second sum. Keeping just the matching bit and allowing the other edges to be skipped gives the first sum. Each state has a bounded number of transitions. For a disconnected graph the second sum is zero, as is the spanning-tree polynomial.
\end{proof}

The operation bound uses exact arithmetic with division by $v$, for example over the rationals. In particular this computes both counts on arbitrary two-rim graphs $I(N,j,k)$ of Section~\ref{s:bands}, even when the graph is not bipartite. Use the levels in Theorem~\ref{t:ijump} on a connected component and order edges by their earlier endpoint level. With $d$ indices per level and maximum cyclic jump $w_0$, the active vertices are confined to the current level, the next $w_0$ levels and the last $w_0$ levels. This gives $O(d w_0)=O(\lambda)$ active vertices and the bound $N^{O(1)}2^{O(\sqrt N)}$ for both counts. On a cubic strip of bounded width the same proof gives a linear number of arithmetic operations.

\section{AI declaration} AI tools assisted in the typesetting, language editing and verification of the manuscript. The author assumes full responsibility for its contents.

\end{document}